\documentclass[11pt,reqno]{amsart}

\usepackage[T1]{fontenc}
\usepackage[a4paper,margin=1in]{geometry}
\usepackage{amsmath,amssymb,amsthm,mathtools}
\usepackage{enumitem}
\usepackage{xcolor}
\usepackage{cases}
\usepackage{microtype}
\usepackage[numbers,sort&compress]{natbib}
\usepackage[normalem]{ulem}
\usepackage{indentfirst}
\usepackage[colorlinks=true,bookmarksnumbered=true,pagebackref]{hyperref}
\hypersetup{linktoc=all}

\setenumerate[1]{itemsep=0pt,parsep=0pt,label={\textnormal{(\roman*)}}}
\allowdisplaybreaks
\newtheorem{theorem}{Theorem}[section]
\newtheorem{lemma}[theorem]{Lemma}
\newtheorem{corollary}[theorem]{Corollary}
\newtheorem{proposition}[theorem]{Proposition}
\theoremstyle{definition}
\newtheorem{definition}[theorem]{Definition}

\theoremstyle{remark}
\newtheorem{remark}[theorem]{Remark}
\numberwithin{equation}{section}

\makeatletter
\renewcommand{\l@section}{\@tocline{1}{4pt plus 1pt}{0pt}{}{}}
\renewcommand{\l@subsection}{\@tocline{2}{0pt}{2em}{}{}}
\renewcommand{\l@subsubsection}{\@tocline{3}{0pt}{4em}{}{}}
\makeatother

\newcommand{\mbN}{\mathbb{N}}

\newcommand{\mbR}{\mathbb{R}}

\newcommand{\mcE}{\mathcal{E}}

\newcommand{\mcH}{\mathcal{H}}

\DeclareMathOperator{\supp}{supp}

\DeclareMathOperator{\diam}{diam}
\DeclareMathOperator{\dist}{dist}

\newcommand{\ve}{\varepsilon}
\newcommand{\vp}{\varphi}
\newcommand{\ol}{\overline}
\newcommand*{\diop}{\mathop{}\mspace{-3mu}\mathrm{d}}

\newcommand{\diopx}{\diop x}
\newcommand{\diopy}{\diop y}

\newcommand{\norm}[1]{\lVert #1\rVert}

\newcommand{\wtilde}[1]{\widetilde{#1}}

\newcommand{\mbRN}{{\mathbb{R}^N}}
\newcommand{\mbS}{\mathbb{S}^{N-1}}
\newcommand{\mcD}{\dot{W}^{s,p}(\mathbb{R}^N)}

\newcommand{\mcL}{\mathcal{L}}

\newcommand{\pst}{p_s^\ast}
\def\ds{\displaystyle}
\DeclareMathOperator*{\esssup}{ess\,sup}
\DeclareMathOperator*{\essinf}{ess\,inf}
\DeclareMathOperator{\Tail}{Tail}

\newcommand{\diopt}{\diop t}
\newcommand{\diopsigma}{\diop \sigma}
\newcommand{\semi}[1]{[#1]_{s,p}}

\newcommand{\mbRNo}{\mathbb{R}^N\setminus\{0\}}
\newcommand{\mcA}{\mathcal{A}}
\newcommand{\mcS}{\mathcal{S}}
\newcommand{\mfD}{\mathfrak{D}}
\title[Symmetry and exact asymptotics for fractional Hardy critical equations]{Radial symmetry and exact asymptotic behaviors of positive solutions to critical fractional $p$-Laplace equations involving the Hardy potential}

\author{Jungang Li}
\address{School of Mathematical Sciences, University of Science and Technology of China, Hefei 230026, The People's Republic of China}
\email{jungangli@ustc.edu.cn}

\author[Yansheng Shen]{Yansheng Shen}
\address{School of Mathematical Sciences, Jiangsu University, Zhenjiang 212013, The People's Republic of China}
\email{ysshen@mail.bnu.edu.cn}

\author{Zeming Wang}
\address{School of Mathematics and Statistics, Beijing Institute of Technology, Beijing 102488, The People's Republic of China}
\email{zmwangmath@bit.edu.cn}

\date{\today}

\hypersetup{
  pdftitle={Radial symmetry and exact asymptotic behaviors of positive solutions to critical fractional p-Laplace equations involving the Hardy potential},
  pdfauthor={Jungang Li, Yansheng Shen and Zeming Wang}
}

\makeatletter
\newcommand{\mk@box}[1]{\mbox{#1}}
\newcommand{\mk@armour}{%
  \let\mk@@cite\cite
  \let\mk@@ref\ref
  \renewcommand{\cite}[2][]{%
    \mk@box{\if\relax\detokenize{##1}\relax\mk@@cite{##2}\else\mk@@cite[##1]{##2}\fi}}%
  \renewcommand{\ref}[1]{\mk@box{\mk@@ref{##1}}}%
  \@ifundefined{eqref}{}{%
    \let\mk@@eqref\eqref
    \renewcommand{\eqref}[1]{\mk@box{\mk@@eqref{##1}}}}%
  \@ifundefined{citep}{}{%
    \let\mk@@citep\citep
    \renewcommand{\citep}[2][]{%
      \mk@box{\if\relax\detokenize{##1}\relax\mk@@citep{##2}\else\mk@@citep[##1]{##2}\fi}}}%
  \@ifundefined{citet}{}{%
    \let\mk@@citet\citet
    \renewcommand{\citet}[2][]{%
      \mk@box{\if\relax\detokenize{##1}\relax\mk@@citet{##2}\else\mk@@citet[##1]{##2}\fi}}}%
}
\newcommand{\mkblue}[1]{\textcolor{blue}{\begingroup\mk@armour\dashuline{#1}\endgroup}}
\newcommand{\mkred}[1]{\textcolor{red}{\begingroup\mk@armour\uline{#1}\endgroup}}
\makeatother

\newcommand{\blkendblue}{\ifvmode\else\textcolor{blue}{\ensuremath{\blacktriangleleft}}\fi}
\newcommand{\blkblue}{%
  \color{blue}\ensuremath{\blacktriangleright}\aftergroup\blkendblue}
\newcommand{\blkendred}{\ifvmode\else\textcolor{red}{\ensuremath{\blacktriangleleft}}\fi}
\newcommand{\blkred}{%
  \color{red}\ensuremath{\blacktriangleright}\aftergroup\blkendred}

\begin{document}

\begin{abstract}
In this paper, we are mainly concerned with the radial symmetry and exact asymptotic behaviors of positive weak solutions $u\in\dot{W}^{s,p}(\mathbb{R}^{N})$ to the critical fractional $p$-Laplacian equation involving a Hardy potential
\begin{align*}
(-\Delta_p)^s u-\mu\frac{u^{p-1}}{|x|^{ps}}=u^{\pst-1} \ \ \ \text{in\ } \mbRN,
\end{align*}
where $N\geqslant 2$, $p>1$, $s\in(0,1)$ satisfying $ps<N$, $\pst=\frac{Np}{N-ps}$ and $\mu\in(0,\mathcal{C}_{N,s,p})$, $\mathcal{C}_{N,s,p}$ denotes the sharp constant of the fractional Hardy inequality.
By means of the Steiner symmetrization method, we first prove that all the positive weak solutions in $\dot{W}^{s,p}(\mathbb{R}^{N})$ are radially symmetric and strictly radially decreasing. Then we classify all positive weak solutions with two-sided power bounds for the homogeneous fractional Hardy equation $(-\Delta_p)^s w=\mu\frac{w^{p-1}}{|x|^{ps}}$ in $\mbRN\setminus\{0\}$. As a consequence, we prove that for every $p\in(1,\infty)$,
\begin{align*}
\lim_{x\rightarrow0}|x|^{\mu_1}u(x)=A_0 \ \ \ \text{and} \ \ \ \lim_{|x|\to\infty}|x|^{\mu_2}u(x)=A_\infty,
\end{align*}
for some positive constants $A_0$ and $A_\infty$, where $\mu_1<\mu_2$ are the two exponents for which $|x|^{-\mu_1}$ and $|x|^{-\mu_2}$ solve the previous homogeneous fractional Hardy equation. Finally, for $p=2$ we express both limits explicitly through weighted integrals of $u^{2_s^\ast-1}$.


\end{abstract}

\maketitle
\tableofcontents

\section{Introduction}\label{sec:intro}
In this paper, we consider the radial symmetry and exact asymptotic behavior of positive weak solutions to the critical fractional $p$-Laplacian equation involving a Hardy potential
\begin{equation}\label{equ:EL}
  \begin{cases}
    (-\Delta_p)^s u-\mu\frac{u^{p-1}}{|x|^{ps}}=u^{\pst-1} &\text{in\ } \mbRN,\\
    u>0 &\text{in\ } \mbRN,\\
    u\in\dot{W}^{s,p}(\mathbb{R}^{N}),
  \end{cases}
\end{equation}
where $N\geqslant 2$, $p>1$, $s\in(0,1)$ satisfying $ps<N$, $\pst=\frac{Np}{N-ps}$ denotes the critical fractional Sobolev exponent, $\mu\in(0,\mathcal{C}_{N,s,p})$ and $\mathcal{C}_{N,s,p}$ is the sharp constant of the fractional Hardy inequality which was established by
Frank and Seiringer in \cite[Theorem 1.1]{bib:FS2008}
\begin{equation}\label{equ:hardyinequality}
\mathcal{C}_{N,s,p}\int_{\mbRN}\frac{|u(x)|^p}{|x|^{ps}}dx\leqslant\int_{\mathbb{R}^{N}}\int_{\mathbb{R}^{N}}
\frac{|u(x)-u(y)|^{p}}{|x-y|^{N+ps}}dxdy,  \ \ \ \text{for} \ \text{any} \  u\in\dot{W}^{s,p}(\mathbb{R}^{N}).
\end{equation}
Here $\dot{W}^{s,p}(\mathbb{R}^{N})$ denotes the completion of $C_{\mathrm c}^\infty(\mbRN)$, the space of smooth and compactly supported functions, with respect to the Gagliardo seminorm
$$\semi{u}:=\left(\int_{\mbRN}\int_{\mbRN}\frac{|u(x)-u(y)|^p}{|x-y|^{N+ps}}\diopx\diopy\right)^{\frac{1}{p}},$$
see \cite{DiPV,bib:TwoSided} for details.

It is well-known that the radial symmetry and asymptotic behaviors of positive solutions of critical elliptic equations play an essential role in many areas of mathematics, such as geometric inequalities, partial differential equations and the calculus of variations. Over the past few decades, the radial symmetry and asymptotic behaviors of positive solutions of the local counterpart of \eqref{equ:EL}
\begin{equation}\label{equ:localEL}
  -\Delta_p u-\mu\frac{u^{p-1}}{|x|^{p}}=u^{p^\ast-1}\quad\text{in } \mbRN
\end{equation}
have been extensively studied, where $1<p<N$, $0\leq\mu<(\frac{N-p}{p})^p$ and $p^\ast=\frac{Np}{N-p}$. In the case when $\mu=0$ and $p=2$, by using the moving plane method combined with the Kelvin transform, it was proved by Caffarelli, Gidas and Spruck in the celebrated paper \cite{CGS} (see also \cite{CL,GNN}) that any positive solution to \eqref{equ:localEL} is radially symmetric about some point and classified by the Aubin--Talenti bubbles. Afterwards, these results were extended to critical equations
involving the $p$-Laplacian and Finsler anisotropic operators, where the Kelvin transform is not available.
For the critical quasilinear $p$-Laplace problem with $\mu=0$, the radial symmetry of nonnegative weak solutions in $\mathcal{D}^{1,p}(\mathbb{R}^{N})$ to problem \eqref{equ:localEL} was proved by Damascelli, Merch\'{a}n, Montoro and Sciunzi \cite{DMMS} provided $\frac{2N}{N+2}\leq p<2$. Later on, this symmetry result was extended to the case $1<p<2$ in \cite{V} by exploiting a fine analysis of the behaviour of the solutions at infinity. Subsequently, Sciunzi \cite{Sci} proved the radial symmetry of the positive weak solutions in $\mathcal{D}^{1,p}(\mathbb{R}^{N})$ to \eqref{equ:localEL} in the case $2<p<N$, which yields the complete classification of positive weak solutions in $\mathcal{D}^{1,p}(\mathbb{R}^{N})$  of \eqref{equ:localEL} for $1<p<N$ and $\mu=0$. In 2020, such result was generalized by Ciraolo, Figalli and Roncoroni in \cite{CFR}, where the authors obtained a complete classification result for positive energy solutions to the critical anisotropic $p$-Laplacian equations in convex cones. Recently, using a Steiner symmetrization method, Yang \cite{Y} established the radial symmetry of nonnegative global singular solutions to the critical $p$-Laplace equation $-\Delta_p u=u^{p^\ast-1}$ in $\mathbb{R}^{N}\backslash\{0\}$.

When $\mu>0$, by means of variational arguments and the concentration compactness principle, Terracini \cite{Te} showed
the existence of solutions to \eqref{equ:localEL} for $p=2$ and $\mu\in(0,(N-2)^{2}/4)$. Based on the existence result combined with the Kelvin transformation and a fine use of the moving plane method, she proved that any positive solution to \eqref{equ:localEL} is radially symmetric about
the origin. Moreover, by exploiting a detailed ODE's analysis, she gave a complete classification for these positive radial solutions, see also
\cite{CW} for related investigations. Concerning the quasilinear doubly critical case $1<p<N$ and $\mu\in(0,(\frac{N-p}{p})^{p})$, Abdellaoui, Felli and Peral \cite{AFP} considered the minimization problem
\begin{align*}
\mathcal{S}_{p,\mu}=\inf_{u\in\mathcal{D}^{1,p}(\mathbb{R}^{N})\backslash\{0\}}\frac{\int_{\mathbb{R}^{N}}\big(|\nabla u|^{p}-\mu\frac{|u|^{p}}{|x|^{p}}\big)dx}
{\big(\int_{\mathbb{R}^{N}}|u|^{p^{\ast}}dx\big)^{\frac{p}{p^{\ast}}}}.
\end{align*}
and showed the existence and radial symmetry of the minimizers. By carrying out a fine ODE's analysis, the authors proved uniqueness up to scaling of radial solutions and established their exact asymptotic behavior. In particular, given a positive radial solution $u=u(r)\in\mathcal{D}^{1,p}(\mathbb{R}^{N})$ to \eqref{equ:localEL}, it holds
\begin{align*}
\lim_{r\rightarrow0}r^{\mu_{1}}u(r)=C_{1}  \ \ \ \ \text{and} \ \ \ \lim_{r\rightarrow+\infty}r^{\mu_{2}}u(r)=C_{2},
\end{align*}
for some positive constants $C_{1}$ and $C_{2}$, where $\mu_{1}<\mu_{2}$ are two positive roots of the algebraic equation $\gamma^{p-1}\left(N-p-(p-1)\gamma\right)=\mu$ which characterizes the power solutions $|x|^{-\gamma}$ of the homogeneous equation $-\Delta_p v=\mu|x|^{-p}v^{p-1}$ in $\mbRN\setminus\{0\}$. Subsequently, Xiang \cite{bib:Xiang2015} extended the results on the asymptotic behavior proved for radial solutions
in \cite{AFP} to all positive weak solutions of \eqref{equ:localEL}, in the form of two-sided estimates. In 2020, by means of the moving plane method, Oliva, Sciunzi and Vaira \cite{bib:OSV2020} proved the radial symmetry of positive weak solutions to \eqref{equ:localEL}, which allows to derive the associated ordinary
differential equation fulfilled by the solution $u=u(r)$ and hence, to apply the results in \cite{AFP}. Moreover, by combining the comparison principle with the method of super- and subsolutions, Esposito, Montoro, Sciunzi and Vuono \cite{bib:EMSV2024} established analogous asymptotic estimates for positive energy solutions of the anisotropic doubly critical equation. For further related results, we refer to e.g. \cite{CDL,DPR,FFT,Ve} and the references therein.

Turning to the nonlocal setting, Chen, Li and Ou showed in \cite{CLO,ChLO} that when $p=2$ and $\mu=0$, the positive weak solution $u\in\dot{W}^{s,2}(\mathbb{R}^{N})$ of critical fractional Laplacian equation \eqref{equ:EL} is radially symmetric and radially decreasing
about some point $x_{0}\in\mathbb{R}^{N}$ and given by
\begin{align*}
u(x)=c\left(\frac{\varepsilon}{\varepsilon^{2}+|x-x_{0}|^{2}}\right)^{\frac{N-2s}{2}},
\end{align*}
where $c$ and $\varepsilon$ are positive constants. In the case when $\mu\in(0,\mathcal{C}_{N,s,2})$, Fall and Felli \cite{FF} investigated
the behavior at the origin of solutions to some fractional elliptic equations with Hardy-type
potentials through the weighted harmonic extension for the fractional Laplacian obtained by Caffarelli and Silvestre in \cite{CS}. Subsequently, in the case $p=2$, Dipierro, Montoro, Peral and Sciunzi \cite{bib:DMPS2016} proved the existence, radial symmetry as well as the asymptotic behaviors of positive weak solutions to problem \eqref{equ:EL} via the variational arguments, the moving plane method in integral form and the ground state representation of Frank, Lieb and Seiringer \cite{FLS}. Furthermore, building on the results of Jin, Li and Xiong \cite{JLX} and Fall and Felli \cite{FF}, Ghoussoub, Robert, Shakerian and Zhao \cite{GRSZ} improved the qualitative estimate for positive solutions of \eqref{equ:EL} obtained in \cite{bib:DMPS2016} and established the exact asymptotic behavior of extremals for the fractional Hardy--Sobolev inequalities. Precisely, they showed that any positive extremal $u\in\dot{W}^{s,2}(\mathbb{R}^{N})$ for $\mathcal{S}_{2,s,\mu}$ (see definition below) satisfies $u\in\mathcal{C}^{1}(\mathbb{R}^{N}\backslash\{0\})$ and
\begin{align*}
\lim_{x\to 0}|x|^{\beta_{1}(\mu)}u(x)=\lambda_0   \ \ \ \text{and}  \ \ \
    \lim_{|x|\to\infty}|x|^{\beta_{+}(\mu)}u(x)=\lambda_\infty,
\end{align*}
for some positive constants $\lambda_0,\lambda_\infty>0$, where $|x|^{-\beta_{i}(\mu)}(i=1,2)$ are the basic solutions for $(-\Delta)^{s}u=\mu|x|^{-2s}u$ on $\mathbb{R}^{N}$.

For general $p>1$ and $\mu\in(0,\mathcal{C}_{N,s,p})$, the second author \cite{bib:Shen2024} showed the existence of minimizers of the fractional Hardy--Sobolev quotient
\begin{equation*}
\mathcal{S}_{p,s,\mu}=\inf_{u\in\dot{W}^{s,p}(\mathbb{R}^{N})\backslash\{0\}}  \frac{\int_{\mathbb{R}^{N}}\int_{\mathbb{R}^{N}}
\frac{|u(x)-u(y)|^{p}}{|x-y|^{N+ps}}dxdy-\mu\ds\int_{\mbRN}\frac{|u(x)|^p}{|x|^{ps}}\diopx}{\left(\ds\int_{\mbRN}|u(x)|^{\pst}\diopx\right)^{\frac{p}{\pst}}},
\end{equation*}
which yields the existence result for \eqref{equ:EL}. Moreover, by employing the comparison principle and the super- and subsolutions methods, two-sided asymptotic estimates of positive weak solutions of \eqref{equ:EL} are established in our recent work \cite{bib:TwoSided}. In connection with Theorem  \ref{thm:exact}, we point out that when $\mu=0$, using the radial symmetry and monotonicity of minimizers of the fractional Sobolev inequality, combined with the fact that $|x|^{-\frac{N-ps}{p-1}}$ solves $(-\Delta_p)^sw=0$ outside every ball centered at the origin,
Brasco, Mosconi and Squassina \cite{BMS} obtained the exact asymptotic behavior of extremal functions of the fractional Sobolev inequality at infinity. More specifically, the authors proved that if $U\in\dot{W}^{s,p}(\mathbb{R}^{N})$ is a minimizer of $\mathcal{S}_{p,s,0}$, then $U\in L^{\infty}(\mathbb{R}^{N})$ is a constant sign, radially symmetric (up to translation) and monotone function satisfying
\begin{align*}
\lim_{|x|\rightarrow\infty}|x|^{\frac{N-ps}{p-1}}U(x)=U_{\infty},
\end{align*}
for some constant $U_{\infty}\in\mathbb{R}\backslash\{0\}$. We also refer to \cite{MM,MN} for the investigation on the qualitative properties of minimizers of the fractional Hardy-Sobolev inequality.

Inspired by the aforementioned works, in this paper we intend to study the radial symmetry and exact asymptotic behavior of positive weak solutions of \eqref{equ:EL}. To illustrate our main results, we here briefly recall some known results that will be used in our paper.
For $r\in(0,\frac{N}{p-1})$ and $x\neq 0$, the power function $|x|^{-r}$ is a solution of the equation
\begin{align}\label{equ:prelim-purepower}
(-\Delta_p)^s(|\cdot|^{-r})(x)=\Lambda(r)|x|^{-ps-r(p-1)},
\end{align}
where
\begin{equation*}
  \Lambda(r):=2\int_1^\infty K(\sigma)\left(\sigma^{r}-1\right)^{p-1}\left(\sigma^{N-1-r(p-1)}-\sigma^{ps-1}\right)\diopsigma, \ \ \
  K(\sigma)=\int_{\mbS}\frac{\diop\mcH^{N-1}(\varpi)}{|\sigma e-\varpi|^{N+ps}},
\end{equation*}
$e\in\mbS$ is any fixed unit vector, and $\mcH^{N-1}$ is the $(N-1)$-dimensional Hausdorff measure on the unit sphere $\mbS$, see \cite{bib:AB2017,bib:TwoSided} for details. Denote $r_H=\frac{N-ps}{p}$, then for every $\mu\in(0,\mathcal{C}_{N,s,p})$ the equation $\Lambda(r)=\mu$ has exactly two roots $\mu_1<\mu_2$ in $(0,\frac{N-ps}{p-1}]$ satisfying
\begin{equation}\label{equ:prelim-exponents}
  0<\mu_1<r_H<\mu_2<\frac{N-ps}{p-1}.
\end{equation}
Consequently, the two pure powers $|x|^{-\mu_{1}}$ and $|x|^{-\mu_2}$ solve the homogeneous fractional Hardy equation
\begin{equation}\label{equ:H}\tag{H}
  (-\Delta_p)^s w=\mu\frac{w^{p-1}}{|x|^{ps}}\quad\text{in\ }\mbRN\setminus\{0\}.
\end{equation}

Our first main result concerns the radial symmetry of positive solutions of \eqref{equ:EL}, and the theorem reads as follows:
\begin{theorem}\label{thm:symmetry}
Assume that $N\geqslant 2$, $p>1$, $s\in(0,1)$ satisfying $ps<N$. Let $\mu\in[0,\mathcal{C}_{N,s,p})$ and $u\in\dot{W}^{s,p}(\mathbb{R}^{N})$ be a positive weak solution of \eqref{equ:EL}. Then there exist a point $x_0\in\mbRN$ and a strictly decreasing continuous function $v\colon(0,\infty)\to(0,\infty)$ such that $u(x)=v(|x-x_0|)$ for a.e.\ $x\in\mbRN$. In particular, if $\mu>0$, then $x_0=0$.
\end{theorem}

The radial symmetry of positive solutions of problem \eqref{equ:EL} has been studied in \cite{DMMS,V,bib:OSV2020,Sci} for $s=1$ and $1<p<N$ and in \cite{bib:OSV2020} for $s\in(0,1)$ and $p=2$, via the method of moving planes. As is well known, the methods of moving planes and moving spheres have been widely applied as a powerful tool to prove the symmetry and classification results for many important nonlinear elliptic problems. There are rich   literatures in this regard, here we just list part of them.
For instance, Lu and Zhu \cite{bib:LZ2011} used it to prove that, for an integral equation related to the Hardy--Sobolev inequality, every positive solution in the critical Lebesgue space is radially symmetric and strictly decreasing about the origin. Li \cite{bib:Li2004} developed the method of moving spheres for conformally invariant integral equations. Chen, Li and Li \cite{bib:CLL2017} developed a direct method of moving planes for the fractional Laplacian, and Chen and Li \cite{bib:CL2018} established maximum principles for the fractional $p$-Laplacian and derived the symmetry of $C^{1,1}_{\mathrm{loc}}$ solutions.
Furthermore, moving plane arguments also give the symmetry of positive solutions in the uniqueness results for nonlinear ground states of fractional Laplacians by Frank, Lenzmann and Silvestre, see \cite{bib:FL2013,bib:FLS2016}. Dipierro, Soave and Valdinoci \cite{bib:DSV2017} used the moving plane method to prove the monotonicity of solutions of fractional equations in coercive epigraphs, and Soave and Valdinoci \cite{bib:SV2019} used it to prove the radial symmetry of the set and of the solution for overdetermined problems for the fractional Laplacian in exterior and annular sets, etc.

Concerning equation \eqref{equ:EL}, unlike the local case, the methods of moving planes or moving spheres are no longer applicable for us to establish the symmetry results throughout the full range $1<p<\frac{N}{s}$ due to the lack of $C^{1,\alpha}$ regularity for solutions of the related fractional $p$-Laplacian problems. As a matter of fact, for solutions of the fractional $p$-Laplace equation $(-\Delta_{p})^{s}u=0$, Giovagnoli, Jesus and Silvestre \cite{bib:GJS2025} established the interior $C^{1,\alpha}$ regularity provided $2\leqslant p<\frac{2}{1-s}$. B\"ogelein, Duzaar, Liao, Molica Bisci and Servadei \cite{bib:BDLMS2025} obtained higher regularity in this range: for $p\geqslant2$ and $s>\frac{p-2}{p}$, which is equivalent to $p(1-s)<2$, the gradient of a locally bounded, local weak solution of $(-\Delta_p)^su=0$ belongs to $L^q_{\mathrm{loc}}$ for every finite $q\geqslant p$, and the solution is almost Lipschitz. Recently, the strong comparison principles and
symmetry of solutions for the general fractional $p$-Laplacian equation $(-\Delta_{p})^{s}u=f(u)$ with locally Lipschitz nonlinearity on bounded domains were investigated by Biswas, Roy and Sen in \cite{BRS}, where the authors derived the symmetry of $\mathcal{C}^{1}$ solutions of the previous equation provided $p>2$ and $p(1-s)<2$. It is worth pointing out that by using a novel almost-everywhere strong comparison principle, Ye and Zhang \cite{YZ} weakened the regularity requirements aforementioned and proved the symmetry result to the previous equation for negative nontrivial weak solutions when $1<p<\frac{2}{1-s}$ and for $\mathcal{C}(\mathbb{R}^{N})$ solutions if $p>2$.

To address this issue and establish the radial symmetry of positive weak solutions to \eqref{equ:EL} for all range of $p$, inspired by Brock's Steiner symmetrization \cite{bib:Brock1995,bib:Brock2000} and several recent works \cite{DV,bib:WX2026,bib:XY2026,Y} on the investigation for symmetry results of critical and subcritical problems, we use the Steiner symmetrization method to prove Theorem \ref{thm:symmetry}.
For the reader's convenience, we provide an outline of the proof:

(i) We introduce a continuous Steiner symmetrization in a fixed direction and then stretch the space by the factor $e^{t}$ in the same direction, obtaining a function $\mathsf{w}_t$. This combined deformation ensures that every superlevel set of $\mathsf{w}_t$ contains the corresponding superlevel set of $u$, with the added part remaining small and close to the original set;

(ii) We establish two-sided estimates for the energy difference $\mcE(\mathsf{w}_t)-\mcE(u)$ (see Section \ref{sec:symmetry}). If $u$ is not symmetric in the chosen direction, the strict gain from symmetrization yields $\mcA_e(u)\geqslant c_e>0$, where $\mcA_e(u)$ is the derivative of the energy under directional stretching. If $u$ is symmetric in that direction, the same argument gives $\mcA_e(u)\geqslant0$;

(iii) Since the equation is critical, the sum of $\mcA_e(u)$ over $N$ mutually orthogonal directions is zero. Consequently, $u$ must be symmetric in every direction, which implies its radial symmetry.
\vskip 0.2cm

In order to prove the exact asymptotic behaviors of positive weak solution $u$ of \eqref{equ:EL}, a key step is to classify the blow-up limits of rescaling the solution $S_{\rho}^{\mu_{1}}u(x)=\rho^{\mu_{1}}u(\rho x)$ and $S_{R}^{\mu_{2}}u(x)=R^{\mu_{2}}u(Rx)$ in $\mathbb{R}^{N}\backslash\{0\}$ as $\rho\rightarrow0$ and $R\rightarrow\infty$, respectively. These limit functions develop an isolated singularity at the origin and satisfy the homogeneous fractional equation \eqref{equ:H}, and moreover satisfy two-sided bounds by $|x|^{-\mu_1}$ or $|x|^{-\mu_2}$ inherited from \cite[Theorem~1.1]{bib:TwoSided}.
We would like to mention that the method based on the classification of blow-up limits has been successfully used in the study of the exact behavior of solutions of the local quasilinear equations at an isolated singularity. In this regard, we refer to the works of Friedman and V\'{e}ron \cite{FV},  Kichenassamy and V\'{e}ron \cite{KV}, V\'{e}ron \cite{Ver} and C\^{\i}rstea \cite{C}. In these works, the solutions are $\mathcal{C}^{1,\alpha}$ away from the singularity, and the strong comparison principle for the $p$-Laplacian used there requires a nonvanishing gradient.
Thus, our second goal is to classify positive weak solutions of \eqref{equ:H} that are globally comparable to $|x|^{-\mu_1}$ or $|x|^{-\mu_2}$.

\begin{theorem}\label{thm:liouville}
Let $r\in\{\mu_{1},\mu_2\}$ and let $w$ be a positive weak solution of \eqref{equ:H} such that
  \begin{equation*}
    c|x|^{-r}\leqslant w(x)\leqslant C|x|^{-r}\quad\text{for a.e. } x\in\mbRN\setminus\{0\}
  \end{equation*}
  for some constants $0<c\leqslant C<\infty$. Then there exists $A\in[c,C]$ such that $w(x)=A|x|^{-r}$ for a.e. $x\in\mbRN$.
\end{theorem}

For $s=1$, a classification result of this type was obtained by Esposito, Montoro, Sciunzi and Vuono \cite[Theorem~1.3]{bib:EMSV2024} for the homogeneous anisotropic Hardy equation
\begin{align*}
-\Delta_p^H v-\mu\frac{v^{p-1}}{H^\circ(x)^{p}}=0  \ \  \text{in}  \ \  \mbRN\setminus\{0\},
\end{align*}
where $1<p<N$, $0\leq\mu<\big(\frac{N-p}{p}\big)^{p}$, and $H^\circ$ is the dual norm of the Finsler norm $H$. Using a rescaling argument, the strong comparison principle and a truncation technique, the authors proved that a positive weak solution $v\in C^{1,\alpha}_{\mathrm{loc}}(\mbRN\setminus\{0\})$ that is globally comparable to $[H^\circ(x)]^{-\mu_i}$ and satisfies $|\nabla v(x)|\leqslant\hat C[H^\circ(x)]^{-\mu_i-1}$ is a constant multiple of $[H^\circ(x)]^{-\mu_i}$. Since the standard moving plane method is not available for a general anisotropic norm, such a classification is the key step to give the lower bounds for $|\nabla u|$ near the origin and at infinity, see \cite[Theorem~1.4]{bib:EMSV2024}.
Recently, under the pointwise bounds $C_{1}|x|^{-\gamma}\leq u(x)\leq C_{2}|x|^{-\gamma}$, with $C_{1}, C_{2}>0$ and $\gamma$ is a real root of the equation $|\gamma|^{p-2}\gamma(N-(a+1)p-(p-1)\gamma)=\mu$, Dutta and Thizy \cite[Theorem 1.4]{DT} established a complete classification for positive $C_{loc}^{1,\alpha}(\mathbb{R}^{N}\backslash\{0\})$ solution $u$ to the following quasi-linear elliptic Euler-Lagrange equations arising from the weighted
Hardy's inequality
\begin{align*}
-\text{div}\big(|x|^{-ap}|\nabla u|^{p-2}\nabla u\big)-\frac{\mu}{|x|^{(a+1)p}}u^{p-1}=0 \ \  \text{in}  \ \  \mbRN\setminus\{0\},
\end{align*}
where $a\in\mbR$ and $-\infty<\mu\leq|\frac{N-(a+1)p}{p}|^{p}$.
In contrast to the aforementioned works, in the proof of Theorem \ref{thm:liouville} neither $C^{1,\alpha}$ regularity nor gradient bounds are available for $w$.

\vskip 0.2cm
We next use Theorem~\ref{thm:liouville} to determine the exact asymptotic behavior of solutions of \eqref{equ:EL}.

\begin{theorem}\label{thm:exact}
Assume that $N\geqslant 2$, $p>1$, $s\in(0,1)$ satisfying $ps<N$ and let $u$ be a positive weak solution of \eqref{equ:EL}. Then $u$ has a representative which is continuous in $\mbRN\setminus\{0\}$, and there exist $A_0,A_\infty\in(0,\infty)$ such that this representative satisfies
  \begin{equation}\label{equ:exactlimits}
    \lim_{x\to 0}|x|^{\mu_{1}}u(x)=A_0   \ \ \ \text{and}  \ \ \
    \lim_{|x|\to\infty}|x|^{\mu_2}u(x)=A_\infty.
  \end{equation}
\end{theorem}

\begin{remark}
Theorem \ref{thm:exact} is a fractional counterpart of the exact asymptotics for the local problem \eqref{equ:localEL}, which follow from the radial analysis in \cite{AFP} combined with the symmetry result in \cite{bib:OSV2020}. It also complements the results of \cite{BMS} and \cite{GRSZ} on the exact asymptotic behaviors of extremals of the fractional Hardy-Sobolev inequalities to the case when $\mu>0$ and $p>1$. In our recent paper \cite{bib:TwoSided} we obtained the two-sided bounds
\begin{equation}\label{equ:prelim-twosided}
  C_u^{-1}\leqslant|x|^{\mu_1}\left(1+|x|\right)^{\mu_2-\mu_1}u(x)\leqslant C_u\quad\text{for a.e. }x\in\mbRN,
\end{equation}
for every positive weak solution $u$ of \eqref{equ:EL}, with a positive constant $C_{u}$ depending on $u$. This estimate  is one of the key ingredients in the proof of Theorem \ref{thm:exact}.
\end{remark}

We briefly describe the proof strategy for Theorem \ref{thm:exact}. Our strategy to prove \eqref{equ:exactlimits} is to show that the upper and lower limits of $|x|^{\mu_1}u(x)$ coincide as $x\rightarrow0$, the argument for the case at infinity is similar. To achieve this goal, we show two things. First, we prove that the ratio of the supremum to the infimum of $|x|^{\mu_1}u$ in a small punctured ball is bounded, up to a factor close to $1$, by the same ratio in an annulus whose ratio of radii is fixed. For that, we use a one-step comparison with a scale-covariant family of two-power barriers
\begin{equation*}
  |x|^{-\mu_1}\left[1\mp\hat\ve\left(\frac{|x|}{\rho}\right)^{\nu_0}\right],
\end{equation*}
which are strict super- and subsolutions of the homogeneous fractional Hardy equation \eqref{equ:H} near the origin. After division by the natural power of $|x|$, their Hardy residual and the bound for the error created by gluing them with $u$ depend on $\rho$ only through the ratio $\frac{|x|}{\rho}$, while the critical term becomes negligible as $\rho\to 0$. A single comparison therefore controls the supremum and the infimum of $|x|^{\mu_1}u$ in a small ball, up to factors $1\pm C\hat\ve$, by the supremum and the infimum of $|x|^{\mu_1}u$ in one annulus whose ratio of radii is fixed, see Proposition \ref{prop:onestep}.

The second step is to show that the ratio of the supremum to the infimum of $|x|^{\mu_1}u$ on the annulus tends to one as $\rho\to0^+$. By Lemma~\ref{lem:rescaled} and \cite[Theorem~1.1]{bib:TwoSided}, every subsequential limit of $S^{\mu_1}_\rho u$ is a positive weak solution of \eqref{equ:H} comparable to $|x|^{-\mu_1}$. Theorem~\ref{thm:liouville} identifies each limit as a constant multiple of this power, which yields the desired ratio by local uniform convergence (see Lemma~\ref{lem:asy-flat}).

\vskip 0.2cm
Finally, we compute the constants $A_0$ and $A_\infty$ in \eqref{equ:exactlimits} for $p=2$.

\begin{theorem}\label{thm:explicit}
Let $p=2$ and let $u$ be a positive weak solution of \eqref{equ:EL}. Then $\mu_2=N-2s-\mu_{1}$, the function $\Lambda$ is differentiable at $\mu_{1}$ with $\Lambda'(\mu_{1})>0$, and the constants in \eqref{equ:exactlimits} are
  \begin{equation*}
    A_0=\frac{1}{\omega_{N-1}\Lambda'(\mu_{1})}\int_{\mbRN}\frac{u(x)^{2_s^\ast-1}}{|x|^{\mu_2}}\diopx,
    \qquad
    A_\infty=\frac{1}{\omega_{N-1}\Lambda'(\mu_{1})}\int_{\mbRN}\frac{u(x)^{2_s^\ast-1}}{|x|^{\mu_{1}}}\diopx.
  \end{equation*}
\end{theorem}

The proof of Theorem \ref{thm:explicit} relies on the linearity of the operator for $p=2$. We test \eqref{equ:EL} with the pure power $|x|^{-\mu_2}$ cut off near the origin and near infinity. Since $|x|^{-\mu_2}$ solves \eqref{equ:H}, in the limit only the cut-off near the origin contributes, and Theorem \ref{thm:exact} turns this contribution into $A_0$ times an explicit constant. The constant $A_\infty$ is obtained in the same way, with the roles of $\mu_1$ and $\mu_2$ exchanged.

\vskip 0.2cm

The paper is organized as follows. Section \ref{sec:prelim} collects some known facts on the nonlocal pairing, the notion of weak solution of \eqref{equ:H}, interior H\"older regularity, and the compactness of rescaled solutions. Theorem \ref{thm:symmetry} is proved in Section \ref{sec:symmetry}, and Section \ref{sec:classification} is devoted to proving Theorem \ref{thm:liouville}. In Section \ref{sec:exact}, we prove Theorem \ref{thm:exact}, and the last section gives the proof of Theorem \ref{thm:explicit}.

\vskip 0.2cm
\noindent\textbf{Notation.} Throughout the paper, we denote by $\omega_{N-1}$ the surface measure of the unit sphere $\mbS$. $O(N)$ is the orthogonal group of real $N\times N$ matrices $O$ with $O^{\mathrm{T}}O=\mathrm{Id}$, where $O^{\mathrm{T}}$ is the transpose of $O$ and $\mathrm{Id}$ is the identity matrix.

For $r\in\mbR$, $t\in(0,\infty)$ and $x\in\mbRN$, we let $S^r_tf(x)=t^rf(tx)$.

For $x\in\mbRN$ and $r\in(0,\infty)$, we write $B(x,r):=\{y\in\mbRN\colon|y-x|<r\}$ and $B_r:=B(0,r)$. For $A,B\subset\mbRN$ we write $A\Subset B$ if $\ol A$ is a compact subset of $B$, and
\begin{equation*}
  k(x,y):=\frac{1}{|x-y|^{N+ps}},\qquad x\neq y .
\end{equation*}
We use $C$ and $c$ for positive constants that may vary from line to line, and we specify their dependence on the parameters where needed.
For $a\in\mbR$, we write $a_+:=\max\{a,0\}$.
For any measurable $f\colon\mbRN\to\mbR$, $z\in\mbRN$ and $R\in(0,\infty)$, the nonlocal tail of $f$ is
\begin{equation*}
  \Tail(f;z,R):=\left(R^{ps}\int_{\mbRN\setminus B(z,R)}\frac{|f(y)|^{p-1}}{|y-z|^{N+ps}}\diopy\right)^{\frac{1}{p-1}}.
\end{equation*}
For a set $E\subset\mbRN$, $\gamma\in(0,1]$ and $f\colon E\to\mbR$, $[f]_{C^\gamma(E)}:=\sup\{|f(x)-f(y)||x-y|^{-\gamma}\colon x,y\in E,\ x\neq y\}$.

\section{Preliminaries}\label{sec:prelim}
In this section we collect the preliminary results used in the rest of the paper. Section~\ref{sec:prelim-recall} recalls the function spaces, the two-sided bounds for solutions of \eqref{equ:EL}, and a comparison principle. Section~\ref{sec:prelim-pairing} gives the estimates needed to test equations locally. Section~\ref{sec:prelim-holder} proves interior H\"older bounds and compactness under rescaling.

\subsection{The space and some known results}\label{sec:prelim-recall}
For an open set $\Omega\subset\mbRN$, we denote by $W^{s,p}_{\mathrm{loc}}(\Omega)$ the space of measurable $f$ with $\int_U|f|^p\diopx+[f]_{W^{s,p}(U)}^p<\infty$ for every open $U\Subset\Omega$, where
\begin{equation*}
  [f]_{W^{s,p}(U)}:=\left(\int_U\int_U|f(x)-f(y)|^pk(x,y)\diopx\diopy\right)^{\frac{1}{p}}.
\end{equation*}
For $q\in[1,\infty]$, $L^q_{\mathrm{loc}}(\Omega)$ is the set of measurable $f$ with $f\in L^q(E)$ for every compact $E\subset\Omega$. Define $L^{p-1}_{ps}(\mbRN):=\left\{f\ \text{measurable}\colon\mathcal T(f)<\infty\right\}$, where
\begin{equation*}
  \mathcal T(f):=\int_{\mbRN}\frac{|f(y)|^{p-1}}{(1+|y|)^{N+ps}}\diopy.
\end{equation*}
For $z\in\mbRN$, $\rho\in(0,\infty)$, and $\beta\in\mbR$ (with $\beta>-ps$ in the first identity), polar coordinates give
\begin{equation}\label{equ:prelim-radialintegral}
  \int_{\{|y-z|\geqslant\rho\}}\frac{\diopy}{|y-z|^{\beta+N+ps}}=\frac{\omega_{N-1}}{\beta+ps}\,\rho^{-\beta-ps}, \ \
  \int_{B(z,\rho)}\frac{\diopy}{|y-z|^{\beta}}=\frac{\omega_{N-1}}{N-\beta}\,\rho^{N-\beta}\quad\text{if }\beta<N .
\end{equation}
Let $U$ be a bounded open set, $\gamma\in(s,1]$ and $M\in(0,\infty)$. If $|f(x)-f(y)|\leqslant M|x-y|^\gamma$ for $x,y\in U$, then
\begin{equation}\label{equ:prelim-holderenergy}
  [f]_{W^{s,p}(U)}^p\leqslant M^p\int_U\int_U|x-y|^{p\gamma-N-ps}\diopx\diopy<\infty .
\end{equation}
Indeed, $U\subset B(x,\diam U)$ for every $x\in U$. Applying the second identity in \eqref{equ:prelim-radialintegral} with $\beta=N-p(\gamma-s)$ gives
\begin{equation*}
  \int_U |x-y|^{p\gamma-N-ps}\diopy
  \leqslant \frac{\omega_{N-1}}{p(\gamma-s)}(\diam U)^{p(\gamma-s)}.
\end{equation*}
The bound is independent of $x$, so the double integral is finite.

We fix $\chi(x)=\ol\chi(|x|)$ with a nonincreasing function $\ol\chi\in C^\infty([0,\infty))$ such that $\ol\chi=1$ on $[0,1]$ and $\ol\chi=0$ on $[2,\infty)$. Then $\chi\in C^\infty(\mbRN)$ and $0\leqslant\chi\leqslant1$. For $\varrho\in(0,\infty)$ we write $\chi_\varrho:=\chi(\frac{\cdot}{\varrho})$.

We say that $u\in\mcD$ is a \emph{positive weak solution} of \eqref{equ:EL} if $u>0$ almost everywhere in $\mbRN$ and, for every $\vp\in\mcD$,
\begin{equation}\label{equ:weakEL}
  \begin{split}
    &\int_{\mbRN}\int_{\mbRN}J_p\left(u(x)-u(y)\right)\left(\vp(x)-\vp(y)\right)k(x,y)\diopx\diopy\\
    &\qquad=\mu\int_{\mbRN}\frac{u^{p-1}\vp}{|x|^{ps}}\diopx+\int_{\mbRN}u^{\pst-1}\vp\diopx,
  \end{split}
\end{equation}
where $J_p(t):=|t|^{p-2}t$ for $t\in\mbR\setminus\{0\}$ and $J_p(0):=0$. For measurable functions $f$ and $\vp$, we write $\langle(-\Delta_p)^sf,\vp\rangle$ for the double integral on the left-hand side of \eqref{equ:weakEL} with $f$ in place of $u$, whenever it is defined. The fractional $p$-Laplacian $(-\Delta_p)^s$ is defined pointwise as
\begin{equation}\label{equ:prelim-pointwise}
  (-\Delta_p)^s u(x):=\lim_{\ve\to 0^+}(-\Delta_p)^s_\ve u(x)=2\lim_{\ve\to 0^+}\int_{\{y\in\mbRN\colon |x-y|>\ve\}}\frac{J_p\left(u(x)-u(y)\right)}{|x-y|^{N+ps}}\diopy.
\end{equation}

\begin{lemma}\label{lem:prelim-Jp}
  Let $a,b\in\mbR$ and $c_p:=\max\{1,2^{p-2}\}$.
  \begin{enumerate}
    \item\label{item:prelim-Jpsum} $|a-b|^{p-1}\leqslant c_p\left(|a|^{p-1}+|b|^{p-1}\right)$.
    \item\label{item:prelim-Jpsmall} If $1<p\leqslant2$, then $|J_p(a+b)-J_p(a)|\leqslant 2^{2-p}|b|^{p-1}$.
    \item\label{item:prelim-Jplarge} If $p\geqslant2$, then $|J_p(a+b)-J_p(a)|\leqslant(p-1)\left(|a|+|b|\right)^{p-2}|b|\leqslant C_p\left(|a|^{p-2}|b|+|b|^{p-1}\right)$, where $C_p:=(p-1)\max\{1,2^{p-3}\}$ and $0^0:=1$.
  \end{enumerate}
\end{lemma}

\begin{lemma}\label{lem:prelim-antisym}
  Let $F$ and $\varkappa$ be real-valued measurable functions on $\mbRN\times\mbRN$ such that $F(y,x)=-F(x,y)$, $\varkappa\geqslant0$, and $\varkappa(y,x)=\varkappa(x,y)$, and let $\vp$ be a measurable function with
  \begin{equation*}
    \iint|F(x,y)||\vp(x)|\varkappa(x,y)\diopx\diopy<\infty.
  \end{equation*}
  Then
  \begin{equation*}
    \iint F(x,y)\left(\vp(x)-\vp(y)\right)\varkappa(x,y)\diopx\diopy=2\int_{\{\vp\neq0\}}\vp(x)\left(\int_{\mbRN}F(x,y)\varkappa(x,y)\diopy\right)\diopx,
  \end{equation*}
and all integrals converge absolutely (the inner one for a.e. $x$ with $\vp(x)\neq0$).
\end{lemma}
\begin{proof}
Exchanging $x$ and $y$ shows that the integral with $|\vp(y)|$ is also finite. Thus the double integral on the left converges absolutely, and Fubini's theorem gives absolute convergence of the inner integral for a.e. $x$ with $\vp(x)\neq0$. When we exchange $x$ and $y$ in the term with $\vp(y)$, antisymmetry gives
  \begin{equation*}
    \iint F(x,y)\vp(y)\varkappa(x,y)\diopx\diopy
    =-\iint F(x,y)\vp(x)\varkappa(x,y)\diopx\diopy.
  \end{equation*}
  Subtracting and applying Fubini's theorem proves Lemma~\ref{lem:prelim-antisym}.
\end{proof}

\begin{lemma}\label{lem:prelim-quotients}
  For $(a,b)\in(0,\infty)^2$ define
  \begin{equation*}
    G_1(a,b):=\frac{(a^p-b^p)_+}{a^{p-1}},\qquad G_2(a,b):=\frac{(a^p-b^p)_+}{b^{p-1}}.
  \end{equation*}
  For $L\geqslant1$ let $\Gamma_L:=\{(a,b)\in(0,\infty)^2\colon a\leqslant Lb\}$. For $(a,b),(a',b')\in(0,\infty)^2$ we have
  \begin{equation*}
    |G_1(a,b)-G_1(a',b')|\leqslant p(|a-a'|+|b-b'|),\qquad 0\leqslant G_1(a,b)\leqslant p(a-b)_+.
  \end{equation*}
  For $(a,b),(a',b')\in\Gamma_L$ we have
  \begin{equation*}
    |G_2(a,b)-G_2(a',b')|\leqslant pL^p(|a-a'|+|b-b'|),\qquad 0\leqslant G_2(a,b)\leqslant pL^p(a-b)_+.
  \end{equation*}
\end{lemma}
\begin{proof}
  Both functions equal $0$ on $\{a\leqslant b\}$. On $\{a>b\}$ we have
  \begin{equation*}
    \partial_aG_1=1+(p-1)\left(\frac{b}{a}\right)^p\in[1,p],
    \qquad
    \partial_bG_1=-p\left(\frac{b}{a}\right)^{p-1}\in[-p,0].
  \end{equation*}
  On $\{b<a\leqslant Lb\}$ the corresponding bounds are
  \begin{equation*}
    0\leqslant\partial_aG_2=p\left(\frac{a}{b}\right)^{p-1}\leqslant pL^{p-1},
    \qquad
    |\partial_bG_2|=(p-1)\left(\frac{a}{b}\right)^p+1\leqslant pL^p.
  \end{equation*}

  The functions $G_1$ and $G_2$ are continuous on the convex sets $(0,\infty)^2$ and $\Gamma_L$, respectively. Join two points of the relevant set by a segment. If the segment lies on the diagonal $\{a=b\}$, the function vanishes at both endpoints. Otherwise the segment meets the diagonal at most once. We integrate the derivative bounds along the part with $a>b$ and use that the function vanishes on the part with $a\leqslant b$. This gives the Lipschitz estimates.

  Since $L\geqslant1$, the point $(b,b)$ belongs to both domains. For $a>b$ the Lipschitz estimates with $(a',b')=(b,b)$ give the upper bounds by multiples of $a-b$. For $a\leqslant b$ both quotients equal $0$. This finishes the proof of Lemma~\ref{lem:prelim-quotients}.
\end{proof}

\begin{lemma}\label{lem:prelim-dilation}
  Let $F$ be measurable on $\mbRN$, $r\in\mbR$, $t\in(0,\infty)$, $O\in O(N)$, $x\in\mbRN$, and $\ve>0$. If $(-\Delta_p)^s_{t\ve}F(tOx)$ is defined, then so is $(-\Delta_p)^s_\ve\big(S^r_t(F\circ O)\big)(x)$, and
  \begin{equation*}
    (-\Delta_p)^s_\ve\big(S^r_t(F\circ O)\big)(x)=t^{r(p-1)+ps}(-\Delta_p)^s_{t\ve}F(tOx).
  \end{equation*}
  Consequently, if the limit defining $(-\Delta_p)^sF(tOx)$ exists, then the limit defining $(-\Delta_p)^s\big(S^r_t(F\circ O)\big)(x)$ exists and equals $t^{r(p-1)+ps}(-\Delta_p)^sF(tOx)$.
\end{lemma}
\begin{proof}
   Let $G:=S^r_t(F\circ O)$, so $G(y)=t^rF(tOy)$. The substitution $y'=tOy$ sends $\{|x-y|>\ve\}$ onto $\{|tOx-y'|>t\ve\}$. It gives $\diopy=t^{-N}\diop y'$ and $k(x,y)=t^{N+ps}k(tOx,y')$. By the $(p-1)$-homogeneity of $J_p$,
  \begin{align*}
    (-\Delta_p)^s_\ve G(x)
    &=2t^{r(p-1)+ps}\int_{\{|tOx-y'|>t\ve\}}
      J_p\left(F(tOx)-F(y')\right)k(tOx,y')\diop y'\\
    &=t^{r(p-1)+ps}(-\Delta_p)^s_{t\ve}F(tOx).
  \end{align*}
  The same substitution with absolute values gives absolute convergence. Letting $\ve\to0^+$ proves the assertion about the pointwise limits and finishes the proof of Lemma~\ref{lem:prelim-dilation}.
\end{proof}

In light of \cite[Theorem~1.1]{bib:TwoSided}, every positive weak solution $u$ of \eqref{equ:EL} satisfies \eqref{equ:prelim-twosided} for some $C_u\geqslant1$. To obtain bounds on the two sides of the unit sphere, use
\begin{equation*}
  1\leqslant\frac{1+|x|}{\max\{1,|x|\}}\leqslant2.
\end{equation*}
After enlarging $C_u$, we have both \eqref{equ:prelim-twosided} and
\begin{equation}\label{equ:prelim-regionbounds}
  \begin{gathered}
    C_u^{-1}|x|^{-\mu_1}\leqslant u(x)\leqslant C_u|x|^{-\mu_1}\quad\text{for a.e. }x\in B_1,\\
    C_u^{-1}|x|^{-\mu_2}\leqslant u(x)\leqslant C_u|x|^{-\mu_2}\quad\text{for a.e. }x\in\mbRN\setminus B_1.
  \end{gathered}
\end{equation}
We also use a coarser estimate for the critical term, which follows from \cite[Lemma~4.2]{bib:TwoSided}. There is $\delta_1>0$, depending only on $N$, $s$, $p$, and $\mu$, with the following property. Set $\delta_\ast:=\delta_1(\pst-p)$. For every positive weak solution $u$ of \eqref{equ:EL}, there exist $\rho_1\in(0,1)$, $R_1\in(1,\infty)$, and $C_{\mathrm c}\in(0,\infty)$ such that
\begin{equation}\label{equ:prelim-coarse}
  \begin{aligned}
    u(x)^{\pst-p}&\leqslant C_{\mathrm c}|x|^{-ps+\delta_\ast}
      &&\text{for a.e. }0<|x|<\rho_1,\\
    u(x)^{\pst-p}&\leqslant C_{\mathrm c}|x|^{-ps-\delta_\ast}
      &&\text{for a.e. }|x|>R_1.
  \end{aligned}
\end{equation}
Finally, let us recall the comparison principle of \cite[Lemma~2.8]{bib:TwoSided}. A potential $V=\mu|x|^{-ps}+a$ with $0\leqslant a\in L^{\frac{N}{ps}}(\mbRN)$ is called \emph{admissible}. For an open set $\Omega\subset\mbRN$ and $\delta>0$ we write $\Omega_\delta:=\{x\in\Omega\colon\dist(x,\mbRN\setminus\Omega)>\delta\}$, with $\Omega_\delta:=\mbRN$ if $\Omega=\mbRN$.

\begin{lemma}[{\cite[Lemma~2.8]{bib:TwoSided}}]\label{lem:prelim-comparison}
Let $\Omega\subset\mbRN$ be an open set, let $V$ be an admissible potential, and let $f_1,f_2\in\mcD$ with $f_1\geqslant 0$ and $f_2>0$ a.e. in $\mbRN$. Assume that $f_1$ is a weak subsolution and $f_2$ is a weak supersolution of $(-\Delta_p)^sf=Vf^{p-1}$ in $\Omega$ in the sense of \cite[Definition~2.5]{bib:TwoSided}, that $f_1\leqslant f_2$ a.e. in $\mbRN\setminus\Omega_\delta$ for some $\delta>0$, and that the set $\{x\in\mbRN\setminus\Omega\colon f_1(x)<f_2(x)\}$ has positive measure. Then $f_1\leqslant f_2$ a.e. in $\mbRN$.
\end{lemma}

\subsection{Pairings, tails, and weak solutions of the homogeneous equation}\label{sec:prelim-pairing}\label{sec:prelim-weak}
On bounded open sets we use the following local notions of test functions and of weak sub- and supersolutions.

\begin{definition}\label{def:prelim-local}
  Let $\Omega\subset\mbRN$ be a bounded open set.
  \begin{enumerate}
    \item A measurable $f$ is \emph{admissible for $\Omega$ with respect to $U$} if $U$ is a bounded open set with $\Omega\Subset U$, $f\in L^p(U)$, $[f]_{W^{s,p}(U)}<\infty$, and $\mathcal T(f)<\infty$.
    \item $Y(\Omega)$ is the set of $\vp\in L^p(\mbRN)$ with $\semi{\vp}<\infty$ and $\vp=0$ a.e. outside a compact subset of $\Omega$; $Y_+(\Omega)$ is the set of its nonnegative elements.
    \item Let $V\in L^\infty(\Omega)$ and let $f\geqslant 0$ be admissible for $\Omega$. Then $f$ is a \emph{local weak subsolution} (\emph{local weak supersolution}) of $(-\Delta_p)^sf=Vf^{p-1}$ in $\Omega$ if $\langle(-\Delta_p)^sf,\vp\rangle\leqslant\int_\Omega Vf^{p-1}\vp$ (respectively $\geqslant$) for any $\vp\in Y_+(\Omega)$.
  \end{enumerate}
\end{definition}

The following lemma controls the pairing $\langle(-\Delta_p)^sf,\vp\rangle$ by local energy and by $\mathcal T$.

\begin{lemma}\label{lem:prelim-pairing}
  Let $U\subset\mbRN$ be a bounded open set, let $E\subset U$ be a nonempty compact set, $\delta_E:=\dist(E,\mbRN\setminus U)$, and $M_E:=\max_{x\in E}|x|$.
  \begin{enumerate}
    \item\label{item:prelim-pairfar} $|x-y|\geqslant c_E(1+|y|)$ for $x\in E$ and $y\in\mbRN\setminus U$, where $c_E:=\min\{\frac{\delta_E}{2M_E+2},\frac14\}$.
    \item\label{item:prelim-pairbound} Let $f$ be admissible with respect to $U$, that is, $f\in L^p(U)$, $[f]_{W^{s,p}(U)}<\infty$, and $\mathcal T(f)<\infty$. Let $\vp\in L^p(\mbRN)$ with $\semi{\vp}<\infty$ and $\vp=0$ a.e. in $\mbRN\setminus E$. Then $\int_{\mbRN}|f|^{p-1}|\vp|\diopx<\infty$, the double integral defining $\langle(-\Delta_p)^sf,\vp\rangle$ converges absolutely, and
    \begin{equation}\label{equ:prelim-pairingbound}
      \begin{split}
        &\int_{\mbRN}\int_{\mbRN}|f(x)-f(y)|^{p-1}|\vp(x)-\vp(y)|\,k(x,y)\diopx\diopy\\
        &\qquad\leqslant[f]_{W^{s,p}(U)}^{p-1}\semi{\vp}+C\left(\norm{f}_{L^p(U)}^{p-1}+\mathcal T(f)\right)\norm{\vp}_{L^p(\mbRN)},
      \end{split}
    \end{equation}
    with $C$ depending only on $N$, $s$, $p$, $\delta_E$, and $M_E$.
    \item\label{item:prelim-pairmember} If $h$ is measurable, $h=0$ a.e. in $\mbRN\setminus E$, $h\in L^p(U)$, and $[h]_{W^{s,p}(U)}<\infty$, then $\semi{h}^p\leqslant[h]_{W^{s,p}(U)}^p+\frac{2\omega_{N-1}}{ps}\delta_E^{-ps}\norm{h}_{L^p(E)}^p$; in particular $h\in Y(\Omega)$ for every bounded open $\Omega\supset E$.
  \end{enumerate}
\end{lemma}
\begin{proof}
  Since $E$ is nonempty, $M_E$ and $c_E$ are well defined. If a function vanishes a.e., the conclusions of \ref{item:prelim-pairbound} and \ref{item:prelim-pairmember} for it are trivial. Hence, whenever this lemma is applied below, we may take $E$ nonempty.

  \ref{item:prelim-pairfar} Let $x\in E$ and $y\notin U$. If $|y|<2M_E+1$, then
  \begin{equation*}
    |x-y|\geqslant\delta_E\geqslant\frac{\delta_E}{2M_E+2}(1+|y|).
  \end{equation*}
  If $|y|\geqslant2M_E+1$, then $|x-y|\geqslant |y|-M_E\geqslant\frac{|y|}{2}\geqslant\frac{1+|y|}{4}$.

  \ref{item:prelim-pairbound} H\"older's inequality on the support of $\vp$ gives
  \begin{equation*}
    \int_{\mbRN}|f|^{p-1}|\vp|\diopx
    \leqslant\norm{f}_{L^p(U)}^{p-1}\norm{\vp}_{L^p(\mbRN)}.
  \end{equation*}
  In the double integral in \eqref{equ:prelim-pairingbound}, the integrand equals $0$ when both variables lie outside $U$. On $U\times U$, H\"older's inequality with exponents $\frac{p}{p-1}$ and $p$ bounds the contribution by $[f]_{W^{s,p}(U)}^{p-1}\semi{\vp}$.

  The remaining contribution is twice the integral over $E\times(\mbRN\setminus U)$ by symmetry and the support condition. On that product, $|\vp(x)-\vp(y)|=|\vp(x)|$ a.e. and $|x-y|\geqslant\delta_E$. Lemma~\ref{lem:prelim-Jp}\ref{item:prelim-Jpsum} and \ref{item:prelim-pairfar} bound the integral over this product by
  \begin{equation*}
    c_p\frac{\omega_{N-1}}{ps}\delta_E^{-ps}\int_E |f(x)|^{p-1}|\vp(x)|\diopx
    +c_pc_E^{-N-ps}\mathcal T(f)\int_E|\vp(x)|\diopx.
  \end{equation*}
  Here the first coefficient comes from integrating $k(x,\cdot)$ over $\{|x-y|\geqslant\delta_E\}$ using \eqref{equ:prelim-radialintegral}. Since $E\subset\ol{B_{M_E}}$, H\"older's inequality gives $\int_E|\vp|\diopx\leqslant |B_1|^{\frac{p-1}{p}}M_E^{\frac{N(p-1)}{p}}\norm{\vp}_{L^p(\mbRN)}$. These bounds give \eqref{equ:prelim-pairingbound} with the stated dependence. The absolute convergence of this double integral follows because $|J_p(f(x)-f(y))|=|f(x)-f(y)|^{p-1}$.

  \ref{item:prelim-pairmember} The integrand of $\semi{h}^p$ equals $0$ a.e. when both points lie outside $U$. The two contributions with one point outside $U$ are equal. In the contribution with $y\notin U$, only $x\in E$ matters and $|x-y|\geqslant\delta_E$. Thus
  \begin{align*}
    \semi{h}^p
    &\leqslant [h]_{W^{s,p}(U)}^p
      +2\int_E |h(x)|^p\int_{\{|x-y|\geqslant\delta_E\}}k(x,y)\diopy\diopx\\
    &=[h]_{W^{s,p}(U)}^p+\frac{2\omega_{N-1}}{ps}\delta_E^{-ps}\norm{h}_{L^p(E)}^p,
  \end{align*}
  where the last identity follows from \eqref{equ:prelim-radialintegral}. Also $h\in L^p(\mbRN)$ since it equals $0$ a.e. outside $E\subset U$. Hence $h\in Y(\Omega)$ for every bounded open set $\Omega\supset E$. This finishes the proof of Lemma~\ref{lem:prelim-pairing}.
\end{proof}

Let $\Omega\subset\mbRN$ be open and let $f\in W^{s,p}_{\mathrm{loc}}(\Omega)\cap L^{p-1}_{ps}(\mbRN)$. Suppose that $\vp\in L^p(\mbRN)$ has $\semi{\vp}<\infty$ and equals $0$ a.e. outside a compact set $E\subset\Omega$. Choose $d>0$ with $\{x\colon\dist(x,E)\leqslant 2d\}\subset\Omega$ and set $U:=\{x\colon\dist(x,E)<d\}$. Then $U$ is bounded and $U\Subset\Omega$. Lemma~\ref{lem:prelim-pairing}\ref{item:prelim-pairbound} applies to $f$ and $\vp$ and gives absolute convergence of $\langle(-\Delta_p)^sf,\vp\rangle$ and $\int_{\mbRN}|f|^{p-1}|\vp|\diopx$. In particular, these conclusions hold for $\vp\in C_\mathrm{c}^\infty(\Omega)$.

If $f$ is admissible for $\Omega$ with respect to $U$ and $\vp\in Y(\Omega)$, the same estimate applies with the compact set $E\subset\Omega$ outside which $\vp$ equals $0$ a.e. For $V\in L^\infty(\Omega)$, the integral $\int_\Omega Vf^{p-1}\vp\diopx$ in Definition~\ref{def:prelim-local} is finite by H\"older's inequality, since $f^{p-1}\in L^{\frac{p}{p-1}}(U)$ for nonnegative $f$.

\begin{lemma}\label{lem:prelim-tails}
  \begin{enumerate}
    \item\label{item:prelim-tailsD} Every $f\in\mcD$ belongs to $W^{s,p}_{\mathrm{loc}}(\mbRN)$, $[f]_{W^{s,p}(U)}\leqslant\semi f$ for every open $U$, and $\mathcal T(f)\leqslant C(N,s,p)\norm{f}_{L^{\pst}(\mbRN)}^{p-1}$.
    \item\label{item:prelim-tailspower} Let $r\in(0,\frac{N}{p-1})$ and $C_0\in(0,\infty)$. Every measurable $f$ with $|f(x)|\leqslant C_0|x|^{-r}$ for a.e. $x$ satisfies $\mathcal T(f)\leqslant C_0^{p-1}\int_{\mbRN}|y|^{-r(p-1)}(1+|y|)^{-N-ps}\diopy<\infty$. Moreover, for every compact $E\subset\mbRNo$ and $\rho\in(0,\infty)$,
    \begin{equation}\label{equ:prelim-powertail}
      \sup_{x\in E}\int_{\mbRN\setminus B(x,\rho)}\frac{1+|y|^{-r(p-1)}}{|x-y|^{N+ps}}\diopy<\infty .
    \end{equation}
    \item\label{item:prelim-tailsshift} If $\mathcal T(f)<\infty$, then $\Tail(f;z,R)<\infty$ for all $z\in\mbRN$ and $R>0$. If moreover $f\in L^\infty(B(z,R))$, $|\xi-z|\leqslant\frac R2$, and $\varrho>0$, then
    \begin{equation}\label{equ:prelim-tailshift}
      \Tail(f;\xi,\varrho)^{p-1}\leqslant\frac{\omega_{N-1}}{ps}\norm{f}_{L^\infty(B(z,R))}^{p-1}+2^{N+ps}\left(\frac{\varrho}{R}\right)^{ps}\Tail(f;z,R)^{p-1}.
    \end{equation}
  \end{enumerate}
\end{lemma}
\begin{proof}
  \ref{item:prelim-tailsD} If $f\in\mcD$, then $f\in L^{\pst}(\mbRN)$ and $\semi{f}<\infty$ by \cite[(2.1)]{bib:TwoSided}. Since $\pst>p$, we have $f\in L^p(U)$ for bounded $U$. The local seminorm is at most $\semi{f}$ by restriction of the integral. H\"older's inequality gives
  \begin{equation*}
    \mathcal T(f)\leqslant
    \norm{f}_{L^{\pst}(\mbRN)}^{p-1}
    \left(\int_{\mbRN}(1+|y|)^{-\frac{(N+ps)\pst}{\pst-p+1}}\diopy\right)^{\frac{\pst-p+1}{\pst}}.
  \end{equation*}
  The exponent of decay exceeds $N$ because $\frac{\pst}{\pst-p+1}\geqslant1$.

  \ref{item:prelim-tailspower} Insert the power bound for $f$ into $\mathcal T(f)$. The resulting weight is integrable near the origin because $r(p-1)<N$. At infinity it is bounded by $|y|^{-r(p-1)-N-ps}$, which is integrable since $r(p-1)+ps>0$.

  To prove \eqref{equ:prelim-powertail}, let $\kappa:=\dist(0,E)>0$. For $x\in E$ and $y\in B_{\frac{\kappa}{2}}$, we have $|x-y|\geqslant\frac{\kappa}{2}$. Hence
  \begin{equation*}
    \int_{B_{\frac{\kappa}{2}}\setminus B(x,\rho)}
      \left(1+|y|^{-r(p-1)}\right)k(x,y)\diopy
    \leqslant \left(\frac{\kappa}{2}\right)^{-N-ps}
      \int_{B_{\frac{\kappa}{2}}}\left(1+|y|^{-r(p-1)}\right)\diopy.
  \end{equation*}
  On $\mbRN\setminus B_{\frac{\kappa}{2}}$ the weight $1+|y|^{-r(p-1)}$ is at most $1+(\frac{\kappa}{2})^{-r(p-1)}$. Integrating the kernel there over $|x-y|\geqslant\rho$ gives a bound by this constant times $\frac{\omega_{N-1}}{ps}\rho^{-ps}$ by \eqref{equ:prelim-radialintegral}. Both bounds are finite and independent of $x$.

  \ref{item:prelim-tailsshift} On $\{|y-z|\geqslant R\}$, we have $1+|y|\leqslant(1+\frac{1+|z|}{R})|y-z|$. It follows that
  \begin{equation*}
    \Tail(f;z,R)^{p-1}
    \leqslant R^{ps}\left(1+\frac{1+|z|}{R}\right)^{N+ps}\mathcal T(f)<\infty.
  \end{equation*}
  For the shifted tail, split $\mbRN\setminus B(\xi,\varrho)$ into its intersections with $B(z,R)$ and $\mbRN\setminus B(z,R)$. On the first set we use the essential bound for $f$ on $B(z,R)$ and
  \begin{equation*}
    \varrho^{ps}\int_{\{|y-\xi|\geqslant\varrho\}}k(\xi,y)\diopy
    =\frac{\omega_{N-1}}{ps}.
  \end{equation*}
  On the second set, $|y-z|\geqslant R\geqslant2|\xi-z|$ gives $|y-\xi|\geqslant\frac{|y-z|}{2}$. Thus its contribution is at most
  \begin{equation*}
    2^{N+ps}\varrho^{ps}\int_{\mbRN\setminus B(z,R)}|f(y)|^{p-1}k(z,y)\diopy
    =2^{N+ps}\left(\frac{\varrho}{R}\right)^{ps}\Tail(f;z,R)^{p-1}.
  \end{equation*}
  Adding the two contributions proves \eqref{equ:prelim-tailshift} and finishes the proof of Lemma~\ref{lem:prelim-tails}.
\end{proof}

\begin{lemma}\label{lem:prelim-testclass}
  Let $\Omega\subset\mbRN$ be open, let $f\in W^{s,p}_{\mathrm{loc}}(\Omega)\cap L^{p-1}_{ps}(\mbRN)$, and let $F\in L^{\frac{p}{p-1}}_{\mathrm{loc}}(\Omega)$. Assume that $\langle(-\Delta_p)^sf,\vp\rangle\leqslant\int_\Omega F\vp\diopx$ for every nonnegative $\vp\in C_\mathrm{c}^\infty(\Omega)$. Then the same inequality holds for every nonnegative $\vp\in L^p(\mbRN)$ with $\semi{\vp}<\infty$ that equals $0$ a.e. outside a compact subset of $\Omega$. The analogous assertion holds with ``$\geqslant$''. If equality holds for every $\vp\in C_\mathrm{c}^\infty(\Omega)$, it also holds for every $\vp$ of arbitrary sign in the larger class.
\end{lemma}
\begin{proof}
  \textbf{Step 1.} Let $\vp$ be nonnegative with $\vp\in L^p(\mbRN)$ and $\semi{\vp}<\infty$, and suppose that it equals $0$ a.e. outside a compact set $E\subset\Omega$. Set $\delta:=\frac{1}{3}\dist(E,\mbRN\setminus\Omega)$ if $\Omega\neq\mbRN$, and set $\delta:=1$ otherwise. Let
  \begin{equation*}
    E':=\{x\colon\dist(x,E)\leqslant\delta\},\qquad
    U:=\{x\colon\dist(x,E)<2\delta\}.
  \end{equation*}
  Then $E'$ is compact, $E'\subset U$, and $U\Subset\Omega$. In particular, $f$ is admissible with respect to $U$ and $F\in L^{\frac{p}{p-1}}(E')$.

  Choose a nonnegative $\eta\in C_\mathrm{c}^\infty(B_1)$ with $\int_{\mbRN}\eta\diopx=1$. For $j>\frac{1}{\delta}$ let $\eta_j:=j^N\eta(j\,\cdot)$ and $\vp_j:=\vp\ast\eta_j$. Then $\vp_j$ is nonnegative, belongs to $C_\mathrm{c}^\infty(\Omega)$, and equals $0$ outside $E'$. Moreover, $\vp_j\to\vp$ in $L^p(\mbRN)$.

  \textbf{Step 2.} To obtain convergence in the seminorm, set $\Phi(x,y):=(\vp(x)-\vp(y))k(x,y)^{\frac{1}{p}}$. We have $\norm{\Phi}_{L^p(\mbR^{2N})}=\semi{\vp}$. Since the kernel is invariant under simultaneous translations,
  \begin{equation*}
    \left(\vp_j(x)-\vp_j(y)\right)k(x,y)^{\frac{1}{p}}-\Phi(x,y)
    =\int_{\mbRN}\eta_j(z)\left(\Phi(x-z,y-z)-\Phi(x,y)\right)\diop z .
  \end{equation*}
  Minkowski's integral inequality gives
  \begin{equation*}
    \semi{\vp_j-\vp}
    \leqslant\sup_{|z|\leqslant\frac{1}{j}}
       \norm{\Phi(\cdot-z,\cdot-z)-\Phi}_{L^p(\mbR^{2N})}
    \longrightarrow0
  \end{equation*}
  by continuity of translations in $L^p(\mbR^{2N})$.

  \textbf{Step 3.} The difference $\vp_j-\vp$ equals $0$ a.e. outside $E'$. Applying \eqref{equ:prelim-pairingbound} to this difference gives
  \begin{align*}
    &\left|\langle(-\Delta_p)^sf,\vp_j\rangle-\langle(-\Delta_p)^sf,\vp\rangle\right|\\
    &\qquad\leqslant [f]_{W^{s,p}(U)}^{p-1}\semi{\vp_j-\vp}
     +C\left(\norm{f}_{L^p(U)}^{p-1}+\mathcal T(f)\right)
      \norm{\vp_j-\vp}_{L^p(\mbRN)}\longrightarrow0.
  \end{align*}
  Also
  \begin{equation*}
    \left|\int_\Omega F(\vp_j-\vp)\diopx\right|
    \leqslant\norm{F}_{L^{\frac{p}{p-1}}(E')}\norm{\vp_j-\vp}_{L^p(\mbRN)}\longrightarrow0.
  \end{equation*}
  We can therefore pass to the limit in either weak inequality.

  If equality holds for all smooth tests, the two inequalities give equality for nonnegative tests in the larger class. For an arbitrary test in that class, its positive and negative parts $\vp_\pm:=\max\{\pm\vp,0\}$ have the same support property and satisfy $|\vp_\pm(x)-\vp_\pm(y)|\leqslant|\vp(x)-\vp(y)|$. Apply the equality to $\vp_+$ and $\vp_-$ and subtract. This finishes the proof of Lemma~\ref{lem:prelim-testclass}.
\end{proof}

The next lemma passes from truncated test functions to indicator functions.

\begin{lemma}\label{lem:prelim-truncation}
  Let $U\subset\mbRN$ be a bounded open set, let $f_1,f_2$ be admissible with respect to $U$, and let $\eta\in C_\mathrm{c}^\infty(U)$ with $0\leqslant\eta\leqslant1$. Let $W:=f_1-f_2$,
  \begin{equation*}
    \mathcal{J}(x,y):=J_p\left(f_1(x)-f_1(y)\right)-J_p\left(f_2(x)-f_2(y)\right),
  \end{equation*}
  and, for $\ve>0$, $\theta_\ve(t):=\min\{1,(1-\frac{t}{\ve})_+\}$, $\vp_\ve:=\eta\,\theta_\ve(W)$, $\vp_0:=\eta\mathbf 1_{\{W\leqslant0\}}$. Then $\vp_\ve\in Y_+(U)$ and $\vp_\ve=0$ outside $\supp\eta$. If
  \begin{equation*}
    \liminf_{\ve\to0^+}\left(\langle(-\Delta_p)^sf_1,\vp_\ve\rangle-\langle(-\Delta_p)^sf_2,\vp_\ve\rangle\right)>-\infty,
  \end{equation*}
  then $\iint|\mathcal{J}(x,y)||\vp_0(x)-\vp_0(y)|k(x,y)\diopx\diopy<\infty$ and
  \begin{equation*}
    \limsup_{\ve\to0^+}\left(\langle(-\Delta_p)^sf_1,\vp_\ve\rangle-\langle(-\Delta_p)^sf_2,\vp_\ve\rangle\right)\leqslant\iint\mathcal{J}(x,y)\left(\vp_0(x)-\vp_0(y)\right)k(x,y)\diopx\diopy .
  \end{equation*}
\end{lemma}
\begin{proof}
  We first check the test functions. We then split the difference of the pairings into a term with a sign and a term with an integrable majorant.

  \textbf{Step 1.} Let $E:=\supp\eta$, $h_\ve:=\theta_\ve(W)$ for $\ve>0$, and $h_0:=\mathbf 1_{\{W\leqslant0\}}$. Then $\vp_\ve=\eta h_\ve$ for $\ve\geqslant0$. For $\ve>0$, the map $\theta_\ve$ takes values in $[0,1]$ and is Lipschitz with constant $\frac{1}{\ve}$. Thus $0\leqslant\vp_\ve\leqslant\eta$, and
  \begin{align*}
    |\vp_\ve(x)-\vp_\ve(y)|
    &\leqslant|\eta(x)-\eta(y)|h_\ve(x)+\eta(y)|h_\ve(x)-h_\ve(y)|\\
    &\leqslant|\eta(x)-\eta(y)|+\frac{1}{\ve}|W(x)-W(y)|.
  \end{align*}
  Consequently $[\vp_\ve]_{W^{s,p}(U)}\leqslant[\eta]_{W^{s,p}(U)}+\frac{1}{\ve}([f_1]_{W^{s,p}(U)}+[f_2]_{W^{s,p}(U)})<\infty$. The function $\vp_\ve$ is bounded and equals $0$ outside $E$. Lemma~\ref{lem:prelim-pairing}\ref{item:prelim-pairmember} gives $\vp_\ve\in Y_+(U)$.

  \textbf{Step 2.} By Lemma~\ref{lem:prelim-pairing}\ref{item:prelim-pairbound}, both pairings with $\vp_\ve$ converge absolutely for $\ve>0$. Their difference is the integral of $\mathcal J(x,y)(\vp_\ve(x)-\vp_\ve(y))k(x,y)$. For $\ve\geqslant0$ use the decomposition
  \begin{equation*}
    \vp_\ve(x)-\vp_\ve(y)
    =\frac{\eta(x)+\eta(y)}{2}\left(h_\ve(x)-h_\ve(y)\right)
     +\frac{h_\ve(x)+h_\ve(y)}{2}\left(\eta(x)-\eta(y)\right).
  \end{equation*}
  Denote the two terms after multiplication by $\mathcal J(x,y)k(x,y)$ by $a_\ve$ and $b_\ve$, respectively. The sign of $\mathcal J(x,y)$ is the sign of $W(x)-W(y)$ because $J_p$ is strictly increasing. The maps $\theta_\ve$ for $\ve>0$ and $\mathbf 1_{(-\infty,0]}$ are nonincreasing. Together with $\eta\geqslant0$, this gives $a_\ve\leqslant0$ for every $\ve\geqslant0$.

  Since $0\leqslant h_\ve\leqslant1$, we have $|b_\ve|\leqslant\mathfrak b$ for every $\ve\geqslant0$, where
  \begin{equation*}
    \mathfrak b(x,y):=\left(|f_1(x)-f_1(y)|^{p-1}+|f_2(x)-f_2(y)|^{p-1}\right)
       |\eta(x)-\eta(y)|\,k(x,y).
  \end{equation*}
  This majorant is integrable by \eqref{equ:prelim-pairingbound} applied to $f_1$ and $f_2$ with test function $\eta$. For $\ve>0$, integrability of the full difference and of $b_\ve$ gives integrability of $a_\ve$.

  \textbf{Step 3.} For each $t\in\mbR$ we have $\theta_\ve(t)\to\mathbf 1_{(-\infty,0]}(t)$ as $\ve\to0^+$. In fact, $\theta_\ve(t)=1$ for $t\leqslant0$, and for $t>0$ it equals $0$ once $\ve<t$. Thus $a_\ve\to a_0$ and $b_\ve\to b_0$ pointwise. Dominated convergence gives $\iint b_\ve\to\iint b_0$. Fatou's lemma applied to $-a_\ve\geqslant0$ gives $\limsup_{\ve\to0^+}\iint a_\ve\leqslant\iint a_0$. Consequently,
  \begin{equation*}
    \limsup_{\ve\to0^+}
      \left(\langle(-\Delta_p)^sf_1,\vp_\ve\rangle-\langle(-\Delta_p)^sf_2,\vp_\ve\rangle\right)
    \leqslant\iint a_0+\iint b_0.
  \end{equation*}
  The hypothesis bounds the left-hand side from below by a number greater than $-\infty$, and $\iint b_0$ is finite. Since $a_0\leqslant0$, we obtain $\iint|a_0|<\infty$. We also have
  \begin{equation*}
    \iint|\mathcal J(x,y)||\vp_0(x)-\vp_0(y)|k(x,y)\diopx\diopy
    \leqslant\iint(|a_0|+|b_0|)<\infty.
  \end{equation*}
  Substituting $a_0+b_0=\mathcal J(x,y)(\vp_0(x)-\vp_0(y))k(x,y)$ into the upper limit inequality finishes the proof of Lemma~\ref{lem:prelim-truncation}.
\end{proof}

We use the following notion of solution of \eqref{equ:H}.

\begin{definition}\label{def:Hsolution}
  Let $U\subset\mbRNo$ be open, and let $w\in W^{s,p}_{\mathrm{loc}}(\mbRNo)\cap L^{p-1}_{ps}(\mbRN)$ be nonnegative. We say that $w$ is a \emph{weak solution} of \eqref{equ:H} in $U$ if
  \begin{equation}\label{equ:prelim-weakH}
    \langle(-\Delta_p)^sw,\vp\rangle=\mu\int_{\mbRN}\frac{w(x)^{p-1}\vp(x)}{|x|^{ps}}\diopx\quad\text{for any }\vp\in C_\mathrm{c}^\infty(U),
  \end{equation}
  and a \emph{weak supersolution} (respectively, \emph{weak subsolution}) of \eqref{equ:H} in $U$ if \eqref{equ:prelim-weakH} holds with ``$=$'' replaced by ``$\geqslant$'' (respectively, ``$\leqslant$'') for any nonnegative $\vp\in C_\mathrm{c}^\infty(U)$. If $U=\mbRNo$ we omit ``in $U$''. A weak solution $w$ of \eqref{equ:H} is \emph{positive} if $w>0$ a.e. in $\mbRN$.
\end{definition}
Both sides of \eqref{equ:prelim-weakH} converge absolutely by Lemma~\ref{lem:prelim-pairing}\ref{item:prelim-pairbound} and the compact support of $\vp$ away from the origin, where $|x|^{-ps}$ is bounded. We also call weak solutions of \eqref{equ:H} \emph{\eqref{equ:H}-solutions}.

Let $r\in(0,\frac{N}{p-1})$ and $0<c\leqslant C<\infty$. A positive weak solution $w$ of \eqref{equ:H} has \emph{$r$-power bounds $(c,C)$} if $c|x|^{-r}\leqslant w(x)\leqslant C|x|^{-r}$ for a.e. $x\in\mbRN$. A function $g$ on $\mbRN$ is \emph{radial} if, for each $O\in O(N)$, $g(Ox)=g(x)$ for a.e. $x\in\mbRN$.

If $u$ is a positive weak solution of \eqref{equ:EL}, then $u\in W^{s,p}_{\mathrm{loc}}(\mbRNo)\cap L^{p-1}_{ps}(\mbRN)$ by Lemma~\ref{lem:prelim-tails}\ref{item:prelim-tailsD}. For $\vp\in C_\mathrm{c}^\infty(\mbRNo)$, we may use $\vp$ in \eqref{equ:weakEL} since it belongs to $\mcD$. For $\vp\geqslant0$, the critical term is nonnegative. Hence $u$ is a weak supersolution of \eqref{equ:H}.

\begin{lemma}\label{lem:prelim-purepower}
  Let $r\in(0,\frac{N}{p-1})$ and $F_r(x):=|x|^{-r}$. Then $F_r\in W^{s,p}_{\mathrm{loc}}(\mbRNo)\cap L^{p-1}_{ps}(\mbRN)$, and
  \begin{equation}\label{equ:prelim-purepowerweak}
    \langle(-\Delta_p)^sF_r,\vp\rangle=\Lambda(r)\int_{\mbRN}|x|^{-ps-r(p-1)}\vp(x)\diopx\quad\text{for any }\vp\in C_\mathrm{c}^\infty(\mbRNo).
  \end{equation}
  Consequently, for any $A\in(0,\infty)$, the function $AF_r$ is a weak supersolution (respectively, subsolution) of \eqref{equ:H} if $\Lambda(r)\geqslant\mu$ (respectively, $\Lambda(r)\leqslant\mu$). In particular, $A|x|^{-\mu_1}$ and $A|x|^{-\mu_2}$ are positive weak solutions of \eqref{equ:H} for any $A\in(0,\infty)$.
\end{lemma}
\begin{proof}
  \textbf{Step 1.} Let $\Omega\Subset\mbRNo$ be open. Choose $0<a\leqslant b<\infty$ with $\ol\Omega\subset\{a\leqslant|x|\leqslant b\}$. For $x,y\in\Omega$ the mean value theorem gives
  \begin{equation*}
    |F_r(x)-F_r(y)|\leqslant ra^{-r-1}\big||x|-|y|\big|\leqslant ra^{-r-1}|x-y|.
  \end{equation*}
  Since $F_r\leqslant a^{-r}$ on $\Omega$, this inequality and \eqref{equ:prelim-holderenergy} give $F_r\in W^{s,p}_{\mathrm{loc}}(\mbRNo)$. Lemma~\ref{lem:prelim-tails}\ref{item:prelim-tailspower} gives $F_r\in L^{p-1}_{ps}(\mbRN)$.

  \textbf{Step 2.} Let $\vp\in C_\mathrm{c}^\infty(\mbRNo)$ and choose $0<a\leqslant b$ with $E:=\supp\vp\subset\{a\leqslant|x|\leqslant b\}$. Put $T_\ve(x):=(-\Delta_p)^s_\ve F_r(x)$ for $\ve>0$. For $x\in E$ and $y\neq0$, Lemma~\ref{lem:prelim-Jp}\ref{item:prelim-Jpsum} gives
  \begin{equation*}
    |F_r(x)-F_r(y)|^{p-1}
    \leqslant c_p\max\{a^{-r(p-1)},1\}\left(1+|y|^{-r(p-1)}\right).
  \end{equation*}
  By \eqref{equ:prelim-powertail}, $T_\ve$ is defined on $E$ and
  \begin{equation*}
    \iint_{\{|x-y|>\ve\}}
      |F_r(x)-F_r(y)|^{p-1}|\vp(x)|k(x,y)\diopx\diopy<\infty.
  \end{equation*}
  Applying the same pointwise bound on a singleton shows that $T_\ve(x)$ is defined for every $x\neq0$.

  The full pairing with $\vp$ converges absolutely by Lemma~\ref{lem:prelim-pairing}\ref{item:prelim-pairbound} and the paragraph following its proof. It is therefore the limit of the integrals over $\{|x-y|>\ve\}$. In each truncated integral we can apply Lemma~\ref{lem:prelim-antisym} with $F(x,y):=J_p(F_r(x)-F_r(y))$ and $\varkappa:=k\mathbf 1_{\{|x-y|>\ve\}}$. This gives
  \begin{equation*}
    \langle(-\Delta_p)^sF_r,\vp\rangle
    =\lim_{\ve\to0^+}\int_E T_\ve(x)\vp(x)\diopx.
  \end{equation*}

  \textbf{Step 3.} Fix $e\in\mbS$. Since $F_r\circ O=F_r$ for every $O\in O(N)$, Lemma~\ref{lem:prelim-dilation} with $t=1$ gives $T_\eta(\theta)=T_\eta(e)$ for $\theta\in\mbS$ and $\eta>0$. Since $S^r_tF_r=F_r$, the same lemma with $t=|x|$ and the point $\frac{x}{|x|}$ gives
  \begin{equation*}
    T_\ve(x)=|x|^{-ps-r(p-1)}T_{\frac{\ve}{|x|}}\left(\frac{x}{|x|}\right)
    =|x|^{-ps-r(p-1)}T_{\frac{\ve}{|x|}}(e).
  \end{equation*}
  By \eqref{equ:prelim-purepower} at $e$, $T_\eta(e)\to\Lambda(r)$ as $\eta\to0^+$. Thus
  \begin{equation*}
    \sup_{x\in E}\big|T_\ve(x)-\Lambda(r)|x|^{-ps-r(p-1)}\big|
    \leqslant a^{-ps-r(p-1)}\sup_{0<\eta\leqslant\frac{\ve}{a}}
      |T_\eta(e)-\Lambda(r)|\longrightarrow0.
  \end{equation*}
  The uniform convergence in the last display gives \eqref{equ:prelim-purepowerweak} upon taking the limit in the integral over $E$.

  For $A>0$, the pairing is homogeneous of degree $p-1$ in its first argument. Multiplying \eqref{equ:prelim-purepowerweak} by $A^{p-1}$ gives the asserted weak inequalities according to the sign of $\Lambda(r)-\mu$. Equality holds when $r=\mu_1$ or $r=\mu_2$. This finishes the proof of Lemma~\ref{lem:prelim-purepower}.
\end{proof}

We next record how the relevant quantities behave under dilations and isometries.

\begin{lemma}\label{lem:prelim-scaling}
  Let $r\in\mbR$, $t\in(0,\infty)$, and $f\in W^{s,p}_{\mathrm{loc}}(\mbRNo)\cap L^{p-1}_{ps}(\mbRN)$ be nonnegative. Then $S^r_tf\in W^{s,p}_{\mathrm{loc}}(\mbRNo)\cap L^{p-1}_{ps}(\mbRN)$, and, for any $\vp\in C_\mathrm{c}^\infty(\mbRNo)$ and $\psi:=\vp(\frac{\cdot}{t})$,
  \begin{gather}
    \langle(-\Delta_p)^sS^r_tf,\vp\rangle=t^{r(p-1)+ps-N}\langle(-\Delta_p)^sf,\psi\rangle,\label{equ:prelim-scalingpairing}\\
    \begin{gathered}
      \int_{\mbRN}\frac{(S^r_tf)^{p-1}\vp}{|x|^{ps}}\diopx=t^{r(p-1)+ps-N}\int_{\mbRN}\frac{f^{p-1}\psi}{|x|^{ps}}\diopx,\\
      \int_{\mbRN}(S^r_tf)^{\pst-1}\vp\diopx=t^{r(\pst-1)-N}\int_{\mbRN}f^{\pst-1}\psi\diopx.
    \end{gathered}\label{equ:prelim-scalingrhs}
  \end{gather}
  Moreover, the following hold.
  \begin{enumerate}
    \item\label{item:prelim-scalingH} If $w$ is a positive weak solution (supersolution, subsolution) of \eqref{equ:H}, then so is $S^r_tw$ for every $r\in\mbR$ and $t>0$.
    \item\label{item:prelim-scalingEL} If $u$ is a positive weak solution of \eqref{equ:EL}, then $S^r_tu\in\mcD$, $S^r_tu>0$ a.e., and
    \begin{equation}\label{equ:prelim-rescaledEL}
      \begin{split}
        \langle(-\Delta_p)^sS^r_tu,\vp\rangle={}&\mu\int_{\mbRN}\frac{(S^r_tu)^{p-1}\vp}{|x|^{ps}}\diopx\\
        &+t^{(\pst-p)(r_H-r)}\int_{\mbRN}(S^r_tu)^{\pst-1}\vp\diopx\qquad\text{for any }\vp\in\mcD.
      \end{split}
    \end{equation}
    \item\label{item:prelim-scalingmult} If $w$ is a positive weak solution of \eqref{equ:H} with $r$-power bounds $(c,C)$ and $\lambda>0$, then $\lambda S^r_tw$ is a positive weak solution of \eqref{equ:H} with $r$-power bounds $(\lambda c,\lambda C)$, radial if $w$ is radial.
    \item\label{item:prelim-scalingisometry} For every affine isometry $\Phi$ of $\mbRN$ and measurable $f,\vp$ for which the pairing converges absolutely, $\langle(-\Delta_p)^s(f\circ\Phi),\vp\circ\Phi\rangle=\langle(-\Delta_p)^sf,\vp\rangle$; moreover $\semi{f\circ\Phi}=\semi f$ and $\norm{f\circ\Phi}_{L^q(\mbRN)}=\norm f_{L^q(\mbRN)}$ for $q\in[1,\infty)$.
  \end{enumerate}
\end{lemma}
\begin{proof}
  \textbf{Step 1.} The dilation $x\mapsto tx$ sends open sets compactly contained in $\mbRNo$ to open sets of the same kind. For such an open set $\Omega$, taking $x'=tx$ and $y'=ty$ gives
  \begin{equation*}
    \int_\Omega|S^r_tf|^p\diopx=t^{rp-N}\int_{t\Omega}|f|^p\diopx,
    \qquad
    [S^r_tf]_{W^{s,p}(\Omega)}^p=t^{rp+ps-N}[f]_{W^{s,p}(t\Omega)}^p.
  \end{equation*}
  The tail transforms according to
  \begin{align*}
    \mathcal T(S^r_tf)
    &=t^{r(p-1)-N}\int_{\mbRN}\frac{|f(y')|^{p-1}}{(1+t^{-1}|y'|)^{N+ps}}\diop y'\\
    &\leqslant t^{r(p-1)-N}\max\{1,t^{N+ps}\}\,\mathcal T(f),
  \end{align*}
  since $1+|y'|\leqslant\max\{1,t\}(1+t^{-1}|y'|)$. These bounds give the asserted local space and tail membership.

  \textbf{Step 2.} By Lemma~\ref{lem:prelim-pairing}, the local space and tail membership ensure that the pairings with tests in $C_\mathrm{c}^\infty(\mbRNo)$ converge absolutely. In the double integral, the measure contributes $t^{-2N}$, the kernel contributes $t^{N+ps}$, and $J_p$ contributes $t^{r(p-1)}$. Since $\vp(x)=\psi(x')$, this gives \eqref{equ:prelim-scalingpairing}. In the single integrals, $\diopx=t^{-N}\diop x'$ and $|x|^{-ps}=t^{ps}|x'|^{-ps}$. These factors give \eqref{equ:prelim-scalingrhs}.

  All integrals in \eqref{equ:prelim-scalingrhs} converge absolutely. For the Hardy terms, use local $L^p$ integrability on the test support. For the critical terms, choose $\eta\in C_\mathrm{c}^\infty(\mbRNo)$ equal to $1$ near the support of the test and a bounded open set $U\Subset\mbRNo$ containing $\supp\eta$. On $U\times U$,
  \begin{align*}
    |\eta(x)f(x)-\eta(y)f(y)|
    &\leqslant\norm{\eta}_{L^\infty(\mbRN)}|f(x)-f(y)|
      +\norm{\nabla\eta}_{L^\infty(\mbRN)}|f(y)||x-y|.
  \end{align*}
  The first term gives a finite contribution to the seminorm since $f\in W^{s,p}(U)$. For the second, $\int_U|x-y|^{p-N-ps}\diopx$ is bounded uniformly in $y\in U$ by \eqref{equ:prelim-radialintegral}, and $f\in L^p(U)$. Thus $[\eta f]_{W^{s,p}(U)}<\infty$. Lemma~\ref{lem:prelim-pairing}\ref{item:prelim-pairmember} gives $\semi{\eta f}<\infty$, and the fractional Sobolev inequality gives $\eta f\in L^{\pst}(\mbRN)$.

  \textbf{Step 3.} We apply the identities to the weak equations.
  \ref{item:prelim-scalingH} The map $\vp\mapsto\psi$ is a bijection on $C_\mathrm{c}^\infty(\mbRNo)$ that preserves nonnegativity. The pairing and Hardy term acquire the same positive factor in \eqref{equ:prelim-scalingpairing} and \eqref{equ:prelim-scalingrhs}, so the weak equality or inequality is preserved.

  \ref{item:prelim-scalingEL} Changing variables over $\mbRN$ gives
  \begin{equation*}
    \norm{S^r_tu}_{L^{\pst}(\mbRN)}^{\pst}=t^{r\pst-N}\norm{u}_{L^{\pst}(\mbRN)}^{\pst},
    \qquad
    \semi{S^r_tu}^p=t^{rp+ps-N}\semi{u}^p.
  \end{equation*}
  Thus $S^r_tu$ is positive a.e. and belongs to $\mcD$ by the characterization $\mcD=\{f\in L^{\pst}(\mbRN)\colon\semi{f}<\infty\}$ in \cite[(2.1)]{bib:TwoSided}. For $\vp\in\mcD$, the rescaled test $\psi$ also belongs to $\mcD$. The same changes of variables apply to these tests because the integrals converge absolutely by H\"older's inequality and the fractional Hardy and Sobolev inequalities. Testing \eqref{equ:weakEL} with $\psi$, we obtain the coefficient $t^{ps-r(\pst-p)}$ for the critical term.
  Since $\pst-p=\frac{p^2s}{N-ps}$ and $r_H=\frac{N-ps}{p}$, we have $r_H(\pst-p)=ps$. Hence $ps-r(\pst-p)=(\pst-p)(r_H-r)$, which gives \eqref{equ:prelim-rescaledEL}.

  \ref{item:prelim-scalingmult} By \ref{item:prelim-scalingH}, $S^r_tw$ solves \eqref{equ:H}. Both sides of the weak equation are homogeneous of degree $p-1$ in the solution, so $\lambda S^r_tw$ also solves it. Its bounds follow by multiplying the bounds at $tx$ by $\lambda t^r$ and using $t^r|tx|^{-r}=|x|^{-r}$. If $w$ is radial, then for each $O\in O(N)$ we have $(S^r_tw)(Ox)=t^rw(O(tx))=t^rw(tx)$ for a.e. $x$.

  \ref{item:prelim-scalingisometry} The change of variables $(x,y)\mapsto(\Phi x,\Phi y)$ preserves Lebesgue measure and $|x-y|$. It therefore preserves the pairing and the seminorm. The change of variables $x\mapsto\Phi x$ preserves the $L^q$ norm. This finishes the proof of Lemma~\ref{lem:prelim-scaling}.
\end{proof}

\subsection{Interior H\"older regularity and compactness of rescaled solutions}\label{sec:prelim-holder}\label{sec:prelim-rescaled}
We use the following interior H\"older estimate for the inhomogeneous equation $(-\Delta_p)^sv=g$ with a bounded right-hand side. It is due to Brasco, Lindgren, and Schikorra \cite[Theorem~1.4]{bib:BLS2018} for $p\geqslant 2$, and to Garain and Lindgren \cite[Theorem~1.2]{bib:GL2024} for $1<p<2$.

\begin{lemma}\label{lem:prelim-BLS}
  Let $\Omega\subset\mbRN$ be open and $g\in L^\infty_{\mathrm{loc}}(\Omega)$. Let $v\in W^{s,p}_{\mathrm{loc}}(\Omega)\cap L^\infty_{\mathrm{loc}}(\Omega)\cap L^{p-1}_{ps}(\mbRN)$ satisfy $\langle(-\Delta_p)^sv,\vp\rangle=\int_\Omega g\vp$ for any $\vp\in W^{s,p}(\mbRN)$ with compact support in $\Omega$. Let $\gamma\in(0,\min\{1,\frac{ps}{p-1}\})$. Then $v$ has a representative in $C^\gamma_{\mathrm{loc}}(\Omega)$, and there exists $C_\ast\in(0,\infty)$, depending only on $N$, $s$, $p$, and $\gamma$, such that, for any ball with $\ol{B(\xi,4\varrho)}\subset\Omega$,
  \begin{equation}\label{equ:prelim-BLS}
    [v]_{C^\gamma(B(\xi,\frac{\varrho}{8}))}\leqslant C_\ast\varrho^{-\gamma}\left[\norm{v}_{L^\infty(B(\xi,2\varrho))}+\Tail(v;\xi,2\varrho)+\left(\varrho^{ps}\norm{g}_{L^\infty(B(\xi,2\varrho))}\right)^{\frac{1}{p-1}}\right].
  \end{equation}
\end{lemma}
\begin{proof}
  \textbf{Step 1.} We check the hypotheses of the cited theorems on a bounded open set $\Omega'\Subset\Omega$. The function $v$ belongs to $W^{s,p}_{\mathrm{loc}}(\Omega')\cap L^{p-1}_{ps}(\mbRN)$ and has the local boundedness required in \cite{bib:BLS2018}. The right-hand side $g$ lies in $L^q_{\mathrm{loc}}(\Omega')$ for every finite $q>\frac{N}{ps}$. The cited theorems use the weak form given by the double integral in \eqref{equ:weakEL} and the tail $\Tail$ defined above. If $\vp\in W^{s,p}(\Omega')$ has compact support in $\Omega'$, its zero extension belongs to $W^{s,p}(\mbRN)$ by Lemma~\ref{lem:prelim-pairing}\ref{item:prelim-pairmember} with $U=\Omega'$. The extension is therefore an admissible test in the equation for $v$.

  For $\Theta_q:=\min\{1,\frac{1}{p-1}(ps-\frac{N}{q})\}$, each theorem gives a $C^{\gamma'}_{\mathrm{loc}}(\Omega')$ representative for $0<\gamma'<\Theta_q$. Choose $q=q(N,s,p,\gamma)>\frac{N}{ps}$ large enough that $\gamma<\Theta_q$ and take $\gamma'=\gamma$. The representatives agree on intersections by continuity. Exhausting $\Omega$ by bounded open sets compactly contained in $\Omega$ gives a representative in $C^\gamma_{\mathrm{loc}}(\Omega)$.

  \textbf{Step 2.} Fix a ball with $\ol{B(\xi,4\varrho)}\subset\Omega$. By compactness, there is $\eta>0$ such that $B(\xi,4\varrho+3\eta)\subset\Omega$. We may use $\Omega':=B(\xi,4\varrho+2\eta)$ in the cited estimates. Both estimates bound $[v]_{C^\gamma(B(\xi,\frac{\varrho}{8}))}$ by $C\varrho^{-\gamma}$ times the following quantities. For $p\geqslant2$, \cite[Theorem~1.4]{bib:BLS2018} gives
  \begin{equation*}
    \norm{v}_{L^\infty(B(\xi,\varrho))}+\Tail(v;\xi,\varrho)
    +\left(\varrho^{ps-\frac{N}{q}}\norm{g}_{L^q(B(\xi,\varrho))}\right)^{\frac{1}{p-1}},
  \end{equation*}
  with $C=C(N,s,p,\gamma)$. For $1<p<2$, \cite[Theorem~1.2]{bib:GL2024} gives
  \begin{equation*}
    \norm{v}_{L^\infty(B(\xi,2\varrho))}+\Tail(v;\xi,2\varrho)
    +\left(\varrho^{ps-\frac{N}{q}}\norm{g}_{L^q(B(\xi,2\varrho))}\right)^{\frac{1}{p-1}},
  \end{equation*}
  with $C=C(N,s,p,q,\gamma)$.

  In both cases the $L^q$ term can be estimated on the larger ball, where
  \begin{equation*}
    \varrho^{ps-\frac{N}{q}}\norm{g}_{L^q(B(\xi,2\varrho))}
    \leqslant |B_2|^{\frac{1}{q}}\varrho^{ps}\norm{g}_{L^\infty(B(\xi,2\varrho))}.
  \end{equation*}
  For $p\geqslant2$, we also bound the supremum norm on $B(\xi,\varrho)$ by the one on $B(\xi,2\varrho)$. By \eqref{equ:prelim-tailshift} with $z=\xi$ and $R=2\varrho$,
  \begin{equation*}
    \Tail(v;\xi,\varrho)^{p-1}
    \leqslant\frac{\omega_{N-1}}{ps}\norm{v}_{L^\infty(B(\xi,2\varrho))}^{p-1}
      +2^{N}\Tail(v;\xi,2\varrho)^{p-1}.
  \end{equation*}
  Taking the power $\frac{1}{p-1}$ bounds $\Tail(v;\xi,\varrho)$ by a constant times the sum of the larger-ball norm and tail. Since $q$ was chosen in terms of $N$, $s$, $p$, and $\gamma$, the resulting constant in \eqref{equ:prelim-BLS} depends only on these parameters. This finishes the proof of Lemma~\ref{lem:prelim-BLS}.
\end{proof}

\begin{lemma}\label{lem:holder}
  Let $\gamma\in(0,\min\{1,\frac{ps}{p-1}\})$. There exists $C\in(0,\infty)$, depending only on $N$, $s$, $p$, and $\gamma$, with the following property. Let $z\in\mbRN$, $R>0$, let $f\in W^{s,p}_{\mathrm{loc}}(B(z,2R))\cap L^\infty(B(z,2R))\cap L^{p-1}_{ps}(\mbRN)$, and let $F\in L^\infty(B(z,2R))$ satisfy
  \begin{equation}\label{equ:prelim-localweak}
    \langle(-\Delta_p)^sf,\vp\rangle=\int_{B(z,2R)}F\vp\diopx\quad\text{for any }\vp\in C_\mathrm{c}^\infty(B(z,2R)).
  \end{equation}
  Then $f$ has a representative which is continuous in $B(z,R)$, and
  \begin{equation}\label{equ:prelim-holderestimate}
    R^\gamma[f]_{C^\gamma(B(z,R))}\leqslant C\left[\norm{f}_{L^\infty(B(z,2R))}+\Tail(f;z,2R)+\left(R^{ps}\norm{F}_{L^\infty(B(z,2R))}\right)^{\frac{1}{p-1}}\right].
  \end{equation}
\end{lemma}
\begin{proof}
  The left-hand side of \eqref{equ:prelim-localweak} converges absolutely by Lemma~\ref{lem:prelim-pairing}\ref{item:prelim-pairbound} and the paragraph following its proof. Let $B:=B(z,2R)$ and set
  \begin{equation*}
    M:=\norm{f}_{L^\infty(B)}+\Tail(f;z,2R)
          +\left(R^{ps}\norm{F}_{L^\infty(B)}\right)^{\frac{1}{p-1}}.
  \end{equation*}
  We extend the test class, estimate $f$ on small balls, and use these estimates to control the seminorm on $B(z,R)$.

  \textbf{Step 1.} Lemma~\ref{lem:prelim-testclass} extends \eqref{equ:prelim-localweak} to all $\vp\in W^{s,p}(\mbRN)$ with compact support in $B$. Thus Lemma~\ref{lem:prelim-BLS} applies with $\Omega=B$, $v=f$, and $g=F$.

  \textbf{Step 2.} Let $\varrho:=\frac R5$ and $\xi\in B(z,R)$. For $y\in\ol{B(\xi,4\varrho)}$ we have $|y-z|\leqslant4\varrho+|\xi-z|<2R$. Hence the ball required in Lemma~\ref{lem:prelim-BLS} lies in $B$, and the norms of $f$ and $F$ on $B(\xi,2\varrho)$ are bounded by their norms on $B$. Since $|\xi-z|<R$, \eqref{equ:prelim-tailshift} gives
  \begin{equation*}
    \Tail(f;\xi,2\varrho)^{p-1}
    \leqslant\frac{\omega_{N-1}}{ps}\norm{f}_{L^\infty(B)}^{p-1}
      +2^{N+ps}5^{-ps}\Tail(f;z,2R)^{p-1}.
  \end{equation*}
  Thus $\Tail(f;\xi,2\varrho)\leqslant CM$. By \eqref{equ:prelim-BLS}, the continuous representative $f_\xi$ on $B(\xi,\frac{\varrho}{8})$ satisfies
  \begin{equation*}
    [f_\xi]_{C^\gamma(B(\xi,\frac{\varrho}{8}))}\leqslant C\varrho^{-\gamma}M=C'R^{-\gamma}M.
  \end{equation*}
  Here $C$ and $C'$ depend only on $N$, $s$, $p$, and $\gamma$.

  \textbf{Step 3.} On overlaps the representatives agree a.e., and hence everywhere by continuity. They define a continuous function $\tilde f$ on $B(z,R)$. A countable subcover shows that $\tilde f=f$ a.e. there. Continuity also gives $|\tilde f|\leqslant\norm{f}_{L^\infty(B)}$ throughout $B(z,R)$.

  If $x,y\in B(z,R)$ satisfy $0<|x-y|<\frac{\varrho}{8}$, use the estimate from Step~2 with $\xi=x$ to get $|\tilde f(x)-\tilde f(y)|\leqslant C'R^{-\gamma}M|x-y|^\gamma$. If $|x-y|\geqslant\frac{\varrho}{8}=\frac{R}{40}$, then
  \begin{equation*}
    |\tilde f(x)-\tilde f(y)|\leqslant 2\norm{f}_{L^\infty(B)}
    \leqslant 2\cdot40^\gamma R^{-\gamma}M|x-y|^\gamma.
  \end{equation*}
  The two bounds give \eqref{equ:prelim-holderestimate} with $C:=\max\{C',2\cdot40^\gamma\}$. This finishes the proof of Lemma~\ref{lem:holder}.
\end{proof}

We apply Lemma \ref{lem:holder} to functions with a power upper bound which solve \eqref{equ:H} up to a critical term with a bounded coefficient. For $0<a<b<\infty$ we write
\begin{equation*}
  \mathcal{A}_{a,b}:=\{x\in\mbRN\colon a\leqslant|x|\leqslant b\}.
\end{equation*}

\begin{lemma}\label{lem:prelim-annulus}
  Let $r\in(0,\frac{N}{p-1})$, $C_0\in(0,\infty)$, $\gamma\in(0,\min\{1,\frac{ps}{p-1}\})$, and $0<a<b<\infty$. There exists $M\in(0,\infty)$, depending only on $N$, $s$, $p$, $\mu$, $r$, $C_0$, $\gamma$, $a$, and $b$, with the following property. Let $f\in W^{s,p}_{\mathrm{loc}}(\mbRNo)\cap L^{p-1}_{ps}(\mbRN)$ be nonnegative, let $\theta\in[0,1]$, and assume that
  \begin{gather}
    f(x)\leqslant C_0|x|^{-r}\quad\text{for a.e. }x\in\mbRN,\label{equ:prelim-upperpower}\\
    \langle(-\Delta_p)^sf,\vp\rangle=\int_{\mbRN}\left(\mu\frac{f^{p-1}}{|x|^{ps}}+\theta f^{\pst-1}\right)\vp\diopx\quad\text{for any }\vp\in C_\mathrm{c}^\infty(\mbRNo).\label{equ:prelim-thetaequation}
  \end{gather}
  Then $f$ has a representative which is continuous in $\mbRNo$. This representative satisfies $f(x)\leqslant C_0|x|^{-r}$ for every $x\neq 0$ and
  \begin{equation*}
    |f(x)-f(y)|\leqslant M|x-y|^\gamma\quad\text{for any }x,y\in\mathcal{A}_{a,b}.
  \end{equation*}
\end{lemma}
\begin{proof}
  Let $\ell:=\frac{a}{4}$ and $z\in\mathcal A_{a,b}$. The closed ball $\ol{B(z,2\ell)}$ is contained in $\mathcal A_{\frac a2,b+\frac a2}$. On $B(z,2\ell)$ we can use \eqref{equ:prelim-thetaequation} with right-hand side $F:=\mu|x|^{-ps}f^{p-1}+\theta f^{\pst-1}$. From \eqref{equ:prelim-upperpower} and $0\leqslant\theta\leqslant1$,
  \begin{align*}
    \norm{f}_{L^\infty(B(z,2\ell))}
    &\leqslant C_0\left(\frac a2\right)^{-r},\\
    \norm{F}_{L^\infty(B(z,2\ell))}
    &\leqslant\mu\left(\frac a2\right)^{-ps}
       \left(C_0\left(\frac a2\right)^{-r}\right)^{p-1}
       +\left(C_0\left(\frac a2\right)^{-r}\right)^{\pst-1}.
  \end{align*}
  Moreover,
  \begin{equation*}
    \Tail(f;z,2\ell)^{p-1}
    \leqslant(2\ell)^{ps}C_0^{p-1}\sup_{x\in\mathcal A_{a,b}}
      \int_{\mbRN\setminus B(x,2\ell)}\left(1+|y|^{-r(p-1)}\right)k(x,y)\diopy.
  \end{equation*}
  The right-hand side is finite by \eqref{equ:prelim-powertail}. These three bounds are independent of $z$, $f$, and $\theta$. Applying Lemma~\ref{lem:holder} with $R=\ell$ gives a continuous representative on $B(z,\ell)$ and a seminorm bound $M_1$ depending only on the parameters in the statement.

  As $a$ and $b$ vary, these balls cover $\mbRNo$. The representatives agree on overlaps and give a continuous representative on $\mbRNo$, as in Lemma~\ref{lem:holder}. The sets $\{x\neq0\colon f(x)<0\}$ and $\{x\neq0\colon f(x)>C_0|x|^{-r}\}$ are open and null, so they are empty.

  For $x,y\in\mathcal A_{a,b}$ with $|x-y|<\ell$, use the local seminorm bound on $B(x,\ell)$. For $|x-y|\geqslant\ell$, use $|f(x)-f(y)|\leqslant2C_0a^{-r}\leqslant2C_0a^{-r}\ell^{-\gamma}|x-y|^\gamma$. Taking $M:=\max\{M_1,2C_0a^{-r}\ell^{-\gamma}\}$ finishes the proof of Lemma~\ref{lem:prelim-annulus}.
\end{proof}

\begin{lemma}\label{lem:prelim-continuous}
  \begin{enumerate}
    \item\label{item:prelim-contae} Let $U\subset\mbRN$ be open and let $F,G\colon U\to\mbR$ be continuous with $F\leqslant G$ a.e. in $U$. Then $F\leqslant G$ in $U$. If $E\subset U$ is measurable and contained in the closure of its interior, then $\esssup_EF=\sup_EF$ and $\essinf_EF=\inf_EF$.
    \item\label{item:prelim-contradial} Let $F\colon\mbRNo\to\mbR$ be continuous and assume that, for every $O\in O(N)$, $F(Ox)=F(x)$ for a.e. $x$. Then $F(Ox)=F(x)$ for all $x\neq0$ and $O\in O(N)$.
    \item\label{item:prelim-contsol} Every positive weak solution $u$ of \eqref{equ:EL} has a representative continuous in $\mbRNo$, and \eqref{equ:prelim-twosided} and \eqref{equ:prelim-regionbounds} hold for it at every point of $\mbRNo$. Every positive weak solution $w$ of \eqref{equ:H} with $r$-power bounds $(c,C)$, $r\in(0,\frac{N}{p-1})$, has a representative continuous in $\mbRNo$, the bounds $c|x|^{-r}\leqslant w\leqslant C|x|^{-r}$ hold at every $x\neq0$, and $[w]_{C^\gamma(E)}<\infty$ for every compact $E\subset\mbRNo$ and $\gamma\in(0,\min\{1,\frac{ps}{p-1}\})$.
  \end{enumerate}
  From now on such $u$ and $w$ are identified with these representatives.
\end{lemma}
\begin{proof}
  \ref{item:prelim-contae} The set $\{x\in U\colon F(x)>G(x)\}$ is open and null, so it is empty. Now take $t<\sup_E F$ and choose $x_0\in E$ with $F(x_0)>t$. The open set $\{F>t\}$ contains $x_0$. Since $x_0\in\ol{E^\circ}$, the set $E^\circ\cap\{F>t\}$ is nonempty and open, so it has positive measure. Thus $\esssup_E F\geqslant t$. Together with $\esssup_E F\leqslant\sup_E F$, this gives equality. Applying the supremum equality to $-F$ gives the infimum equality.

  \ref{item:prelim-contradial} For a fixed $O\in O(N)$, the functions $F\circ O$ and $F$ are continuous on $\mbRNo$ and equal a.e. Applying \ref{item:prelim-contae} in both directions gives equality at every point of $\mbRNo$.

  \ref{item:prelim-contsol} Let first $u$ be a positive weak solution of \eqref{equ:EL}. By the paragraph following Definition~\ref{def:Hsolution}, it belongs to $W^{s,p}_{\mathrm{loc}}(\mbRNo)\cap L^{p-1}_{ps}(\mbRN)$ and satisfies \eqref{equ:prelim-thetaequation} with $\theta=1$. The upper bounds in \eqref{equ:prelim-regionbounds} give $u\leqslant C_u|x|^{-\mu_1}$ a.e. in $\mbRN$, since $|x|^{-\mu_2}\leqslant|x|^{-\mu_1}$ when $|x|\geqslant1$. Apply Lemma~\ref{lem:prelim-annulus} with $r=\mu_1$ and $C_0=C_u$. For the resulting continuous representative, \ref{item:prelim-contae} gives \eqref{equ:prelim-twosided} on $\mbRNo$ and \eqref{equ:prelim-regionbounds} on $B_1\setminus\{0\}$ and $\mbRN\setminus\ol{B_1}$. The second pair of inequalities in \eqref{equ:prelim-regionbounds} extends to $|x|=1$ by continuity.

  Now let $w$ be a solution of \eqref{equ:H} as in the statement. Apply Lemma~\ref{lem:prelim-annulus} with $\theta=0$ and $C_0=C$. Every compact $E\subset\mbRNo$ lies in some $\mathcal A_{a,b}$, so the estimate there gives the asserted H\"older seminorm bound on $E$. For the continuous representative, \ref{item:prelim-contae} gives both power bounds everywhere in $\mbRNo$. This finishes the proof of Lemma~\ref{lem:prelim-continuous}.
\end{proof}

The next lemma shows that the equation is preserved under locally uniform convergence when the coefficient of the critical term tends to $0$.

\begin{lemma}\label{lem:prelim-closed}
  Let $r\in(0,\frac{N}{p-1})$ and $C_0\in(0,\infty)$. For $j\in\mbN$ let $\theta_j\in[0,1]$. Let $f_j\in W^{s,p}_{\mathrm{loc}}(\mbRNo)\cap L^{p-1}_{ps}(\mbRN)$ be nonnegative functions satisfying \eqref{equ:prelim-upperpower} and \eqref{equ:prelim-thetaequation} with $\theta=\theta_j$. We use their continuous representatives in $\mbRNo$ given by Lemma \ref{lem:prelim-annulus}. Assume that $\theta_j\to 0$ and that $f_j\to f$ locally uniformly in $\mbRNo$. Then $f$ is continuous in $\mbRNo$ and satisfies $0\leqslant f(x)\leqslant C_0|x|^{-r}$ for $x\neq 0$. Moreover, $f\in W^{s,p}_{\mathrm{loc}}(\mbRNo)\cap L^{p-1}_{ps}(\mbRN)$. For any $\vp\in C_\mathrm{c}^\infty(\mbRNo)$ we have
  \begin{equation}\label{equ:prelim-limitweak}
    \lim_{j\to\infty}\langle(-\Delta_p)^sf_j,\vp\rangle=\langle(-\Delta_p)^sf,\vp\rangle=\mu\int_{\mbRN}\frac{f^{p-1}\vp}{|x|^{ps}}\diopx.
  \end{equation}
  In particular, $f$ is a weak solution of \eqref{equ:H}, and it is a positive weak solution of \eqref{equ:H} if $f>0$ a.e.
\end{lemma}
\begin{proof}
  We first check the space and tail conditions for $f$. We then pass to the limit in the pairing and in the right-hand side separately.

  \textbf{Step 1.} Choose $\gamma\in(s,\min\{1,\frac{ps}{p-1}\})$, which is possible because $s<1$ and $s<\frac{ps}{p-1}$. The locally uniform limit is continuous and inherits $0\leqslant f\leqslant C_0|x|^{-r}$ from the pointwise bounds on $f_j$. Lemma~\ref{lem:prelim-tails}\ref{item:prelim-tailspower} gives $f\in L^{p-1}_{ps}(\mbRN)$.

  On every $\mathcal A_{a,b}$ the functions $f_j$ have a common $\gamma$-H\"older bound by Lemma~\ref{lem:prelim-annulus}. The same bound holds for $f$ by pointwise convergence. Given an open set $\Omega\Subset\mbRNo$, choose $a,b$ with $\ol\Omega\subset\mathcal A_{a,b}$. The power bound gives $f\in L^p(\Omega)$ and \eqref{equ:prelim-holderenergy} gives $[f]_{W^{s,p}(\Omega)}<\infty$. Thus $f\in W^{s,p}_{\mathrm{loc}}(\mbRNo)$.

  \textbf{Step 2.} Let $\vp\in C_\mathrm{c}^\infty(\mbRNo)$, choose $a,b$ with $E:=\supp\vp\subset\mathcal A_{a,b}$, and set $U:=\{\frac a2<|x|<2b\}$ and $\delta:=\dist(E,\mbRN\setminus U)>0$. Let $M$ be the common H\"older bound on $\mathcal A_{\frac a2,2b}$ for the functions $f_j$ and $f$. For each $g\in\{f,f_1,f_2,\ldots\}$, let $I_g(x,y)$ be the integrand of the double integral in \eqref{equ:weakEL} with $g$ in place of $u$. It is symmetric and equals $0$ if both points lie outside $E$. Hence, by absolute convergence of the pairing,
  \begin{equation*}
    \langle(-\Delta_p)^sg,\vp\rangle
    =\iint_{U\times U}I_g(x,y)\diopx\diopy
     +2\iint_{E\times(\mbRN\setminus U)}I_g(x,y)\diopx\diopy.
  \end{equation*}

  On $U\times U$ the H\"older bound on $g$ and the Lipschitz bound on $\vp$ give
  \begin{equation*}
    |I_g(x,y)|\leqslant M^{p-1}\norm{\nabla\vp}_{L^\infty}|x-y|^{\gamma(p-1)+1-N-ps}.
  \end{equation*}
  This is integrable on the bounded product because $\gamma(p-1)+1-ps>s(p-1)+1-ps=1-s>0$. For $x\in E$ and $y\notin U$, we use $|x-y|\geqslant\delta$. The power bound and Lemma~\ref{lem:prelim-Jp}\ref{item:prelim-Jpsum} give
  \begin{equation*}
    |I_g(x,y)|\leqslant
    c_p C_0^{p-1}\max\{a^{-r(p-1)},1\}\norm{\vp}_{L^\infty}
    \left(1+|y|^{-r(p-1)}\right)k(x,y).
  \end{equation*}
  By \eqref{equ:prelim-powertail} with radius $\delta$, this bound is integrable on $E\times(\mbRN\setminus U)$. Both majorants are independent of $j$, and $I_{f_j}\to I_f$ a.e. by pointwise convergence away from the origin. Dominated convergence on the two products gives $\langle(-\Delta_p)^sf_j,\vp\rangle\to\langle(-\Delta_p)^sf,\vp\rangle$.

  \textbf{Step 3.} On $E$ we have $f_j\to f$ uniformly and $|x|^{-ps}\leqslant a^{-ps}$. Thus the Hardy term converges to $\mu\int_{\mbRN}|x|^{-ps}f^{p-1}\vp\diopx$. On the same set, $0\leqslant\theta_j f_j^{\pst-1}\leqslant\theta_j(C_0a^{-r})^{\pst-1}\to0$ uniformly. Passing to the limit in \eqref{equ:prelim-thetaequation} gives \eqref{equ:prelim-limitweak}. Definition~\ref{def:Hsolution} then gives the solution and positivity assertions, which finishes the proof of Lemma~\ref{lem:prelim-closed}.
\end{proof}

\begin{lemma}\label{lem:prelim-rescaledH}
  Let $r\in(0,\frac{N}{p-1})$ and let $w$ be a positive weak solution of \eqref{equ:H} with $r$-power bounds $(c,C)$. Then $\{S^r_tw\}_{t>0}$ is precompact in $C_{\mathrm{loc}}(\mbRNo)$, and every locally uniform limit of a sequence $S^r_{t_j}w$ is a positive weak solution of \eqref{equ:H} with $r$-power bounds $(c,C)$, radial if $w$ is radial.
\end{lemma}
\begin{proof}
  By Lemma~\ref{lem:prelim-continuous}\ref{item:prelim-contsol}, $w$ is continuous on $\mbRNo$ and satisfies its two-sided bounds there. Every $S^r_tw$ is continuous and has the same bounds, since $t^r|tx|^{-r}=|x|^{-r}$. Lemma~\ref{lem:prelim-scaling}\ref{item:prelim-scalingmult} with $\lambda=1$ shows that $S^r_tw$ solves \eqref{equ:H}. Thus it satisfies \eqref{equ:prelim-upperpower} and \eqref{equ:prelim-thetaequation} with $C_0=C$ and $\theta=0$.

  Fix $\gamma\in(0,\min\{1,\frac{ps}{p-1}\})$. On $\mathcal A_{\frac1m,m}$ for $m\geqslant2$, Lemma~\ref{lem:prelim-annulus} gives a uniform H\"older constant $M_m$ for the family. Its members are bounded above there by $Cm^r$. Arzel\`a--Ascoli and a diagonal extraction over these annuli give a subsequence of any sequence in the family that converges locally uniformly in $\mbRNo$.

  Suppose $S^r_{t_j}w\to\bar w$ locally uniformly. Lemma~\ref{lem:prelim-closed} with $f_j=S^r_{t_j}w$, $\theta_j=0$, and $C_0=C$ gives the limiting weak equation and the upper bound. The pointwise limit also satisfies $\bar w(x)\geqslant c|x|^{-r}>0$ for $x\neq0$. If $w$ is radial, Lemma~\ref{lem:prelim-continuous}\ref{item:prelim-contradial} gives $w(Ox)=w(x)$ for all $x\neq0$ and $O\in O(N)$. This identity holds for its rescalings and passes to $\bar w$. This finishes the proof of Lemma~\ref{lem:prelim-rescaledH}.
\end{proof}

We now come to the rescalings of solutions of \eqref{equ:EL}. For a positive weak solution $u$ of \eqref{equ:EL}, $\rho>0$, and $R>0$ let
\begin{equation*}
  w_\rho(y):=S^{\mu_1}_\rho u(y)=\rho^{\mu_1} u(\rho y),\qquad \wtilde w_R(y):=S^{\mu_2}_Ru(y)=R^{\mu_2}u(Ry),
\end{equation*}
and let
\begin{equation*}
  \kappa_0:=(\pst-p)(r_H-\mu_1)>0,\qquad\kappa_\infty:=(\pst-p)(\mu_2-r_H)>0.
\end{equation*}

\begin{lemma}\label{lem:rescaled}
  Let $u$ be a positive weak solution of \eqref{equ:EL}, and let $C_u\in[1,\infty)$ be the constant in \eqref{equ:prelim-twosided}. Then the following hold.
  \begin{enumerate}
    \item\label{item:rescaled-equations} For $\rho,R>0$, $w_\rho$ and $\wtilde w_R$ belong to $\mcD$, are positive a.e., and satisfy, for any $\vp\in\mcD$,
    \begin{align}
      \langle(-\Delta_p)^sw_\rho,\vp\rangle&=\mu\int_{\mbRN}\frac{w_\rho^{p-1}\vp}{|y|^{ps}}\diopy+\rho^{\kappa_0}\int_{\mbRN}w_\rho^{\pst-1}\vp\diopy,\label{equ:rescaled-origin}\\
      \langle(-\Delta_p)^s\wtilde w_R,\vp\rangle&=\mu\int_{\mbRN}\frac{\wtilde w_R^{p-1}\vp}{|y|^{ps}}\diopy+R^{-\kappa_\infty}\int_{\mbRN}\wtilde w_R^{\pst-1}\vp\diopy.\label{equ:rescaled-infinity}
    \end{align}
    \item\label{item:rescaled-bounds} For all $\rho,R>0$ and $y\neq 0$,
    \begin{gather*}
      C_u^{-1}\left(1+\rho|y|\right)^{-(\mu_2-\mu_1)}|y|^{-\mu_1}\leqslant w_\rho(y)\leqslant C_u|y|^{-\mu_1},\\
      C_u^{-1}\left(1+(R|y|)^{-1}\right)^{-(\mu_2-\mu_1)}|y|^{-\mu_2}\leqslant\wtilde w_R(y)\leqslant C_u|y|^{-\mu_2}.
    \end{gather*}
    In particular, for every $L\geqslant 1$, $2^{\mu_1-\mu_2}C_u^{-1}|y|^{-\mu_1}\leqslant w_\rho(y)$ for $0<|y|\leqslant L$ if $\rho\leqslant\frac{1}{L}$, and $2^{\mu_1-\mu_2}C_u^{-1}|y|^{-\mu_2}\leqslant\wtilde w_R(y)$ for $|y|\geqslant\frac{1}{L}$ if $R\geqslant L$.
    \item\label{item:rescaled-holder} The functions $w_\rho$ and $\wtilde w_R$ are continuous in $\mbRNo$. For any $\gamma\in(0,\min\{1,\frac{ps}{p-1}\})$ and $0<a<b<\infty$ there exists $M\in(0,\infty)$, depending only on $N$, $s$, $p$, $\mu$, $C_u$, $\gamma$, $a$, and $b$, such that, for any $g\in\{w_\rho\colon 0<\rho\leqslant 1\}\cup\{\wtilde w_R\colon R\geqslant 1\}$,
    \begin{equation*}
      |g(x)-g(y)|\leqslant M|x-y|^\gamma\quad\text{for any }x,y\in\mathcal{A}_{a,b}.
    \end{equation*}
    \item\label{item:rescaled-compact} Each of the families $\{w_\rho\}_{0<\rho\leqslant 1}$ and $\{\wtilde w_R\}_{R\geqslant 1}$ is precompact in $C_{\mathrm{loc}}(\mbRNo)$. In other words, every sequence in either family has a subsequence which converges locally uniformly in $\mbRNo$.
    \item\label{item:rescaled-limits} Let $\rho_j\to 0^+$ and $R_j\to\infty$. If $w_{\rho_j}\to\bar w_0$ (respectively, $\wtilde w_{R_j}\to\bar w_\infty$) locally uniformly in $\mbRNo$, then $\bar w_0$ (respectively, $\bar w_\infty$) is a continuous positive weak solution of \eqref{equ:H}. The corresponding bound below holds for every $y\neq0$.
    \begin{equation*}
      C_u^{-1}|y|^{-\mu_1}\leqslant\bar w_0(y)\leqslant C_u|y|^{-\mu_1},\qquad
      C_u^{-1}|y|^{-\mu_2}\leqslant\bar w_\infty(y)\leqslant C_u|y|^{-\mu_2}.
    \end{equation*}
    Moreover, $\langle(-\Delta_p)^sw_{\rho_j},\vp\rangle\to\langle(-\Delta_p)^s\bar w_0,\vp\rangle$ and $\langle(-\Delta_p)^s\wtilde w_{R_j},\vp\rangle\to\langle(-\Delta_p)^s\bar w_\infty,\vp\rangle$ for any $\vp\in C_\mathrm{c}^\infty(\mbRNo)$.
  \end{enumerate}
\end{lemma}
\begin{proof}
  \ref{item:rescaled-equations} Apply Lemma~\ref{lem:prelim-scaling}\ref{item:prelim-scalingEL} with $(r,t)=(\mu_1,\rho)$ and $(r,t)=(\mu_2,R)$. The critical coefficients are $\rho^{(\pst-p)(r_H-\mu_1)}=\rho^{\kappa_0}$ and $R^{(\pst-p)(r_H-\mu_2)}=R^{-\kappa_\infty}$. Both $\kappa_0$ and $\kappa_\infty$ are positive by \eqref{equ:prelim-exponents}.

  \ref{item:rescaled-bounds} By Lemma~\ref{lem:prelim-continuous}\ref{item:prelim-contsol}, \eqref{equ:prelim-twosided} holds at every $x\neq0$. For the two changes of scale, the weighted quantities in that estimate can be written as
  \begin{align*}
    |\rho y|^{\mu_1}(1+\rho|y|)^{\mu_2-\mu_1}u(\rho y)
    &=|y|^{\mu_1}(1+\rho|y|)^{\mu_2-\mu_1}w_\rho(y),\\
    |Ry|^{\mu_1}(1+R|y|)^{\mu_2-\mu_1}u(Ry)
    &=|y|^{\mu_2}\left(1+(R|y|)^{-1}\right)^{\mu_2-\mu_1}\wtilde w_R(y).
  \end{align*}
  Each expression lies between $C_u^{-1}$ and $C_u$. Dividing by the weights gives the lower bounds in \ref{item:rescaled-bounds}. For the upper bounds, use $(1+\rho|y|)^{-(\mu_2-\mu_1)}\leqslant1$ and $\left(1+(R|y|)^{-1}\right)^{-(\mu_2-\mu_1)}\leqslant1$. The first factor is at least $2^{\mu_1-\mu_2}$ if $\rho|y|\leqslant1$, and the second is at least $2^{\mu_1-\mu_2}$ if $R|y|\geqslant1$. This gives the stated lower bounds on the two regions determined by $L$.

  \ref{item:rescaled-holder} Continuity follows from that of $u$ on $\mbRNo$. By \ref{item:rescaled-equations} and Lemma~\ref{lem:prelim-tails}\ref{item:prelim-tailsD}, both rescalings belong to $W^{s,p}_{\mathrm{loc}}(\mbRNo)\cap L^{p-1}_{ps}(\mbRN)$. Restricting their equations to $C_\mathrm{c}^\infty(\mbRNo)$ and using \ref{item:rescaled-bounds}, we can apply Lemma~\ref{lem:prelim-annulus} with
  \begin{equation*}
    (r,C_0,\theta)=(\mu_1,C_u,\rho^{\kappa_0})
    \quad\text{or}\quad
    (r,C_0,\theta)=(\mu_2,C_u,R^{-\kappa_\infty}),
  \end{equation*}
  respectively. In the indicated scale ranges, $\theta\in[0,1]$. Taking the larger of the two constants from Lemma~\ref{lem:prelim-annulus} proves the uniform estimate, since $\mu_1,\mu_2$ depend only on $N$, $s$, $p$, and $\mu$. The representatives coincide with the original continuous rescalings by Lemma~\ref{lem:prelim-continuous}\ref{item:prelim-contae}.

  \ref{item:rescaled-compact} Let $\{g_j\}$ be a sequence in one of the two families. By \ref{item:rescaled-bounds}, its members are bounded by $C_um^{\mu_2}$ on $\mathcal A_{\frac1m,m}$ for every $m\geqslant2$. By \ref{item:rescaled-holder}, they are equicontinuous there. Arzel\`a--Ascoli and a diagonal extraction over $m$ give a subsequence converging uniformly on every such annulus, hence locally uniformly on $\mbRNo$.

  \ref{item:rescaled-limits} For all sufficiently large $j$ we have $\rho_j\leqslant1$ and $R_j\geqslant1$. The corresponding critical coefficients satisfy $\rho_j^{\kappa_0}\to0$ and $R_j^{-\kappa_\infty}\to0$. Apply Lemma~\ref{lem:prelim-closed} to each convergent rescaled sequence with $C_0=C_u$ and its respective power. This gives the limiting equations and the convergence of the pairings in \eqref{equ:prelim-limitweak}.

  The upper bounds in \ref{item:rescaled-bounds} pass directly to these limits. For each fixed $y\neq0$, the factors $(1+\rho_j|y|)^{-(\mu_2-\mu_1)}$ and $\left(1+(R_j|y|)^{-1}\right)^{-(\mu_2-\mu_1)}$ both tend to $1$. Passing to the limit in the lower bounds therefore gives $\bar w_0(y)\geqslant C_u^{-1}|y|^{-\mu_1}$ and $\bar w_\infty(y)\geqslant C_u^{-1}|y|^{-\mu_2}$ whenever the respective limit exists. These bounds give positivity and finish the proof of Lemma~\ref{lem:rescaled}.
\end{proof}

\section{Radial symmetry}\label{sec:symmetry}

In this section, we prove Theorem~\ref{thm:symmetry}. To this end, let us define
\begin{equation}\label{equ:sym-energy}
  \mcE(f):=\frac{1}{p}\semi{f}^p-\frac{\mu}{p}\int_{\mbRN}\frac{f^p}{|x|^{ps}}\diopx-\frac{1}{\pst}\int_{\mbRN}f^{\pst}\diopx,  \ \ f\in\dot{W}^{s,p}(\mathbb{R}^{N}), \ \ f\geqslant0.
\end{equation}
then the positive weak solutions of \eqref{equ:EL} are critical points of the energy functional $\mcE(f)$.

As pointed out in the Introduction, we fix a direction $e$ and symmetrize $u$ in this direction by a continuous Steiner symmetrization up to time $t$. Then we stretch the space by the factor $\mathrm{e}^t$ in the same direction. This gives a function $\mathsf{w}_t$, and we estimate $\mcE(\mathsf{w}_t)-\mcE(u)$ from both sides. If $u$ is not symmetric in the direction $e$, we obtain
\begin{equation}\label{equ:sym-strategy}
  -o(t)\leqslant\mcE(\mathsf{w}_t)-\mcE(u)\leqslant-c_et+t\mcA_e(u)+o(t)\quad\text{as }t\to0^+
\end{equation}
with a constant $c_e>0$. Here $\mcA_e(u)$ is the derivative at $t=0$ of the energy of $u$ stretched by $\mathrm{e}^t$ in the direction $e$. Consequently, $\mcA_e(u)\geqslant c_e>0$. If $u$ is symmetric in the direction $e$, the same argument with $c_e=0$ gives $\mcA_e(u)\geqslant0$. On the other hand, the sum of $\mcA_e(u)$ over $N$ orthogonal directions equals $0$, because the equation is critical. Thus $u$ is symmetric in every direction, and the radial symmetry follows. The stretching is needed for the lower bound in \eqref{equ:sym-strategy}. It ensures that every superlevel set of $\mathsf{w}_t$ contains the corresponding superlevel set of $u$, and that the added part is small and close to it.

\subsection{Properties of the solution and stretching in one direction}\label{sec:sym-stretching}

By the fractional Sobolev inequality, there exists $S_\ast=S_\ast(N,s,p)>0$ such that
\begin{equation}\label{equ:sym-sobolev}
  S_\ast\norm{f}_{L^{\pst}(\mbRN)}^p\leqslant\semi{f}^p\quad\text{for any }f\in\mcD.
\end{equation}
Recall that $\mcD=\{f\in L^{\pst}(\mbRN)\colon\semi{f}<\infty\}$, see \cite[(2.1)]{bib:TwoSided}. In particular, if $G\colon\mbR\to\mbR$ is Lipschitz continuous with $G(0)=0$, then $G\circ f\in\mcD$ for any $f\in\mcD$.

If $\mu>0$, Lemma~\ref{lem:prelim-continuous}\ref{item:prelim-contsol} gives a representative of $u$ which is continuous in $\mbRNo$ and satisfies \eqref{equ:prelim-regionbounds} at every point of $\mbRNo$. The next lemma contains the corresponding properties for $\mu=0$.

\begin{lemma}\label{lem:sym-zero}
  Let $u$ be a positive weak solution of \eqref{equ:EL} with $\mu=0$. Then $u$ is bounded and has a representative which is uniformly continuous in $\mbRN$, and $u(x)\to0$ as $|x|\to\infty$.
\end{lemma}
\begin{proof}
  We divide the proof into two steps.

  \textbf{Step 1: boundedness.} We first prove that $u$ is bounded. For $\lambda>0$ and $j\in\{0,1,2,\dots\}$ let
  \begin{equation*}
    \lambda_j:=\lambda\left(2-2^{-j}\right),\qquad u_j:=(u-\lambda_j)_+,\qquad Y_j:=\int_{\mbRN}u_j^{\pst}\diopx.
  \end{equation*}
  For $a\geqslant b$ we have $0\leqslant(a-\lambda_{j+1})_+-(b-\lambda_{j+1})_+\leqslant a-b$, and hence
  \begin{equation*}
    J_p(a-b)\left((a-\lambda_{j+1})_+-(b-\lambda_{j+1})_+\right)\geqslant\left|(a-\lambda_{j+1})_+-(b-\lambda_{j+1})_+\right|^p.
  \end{equation*}
  By symmetry this holds for all $a,b\in\mbR$. Testing \eqref{equ:weakEL} with $u_{j+1}\in\mcD$ and using \eqref{equ:sym-sobolev}, we obtain
  \begin{equation*}
    S_\ast Y_{j+1}^{\frac{p}{\pst}}\leqslant\semi{u_{j+1}}^p\leqslant\int_{\mbRN}u^{\pst-1}u_{j+1}\diopx.
  \end{equation*}
  If $u_{j+1}(x)>0$, then $u_j(x)\geqslant\lambda_{j+1}-\lambda_j=2^{-j-1}\lambda$, so that $u(x)\leqslant u_j(x)+2\lambda\leqslant2^{j+3}u_j(x)$. Since $u_{j+1}\leqslant u_j$, we get
  \begin{equation*}
    S_\ast Y_{j+1}^{\frac{p}{\pst}}\leqslant2^{(j+3)(\pst-1)}Y_j,\qquad\text{and hence}\qquad Y_{j+1}\leqslant C_0b^jY_j^{\frac{\pst}{p}}
  \end{equation*}
  with $C_0>0$ and $b>1$ depending only on $N$, $s$ and $p$. Since $\pst>p$, we can define
  \begin{equation*}
    \theta:=b^{-\frac{p}{\pst-p}}\in(0,1)\qquad\text{and}\qquad\eta:=\left(\frac{\theta}{C_0}\right)^{\frac{p}{\pst-p}}.
  \end{equation*}
  If $Y_0\leqslant\eta$, then an induction on $j$ gives $Y_j\leqslant\eta\theta^j$ for every $j$, and hence $Y_j\to0$ as $j\to\infty$. Now $Y_0=\int_{\mbRN}(u-\lambda)_+^{\pst}\diopx\to0$ as $\lambda\to\infty$. Hence we can fix $\lambda$ with $Y_0\leqslant\eta$, and then $\int_{\mbRN}(u-2\lambda)_+^{\pst}\diopx\leqslant Y_j$ for every $j$ gives $u\leqslant2\lambda$ a.e.\ in $\mbRN$.

  \textbf{Step 2: continuity and decay.} We next prove the uniform continuity and the decay at infinity. By Lemma~\ref{lem:prelim-tails}\ref{item:prelim-tailsD}, $u\in W^{s,p}_{\mathrm{loc}}(\mbRN)\cap L^{p-1}_{ps}(\mbRN)$. We fix $\gamma\in(0,\min\{1,\frac{ps}{p-1}\})$ and apply Lemma~\ref{lem:holder} with $f=u$, $F=u^{\pst-1}$ and $R=1$ at an arbitrary point $z\in\mbRN$. Both $u$ and $u^{\pst-1}$ are bounded, and $\Tail(u;z,2)\leqslant C\norm{u}_{L^\infty(\mbRN)}$. The representatives obtained at different points agree on overlaps by continuity. Therefore $u$ has a continuous representative with $|u(x)-u(y)|\leqslant C|x-y|^\gamma$ whenever $|x-y|<1$, where $C$ does not depend on $x$ and $y$. In particular, $u$ is uniformly continuous. If $u(x)$ does not tend to $0$ as $|x|\to\infty$, then there exist $\ve>0$ and points $x_j$ with $|x_j|\to\infty$ and $u(x_j)\geqslant\ve$. By the uniform continuity, $u\geqslant\frac{\ve}{2}$ in $B(x_j,r)$ for some $r>0$ independent of $j$. Passing to a subsequence, we may assume that these balls are disjoint, which contradicts $u\in L^{\pst}(\mbRN)$. This finishes the proof of Lemma~\ref{lem:sym-zero}.
\end{proof}

From now on, $u$ is a fixed positive weak solution of \eqref{equ:EL} with $\mu\in[0,\mathcal{C}_{N,s,p})$, and we always use the above representative. If $\mu>0$, we set $u(0):=\infty$. For $h>0$ let
\begin{equation*}
  E_h:=\{x\in\mbRN\colon u(x)>h\}.
\end{equation*}
By \eqref{equ:prelim-regionbounds} and Lemma~\ref{lem:sym-zero}, every $E_h$ is a bounded open set, and $0\in E_h$ if $\mu>0$. The letter $e$ always denotes a unit vector in $\mbRN$, $x\cdot e$ is the Euclidean inner product, and $e^\perp:=\{x\in\mbRN\colon x\cdot e=0\}$. In this section, $C$ depends only on $N$, $s$, $p$, $\mu$ and $u$, unless another dependence is indicated.

We compute the first-order change of the energy under a stretching in one direction. We also show that the sum of these changes over $N$ orthogonal directions equals $0$. For $t\in\mbR$, we define the linear map
\begin{equation*}
  L_tx:=x+(\mathrm{e}^t-1)(x\cdot e)e,\qquad x\in\mbRN.
\end{equation*}
It stretches the direction $e$ by the factor $\mathrm{e}^t$ and fixes the hyperplane $e^\perp$. We have $L_t^{-1}=L_{-t}$ and $\det L_t=\mathrm{e}^t$. For a nonnegative function $f\in\mcD$ let
\begin{equation}\label{equ:sym-Ae}
  \begin{split}
    \mcA_e(f):={}&\frac{1}{p}\int_{\mbRN}\int_{\mbRN}|f(x)-f(y)|^pk(x,y)\left[2-(N+ps)\frac{((x-y)\cdot e)^2}{|x-y|^2}\right]\diopx\diopy\\
    &-\frac{\mu}{p}\int_{\mbRN}\frac{f^p}{|x|^{ps}}\left[1-ps\frac{(x\cdot e)^2}{|x|^2}\right]\diopx-\frac{1}{\pst}\int_{\mbRN}f^{\pst}\diopx.
  \end{split}
\end{equation}

\begin{lemma}\label{lem:sym-expansion}
  There exists $C$, depending only on $N$, $s$, $p$ and $\mu$, such that for any unit vector $e$, any nonnegative $f\in\mcD$ and any $t\in[0,1]$,
  \begin{equation}\label{equ:sym-expansion}
    \left|\mcE(f\circ L_{-t})-\mcE(f)-t\mcA_e(f)\right|\leqslant Ct^2\left(\semi{f}^p+\int_{\mbRN}\frac{f^p}{|x|^{ps}}\diopx+\int_{\mbRN}f^{\pst}\diopx\right).
  \end{equation}
\end{lemma}
\begin{proof}
  The change of variables $x\mapsto L_tx$ gives
  \begin{equation}\label{equ:sym-stretchedenergy}
    \begin{split}
      \mcE(f\circ L_{-t})={}&\frac{\mathrm{e}^{2t}}{p}\int_{\mbRN}\int_{\mbRN}\frac{|f(x)-f(y)|^p}{|L_t(x-y)|^{N+ps}}\diopx\diopy\\
      &-\frac{\mu\mathrm{e}^t}{p}\int_{\mbRN}\frac{f^p}{|L_tx|^{ps}}\diopx-\frac{\mathrm{e}^t}{\pst}\int_{\mbRN}f^{\pst}\diopx.
    \end{split}
  \end{equation}
  For $z\neq0$ we have
  \begin{equation*}
    \frac{|L_tz|^2}{|z|^2}=1+(\mathrm{e}^{2t}-1)\frac{(z\cdot e)^2}{|z|^2}.
  \end{equation*}
  For $t\in[0,1]$ this quotient lies between $1$ and $\mathrm{e}^2$, and its first two derivatives in $t$ are bounded uniformly in $z$ and $e$. Taylor's formula at $t=0$ yields
  \begin{gather*}
    \left|\mathrm{e}^{2t}\frac{|z|^{N+ps}}{|L_tz|^{N+ps}}-1-t\left[2-(N+ps)\frac{(z\cdot e)^2}{|z|^2}\right]\right|\leqslant Ct^2,\\
    \left|\mathrm{e}^t\frac{|z|^{ps}}{|L_tz|^{ps}}-1-t\left[1-ps\frac{(z\cdot e)^2}{|z|^2}\right]\right|\leqslant Ct^2.
  \end{gather*}
  We insert the first estimate with $z=x-y$ and the second one with $z=x$ into \eqref{equ:sym-stretchedenergy}, and use $|\mathrm{e}^t-1-t|\leqslant Ct^2$ in the last term. This gives \eqref{equ:sym-expansion} and finishes the proof of Lemma~\ref{lem:sym-expansion}.
\end{proof}

\begin{lemma}\label{lem:sym-sumzero}
  For any orthonormal basis $e_1,\dots,e_N$ of $\mbRN$, we have $\sum_{j=1}^N\mcA_{e_j}(u)=0$.
\end{lemma}
\begin{proof}
  Since $\sum_{j=1}^N(z\cdot e_j)^2=|z|^2$, summing \eqref{equ:sym-Ae} over $j$ gives
  \begin{equation*}
    \sum_{j=1}^N\mcA_{e_j}(u)=\frac{N-ps}{p}\semi{u}^p-\frac{N-ps}{p}\mu\int_{\mbRN}\frac{u^p}{|x|^{ps}}\diopx-\frac{N}{\pst}\int_{\mbRN}u^{\pst}\diopx.
  \end{equation*}
  The exponent $\pst$ is critical, that is, $\frac{N}{\pst}=\frac{N-ps}{p}$. Thus the right-hand side equals
  \begin{equation*}
    \frac{N-ps}{p}\left(\semi{u}^p-\mu\int_{\mbRN}\frac{u^p}{|x|^{ps}}\diopx-\int_{\mbRN}u^{\pst}\diopx\right),
  \end{equation*}
  and this equals $0$ by \eqref{equ:weakEL} with $\vp=u$. This finishes the proof of Lemma~\ref{lem:sym-sumzero}.
\end{proof}

\subsection{Continuous Steiner symmetrization on the line}\label{sec:sym-line}

In this subsection, we recall the continuous Steiner symmetrization of Brock \cite{bib:Brock1995,bib:Brock2000}. For the convenience of the reader, we prove the properties which we need. We start with subsets of the line, then we study two parallel sections, and finally we apply the symmetrization to $u$.

Let $A\subset\mbR$ be a union of finitely many bounded open intervals whose closures are disjoint. We let every interval keep its length and move its midpoint $c$ according to
\begin{equation}\label{equ:sym-velocity}
  \frac{\diop c}{\diop t}=-c.
\end{equation}
When intervals touch each other, all the intervals in contact are merged into one open interval, which then moves by the same rule. Each contact reduces the number of intervals, so there are only finitely many contacts. We denote by $\mcS_tA$ the set obtained at time $t\geqslant0$.

If $A\subset A'$ are two such sets, then $\mcS_tA\subset\mcS_tA'$. Indeed, an interval with midpoint $c$ and length $\ell$ is contained in an interval with midpoint $c'$ and length $\ell'$ if and only if $|c-c'|\leqslant\frac{\ell'-\ell}{2}$. By \eqref{equ:sym-velocity}, $|c-c'|$ is nonincreasing between two contacts, while the lengths are constant. If two intervals of $\mcS_tA$ contained in the same interval of $\mcS_tA'$ touch, then the merged interval is contained in it as well. If they are contained in different intervals of $\mcS_tA'$, then the contact point is a common endpoint of these intervals, which are therefore merged at the same time.

For a bounded open set $A\subset\mbR$, we choose finite unions $A_1\subset A_2\subset\cdots$ as above with $\ol{A_j}\subset A$ and $\bigcup_jA_j=A$, and define
\begin{equation*}
  \mcS_tA:=\bigcup_j\mcS_tA_j.
\end{equation*}
If $\{A_j'\}$ is another such sequence, then by compactness every $A_j$ is contained in some $A_i'$, and vice versa. By the monotonicity above, $\mcS_tA$ does not depend on the choice of the sequence. If $A$ itself is a finite union, the set given by the second definition is contained in the one given by the first definition, and both sets have measure $|A|$. They can differ only at contact points. From now on, we use the second definition, and we obtain the pointwise inclusions below by taking increasing unions. For $r>0$ we write $rA:=\{r\xi\colon\xi\in A\}$.

\begin{lemma}\label{lem:sym-line}
  Let $A$ and $A'$ be bounded open subsets of $\mbR$ and let $t\geqslant0$. Then $\mcS_tA$ is open, and the following statements hold.
  \begin{enumerate}
    \item\label{item:sym-line-measure} $|\mcS_tA|=|A|$, and $\mcS_tA\subset\mcS_tA'$ if $A\subset A'$.
    \item\label{item:sym-line-bounded} If $A\subset(-R,R)$, then $\mcS_tA\subset(-R,R)$, and every point of $\mcS_tA$ has distance at most $Rt$ from $\ol{A}$.
    \item\label{item:sym-line-inclusion} $A\subset\mathrm{e}^t\mcS_tA$ and $|\mathrm{e}^t\mcS_tA\setminus A|=(\mathrm{e}^t-1)|A|$.
  \end{enumerate}
\end{lemma}
\begin{proof}
  We prove the statements for finite unions of intervals and the first definition. They then hold for each $A_j$ in the second definition, and they pass to increasing unions.

  \ref{item:sym-line-measure} The lengths are preserved, and the inclusion was shown above.

  \ref{item:sym-line-bounded} The interval $(-R,R)$ does not move, so the inclusion follows from \ref{item:sym-line-measure}. We label the points of $A$ by the length of the part of $A$ to their left. The position of the point with a given label is continuous in $t$, and between two contacts its velocity is $-c$, where $c\in(-R,R)$ is the midpoint of the interval containing it. Hence it moves by at most $Rt$. The remaining points of $\mcS_tA$ are finitely many former contact points. They are limits of points with a label, so the estimate holds for them as well.

  \ref{item:sym-line-inclusion} Between two contacts, the endpoints $c\pm\frac{\ell}{2}$ of an interval of $\mcS_tA$ satisfy
  \begin{equation*}
    \frac{\diop}{\diop t}\left[\mathrm{e}^t\left(c\pm\frac{\ell}{2}\right)\right]=\pm\frac{\mathrm{e}^t\ell}{2}.
  \end{equation*}
  Thus the left endpoint of the stretched interval moves to the left and the right endpoint moves to the right. At a contact the set only gains the contact points. Hence $\mathrm{e}^t\mcS_tA$ is increasing in $t$, and it equals $A$ for $t=0$. This gives the inclusion. The identity for the measures follows from the inclusion and $|\mathrm{e}^t\mcS_tA|=\mathrm{e}^t|A|$. This finishes the proof of Lemma~\ref{lem:sym-line}.
\end{proof}

To measure the asymmetry of two parallel sections, we compare the second moment of the difference of two points with its value for two intervals with the same midpoint. For nonempty bounded open sets $A,B\subset\mbR$ we define
\begin{equation}\label{equ:sym-defect}
  \mfD(A,B):=\int_A\int_B(\xi-\eta)^2\diop\eta\diop\xi-\frac{|A|^3|B|+|A||B|^3}{12},
\end{equation}
and we set $\mfD(A,B):=0$ if $A$ or $B$ is empty.

\begin{lemma}\label{lem:sym-defect}
  Let $A,B\subset\mbR$ be nonempty bounded open sets.
  \begin{enumerate}
    \item\label{item:sym-defect-sign} $\mfD(A,B)\geqslant0$, and $\mfD(A,B)=0$ if and only if $A$ and $B$ coincide, up to null sets, with two intervals which have the same midpoint.
    \item\label{item:sym-defect-decay} $\mfD(\mcS_tA,\mcS_tB)\leqslant\mathrm{e}^{-2t}\mfD(A,B)$ for any $t\geqslant0$.
  \end{enumerate}
\end{lemma}
\begin{proof}
  \ref{item:sym-defect-sign} Let $m_A$ and $m_B$ be the barycenters of $A$ and $B$. Expanding the square, we get
  \begin{equation*}
    \begin{split}
      \mfD(A,B)={}&|A||B|(m_A-m_B)^2+|B|\left[\int_A(\xi-m_A)^2\diop\xi-\frac{|A|^3}{12}\right]\\
      &+|A|\left[\int_B(\eta-m_B)^2\diop\eta-\frac{|B|^3}{12}\right].
    \end{split}
  \end{equation*}
  Among all measurable sets of a given length, the integral of $(\xi-m_A)^2$ is minimal exactly for the interval with midpoint $m_A$, up to null sets, and the minimum is $\frac{|A|^3}{12}$. The same holds for $B$, and the assertion follows.

  \ref{item:sym-defect-decay} Assume first that $A$ and $B$ are finite unions of intervals. Let $c_i,\ell_i$ and $c_j',\ell_j'$ be the midpoints and lengths of the intervals of $\mcS_tA$ and $\mcS_tB$, respectively. A direct computation gives
  \begin{equation*}
    \int_{c_i-\frac{\ell_i}{2}}^{c_i+\frac{\ell_i}{2}}\int_{c_j'-\frac{\ell_j'}{2}}^{c_j'+\frac{\ell_j'}{2}}(\xi-\eta)^2\diop\eta\diop\xi=\ell_i\ell_j'(c_i-c_j')^2+\frac{\ell_i^3\ell_j'+\ell_i(\ell_j')^3}{12}.
  \end{equation*}
  Since $\sum_i\ell_i^3\leqslant|A|^3$ and $\sum_j(\ell_j')^3\leqslant|B|^3$, summing over $i$ and $j$ yields
  \begin{equation*}
    \mfD(\mcS_tA,\mcS_tB)\leqslant\sum_{i,j}\ell_i\ell_j'(c_i-c_j')^2.
  \end{equation*}
  Between two contacts the lengths are constant and $\frac{\diop}{\diop t}(c_i-c_j')=-(c_i-c_j')$. Therefore
  \begin{equation*}
    \frac{\diop}{\diop t}\mfD(\mcS_tA,\mcS_tB)=-2\sum_{i,j}\ell_i\ell_j'(c_i-c_j')^2\leqslant-2\mfD(\mcS_tA,\mcS_tB).
  \end{equation*}
  The quantity $\mfD(\mcS_tA,\mcS_tB)$ is continuous at the contacts, since the endpoints of the intervals move continuously and a contact changes the sets only by finitely many points. Integrating the last inequality proves the claim in this case. For general bounded open sets we pass to the limit along increasing finite unions. This finishes the proof of Lemma~\ref{lem:sym-defect}.
\end{proof}

The next lemma shows that the interaction of two sets increases along the symmetrization, and it bounds the increase from below in terms of $\mfD$.

\begin{lemma}\label{lem:sym-interaction}
  Let $A,B\subset\mbR$ be bounded open sets, let $t\geqslant0$, and let $\mathsf{k}\colon\mbR\to[0,\infty)$ be a bounded even function which is nonincreasing on $(0,\infty)$. Then
  \begin{equation}\label{equ:sym-interaction}
    \int_{\mcS_tA}\int_{\mcS_tB}\mathsf{k}(\xi-\eta)\diop\eta\diop\xi\geqslant\int_A\int_BK(\xi-\eta)\diop\eta\diop\xi.
  \end{equation}
  If, in addition, $A,B\subset(-R,R)$ and $\mathsf{k}(a)+\kappa a^2$ is nonincreasing in $a\in(0,2R]$ for some $\kappa>0$, then
  \begin{equation}\label{equ:sym-interactionstrict}
    \int_{\mcS_tA}\int_{\mcS_tB}\mathsf{k}(\xi-\eta)\diop\eta\diop\xi-\int_A\int_BK(\xi-\eta)\diop\eta\diop\xi\geqslant\kappa\left(1-\mathrm{e}^{-2t}\right)\mfD(A,B).
  \end{equation}
\end{lemma}
\begin{proof}
  For $\ell>0$ and $z\in\mbR$ let $\mathsf{k}^\ell(z):=\int_{z-\frac{\ell}{2}}^{z+\frac{\ell}{2}}\mathsf{k}(a)\diop a$. This function is even and Lipschitz continuous, and for a.e.\ $z>0$ its derivative is $\mathsf{k}(z+\frac{\ell}{2})-\mathsf{k}(z-\frac{\ell}{2})\leqslant0$, because $|z-\frac{\ell}{2}|\leqslant z+\frac{\ell}{2}$. Hence $\mathsf{k}^\ell$ is nonincreasing on $(0,\infty)$. For two intervals with midpoints $c,c'$ and lengths $\ell,\ell'$, the double integral of $\mathsf{k}(\xi-\eta)$ equals
  \begin{equation*}
    \int_{c-c'-\frac{\ell'}{2}}^{c-c'+\frac{\ell'}{2}}\mathsf{k}^\ell(a)\diop a.
  \end{equation*}
  By the same argument applied to $\mathsf{k}^\ell$, it is a nonincreasing function of $|c-c'|$.

  Let $A$ and $B$ be finite unions of intervals. Between two contacts the distance of any midpoint of $\mcS_tA$ to any midpoint of $\mcS_tB$ is nonincreasing, so the left-hand side of \eqref{equ:sym-interaction} is nondecreasing in $t$. Since $\mathsf{k}$ is bounded, it is continuous at the contacts for the same reason as in the proof of Lemma~\ref{lem:sym-defect}. This proves \eqref{equ:sym-interaction} for finite unions, and the general case follows by monotone convergence.

  For the second part, let $\tilde{\mathsf{k}}(a):=\mathsf{k}(a)+\kappa a^2$ for $|a|\leqslant2R$ and $\tilde{\mathsf{k}}(a):=\tilde{\mathsf{k}}(2R)$ for $|a|>2R$. Then \eqref{equ:sym-interaction} holds for $\tilde{\mathsf{k}}$. By Lemma~\ref{lem:sym-line}\ref{item:sym-line-bounded}, $\mcS_tA$ and $\mcS_tB$ are contained in $(-R,R)$, so only the values $|\xi-\eta|<2R$ occur. Since $|\mcS_tA|=|A|$ and $|\mcS_tB|=|B|$, the left-hand side of \eqref{equ:sym-interactionstrict} is at least
  \begin{equation*}
    \kappa\left[\int_A\int_B(\xi-\eta)^2\diop\eta\diop\xi-\int_{\mcS_tA}\int_{\mcS_tB}(\xi-\eta)^2\diop\eta\diop\xi\right]=\kappa\left[\mfD(A,B)-\mfD(\mcS_tA,\mcS_tB)\right],
  \end{equation*}
  and \eqref{equ:sym-interactionstrict} follows from Lemma~\ref{lem:sym-defect}\ref{item:sym-defect-decay}. This finishes the proof of Lemma~\ref{lem:sym-interaction}.
\end{proof}

\subsection{Symmetrization of the solution and decrease of the energy}\label{sec:sym-decrease}

We fix a unit vector $e$ and write $x=\xi e+x'$ with $\xi\in\mbR$ and $x'\in e^\perp$. For a set $E\subset\mbRN$ and $x'\in e^\perp$, we denote by
\begin{equation*}
  E(x'):=\{\xi\in\mbR\colon\xi e+x'\in E\}
\end{equation*}
its section over $x'$. If $E$ is a bounded open set, let $\mcS_tE$ be the set with the sections $(\mcS_tE)(x'):=\mcS_t(E(x'))$, $x'\in e^\perp$. For $t\geqslant0$ and $x\in\mbRN$, we define
\begin{equation}\label{equ:sym-wt}
  \mcS_tu(x):=\int_0^\infty\mathbf{1}_{\mcS_tE_h}(x)\diop h\qquad\text{and}\qquad \mathsf{w}_t(x):=\mcS_tu(L_{-t}x).
\end{equation}
The function $\mathsf{w}_t$ is obtained from $u$ by the symmetrization at time $t$ followed by the stretching by $\mathrm{e}^t$. Both operations are performed in the direction $e$.

\begin{lemma}\label{lem:sym-levels}
  For any $t\geqslant0$ and $h>0$, the sets $\{\mcS_tu>h\}=\mcS_tE_h$ and $\{\mathsf{w}_t>h\}=L_t\mcS_tE_h$ are open, and
  \begin{equation}\label{equ:sym-levels}
    |\mcS_tE_h|=|E_h|,\qquad E_h\subset L_t\mcS_tE_h,\qquad|L_t\mcS_tE_h\setminus E_h|=\left(\mathrm{e}^t-1\right)|E_h|.
  \end{equation}
  In particular, $\mathsf{w}_t\geqslant u$ in $\mbRN$.
\end{lemma}
\begin{proof}
  Let $P$ be a finite union of open intervals with rational endpoints and disjoint closures. The closure of $P$ is contained in the section $E_h(x')$ if and only if the minimum of $u(\xi e+x')$ over $\xi\in\ol{P}$ is larger than $h$. For fixed $P$, the set of all such $(x',h)$ is open, and if it contains $(x',h)$, it also contains $(x',\tau)$ for some $\tau>h$. Every compact subset of $E_h(x')$ is contained in such a set $P$. By the definition of $\mcS_t$ and the monotonicity, $\mcS_t(E_h(x'))$ is therefore the union of $\mcS_tP$ over all such $P$. Hence the set $\{(x,h)\colon x\in\mcS_tE_h\}$ is open and
  \begin{equation*}
    \mcS_tE_h=\bigcup_{\tau>h}\mcS_tE_\tau.
  \end{equation*}
  The sets $\mcS_tE_h$ are nonincreasing in $h$ by Lemma~\ref{lem:sym-line}\ref{item:sym-line-measure}, so \eqref{equ:sym-wt} gives $\{\mcS_tu>h\}=\mcS_tE_h$ and hence $\{\mathsf{w}_t>h\}=L_t\mcS_tE_h$. The section of $L_t\mcS_tE_h$ over $x'$ is $\mathrm{e}^t\mcS_t(E_h(x'))$. Therefore \eqref{equ:sym-levels} follows from Lemma~\ref{lem:sym-line} and Fubini's theorem. The inclusion in \eqref{equ:sym-levels} holds for every $h>0$, which means $\mathsf{w}_t\geqslant u$. This finishes the proof of Lemma~\ref{lem:sym-levels}.
\end{proof}

The inclusion and the volume identity in \eqref{equ:sym-levels} and the first-order term of the seminorm in \eqref{equ:sym-Ae} also appear in \cite{bib:WX2026}.

We now prove that the symmetrization decreases the energy of $u$ at least linearly in $t$ if $u$ is not symmetric in the direction $e$. We say that $u$ is \emph{Steiner symmetric in the direction} $e$ if there exists $a\in\mbR$ such that, for a.e.\ $(x',h)\in e^\perp\times(0,\infty)$, the section $E_h(x')$ is either empty or coincides up to a null set with an interval with midpoint $a$. In this case $u$ is invariant a.e.\ under the reflection with respect to the hyperplane $\{x\cdot e=a\}$. We first estimate the seminorm of the function $\mcS_tu$ defined in \eqref{equ:sym-wt}.

\begin{lemma}\label{lem:sym-seminorm}
  For any $t\geqslant0$ we have $\mcS_tu\in\mcD$ and $\semi{\mcS_tu}\leqslant\semi{u}$. If $u$ is not Steiner symmetric in the direction $e$, then there exists $c_e>0$, depending on $u$ and $e$, such that
  \begin{equation}\label{equ:sym-seminormdecrease}
    \frac{1}{p}\semi{\mcS_tu}^p\leqslant\frac{1}{p}\semi{u}^p-c_et\quad\text{for any }t\in(0,1].
  \end{equation}
\end{lemma}
\begin{proof}
  We divide the proof into three steps.

  \textbf{Step 1: a formula for the seminorm.} We claim that, for any $a,b\geqslant0$,
  \begin{equation}\label{equ:sym-layercake}
    |a-b|^p=p(p-1)\iint_{\{0<\tau<h\}}(h-\tau)^{p-2}\left(\mathbf{1}_{\{a>h\}}\mathbf{1}_{\{b\leqslant\tau\}}+\mathbf{1}_{\{b>h\}}\mathbf{1}_{\{a\leqslant\tau\}}\right)\diop\tau\diop h.
  \end{equation}
  By symmetry we may assume that $a\geqslant b$. Then only the first product contributes, and the right-hand side equals
  \begin{equation*}
    p(p-1)\int_b^a\int_b^h(h-\tau)^{p-2}\diop\tau\diop h=p\int_b^a(h-b)^{p-1}\diop h=(a-b)^p,
  \end{equation*}
  which proves \eqref{equ:sym-layercake}. For $\rho>0$ let $\mathsf{k}_\rho(r):=(\rho^2+r^2)^{-\frac{N+ps}{2}}$, $r\in\mbR$. We apply \eqref{equ:sym-layercake} with $a=u(x)$ and $b=u(y)$, multiply by $k(x,y)$ and integrate. By Tonelli's theorem and the symmetry of $k$,
  \begin{equation}\label{equ:sym-seminormlevels}
    \begin{split}
      \semi{u}^p=2p(p-1)&\iint_{\{0<\tau<h\}}(h-\tau)^{p-2}\\
      &\times\int_{e^\perp}\int_{e^\perp}\left[\int_{E_h(x')}\int_{\mbR\setminus E_\tau(y')}\mathsf{k}_{|x'-y'|}(\xi-\eta)\diop\eta\diop\xi\right]\diop x'\diop y'\diop\tau\diop h.
    \end{split}
  \end{equation}
  By Lemma~\ref{lem:sym-levels}, the same formula holds for $\mcS_tu$ if $E_h(x')$ and $E_\tau(y')$ are replaced by $\mcS_t(E_h(x'))$ and $\mcS_t(E_\tau(y'))$.

  \textbf{Step 2: the seminorm does not increase.} Since $N\geqslant2$, the set $\{x'=y'\}$ is a null set in $e^\perp\times e^\perp$. If $x'\neq y'$, then $\mathsf{k}_{|x'-y'|}$ is bounded and integrable on $\mbR$, and for bounded open sets $A,B\subset\mbR$,
  \begin{equation}\label{equ:sym-complement}
    \int_A\int_{\mbR\setminus B}\mathsf{k}_{|x'-y'|}(\xi-\eta)\diop\eta\diop\xi=|A|\int_{\mbR}\mathsf{k}_{|x'-y'|}(r)\diop r-\int_A\int_BK_{|x'-y'|}(\xi-\eta)\diop\eta\diop\xi.
  \end{equation}
  The first term on the right-hand side does not change if $A$ is replaced by $\mcS_tA$. By \eqref{equ:sym-interaction}, the bracket in \eqref{equ:sym-seminormlevels} does not increase along the symmetrization. Hence $\semi{\mcS_tu}\leqslant\semi{u}$. Moreover, $\norm{\mcS_tu}_{L^{\pst}(\mbRN)}=\norm{u}_{L^{\pst}(\mbRN)}$ by \eqref{equ:sym-levels}, and therefore $\mcS_tu\in\mcD$.

  \textbf{Step 3: strict decrease.} We first show that $\mfD$ is positive on a set of positive measure if $u$ is not Steiner symmetric in the direction $e$. Since the set $\{(x,h)\colon x\in E_h\}$ is open, $\mfD(E_h(x'),E_\tau(y'))$ is a measurable function of $(x',h,y',\tau)$ by Tonelli's theorem. Suppose that $\mfD(E_h(x'),E_\tau(y'))=0$ for a.e.\ $(x',h,y',\tau)$. By Fubini's theorem, we can fix $(y',\tau)$ such that $E_\tau(y')$ is nonempty and $\mfD(E_h(x'),E_\tau(y'))=0$ for a.e.\ $(x',h)$. By Lemma~\ref{lem:sym-defect}\ref{item:sym-defect-sign}, almost every nonempty section $E_h(x')$ then coincides up to a null set with an interval whose midpoint is the midpoint of $E_\tau(y')$, so that $u$ is Steiner symmetric in the direction $e$.

  Assume now that $u$ is not Steiner symmetric in the direction $e$. Then $\mfD(E_h(x'),E_\tau(y'))>0$ on a set of positive measure. Since $\mfD$ is symmetric in its two arguments and $\{h=\tau\}$ is a null set, this set has a part of positive measure in $\{\tau<h\}$, and we can choose $n\geqslant1$ such that the part in $\{\frac{1}{n}<\tau<h<n\}$ still has positive measure. Let $R>0$ be such that $E_{\frac{1}{n}}\subset B_R$. For $\frac{1}{n}<\tau<h<n$, all nonempty sections $E_h(x')$ and $E_\tau(y')$ are contained in $(-R,R)$, and $|x'|,|y'|<R$. If $0<\rho\leqslant2R$ and $0\leqslant z\leqslant4R^2$, then
  \begin{equation*}
    \frac{\diop}{\diop z}\left(\rho^2+z\right)^{-\frac{N+ps}{2}}=-\frac{N+ps}{2}\left(\rho^2+z\right)^{-\frac{N+ps}{2}-1}\leqslant-\kappa,\qquad\kappa:=\frac{N+ps}{2}\left(8R^2\right)^{-\frac{N+ps}{2}-1}.
  \end{equation*}
  Hence $\mathsf{k}_\rho(r)+\kappa r^2$ is nonincreasing in $r\in(0,2R]$, and $\kappa$ does not depend on $\rho$, $h$, $\tau$ and $t$. Let $\frac{1}{n}<\tau<h<n$ and $x'\neq y'$. If both sections are nonempty, then $|x'-y'|\leqslant2R$ and we use \eqref{equ:sym-interactionstrict}. If one of them is empty, both sides of \eqref{equ:sym-interactionstrict} equal $0$. For all other $(h,\tau)$ we use \eqref{equ:sym-interaction}. By Step 2, the integrals in \eqref{equ:sym-seminormlevels} for $u$ and $\mcS_tu$ are finite, and we may subtract them. By \eqref{equ:sym-complement},
  \begin{equation*}
    \begin{split}
      \semi{u}^p-\semi{\mcS_tu}^p\geqslant2p(p-1)\kappa\left(1-\mathrm{e}^{-2t}\right)&\iint_{\{\frac{1}{n}<\tau<h<n\}}(h-\tau)^{p-2}\\
      &\times\int_{e^\perp}\int_{e^\perp}\mfD\left(E_h(x'),E_\tau(y')\right)\diop x'\diop y'\diop\tau\diop h.
    \end{split}
  \end{equation*}
  The integral on the right-hand side is positive by the choice of $n$ and does not depend on $t$. It is finite, because $\mfD$ is bounded for sections in $(-R,R)$, the variables range over a bounded set, and $p-2>-1$. Since $1-\mathrm{e}^{-2t}\geqslant(1-\mathrm{e}^{-2})t$ for $t\in[0,1]$, we obtain \eqref{equ:sym-seminormdecrease}. This finishes the proof of Lemma~\ref{lem:sym-seminorm}.
\end{proof}

\begin{lemma}\label{lem:sym-energydecrease}
  For any $t\geqslant0$ we have $\mcE(\mcS_tu)\leqslant\mcE(u)$. If $u$ is not Steiner symmetric in the direction $e$, then $\mcE(\mcS_tu)\leqslant\mcE(u)-c_et$ for any $t\in(0,1]$, where $c_e>0$ is the constant in \eqref{equ:sym-seminormdecrease}.
\end{lemma}
\begin{proof}
  By \eqref{equ:sym-levels}, the critical term does not change. We next consider the Hardy term. For $x'\in e^\perp\setminus\{0\}$, the function $\xi\mapsto(\xi^2+|x'|^2)^{-\frac{ps}{2}}$ is bounded, even, and decreasing on $(0,\infty)$. Its integral over an interval of fixed length does not decrease when the midpoint of the interval moves towards $0$. By \eqref{equ:sym-velocity}, for any bounded open set $A\subset\mbR$ its integral over $\mcS_tA$ is at least the one over $A$. Integrating over $x'$ and $h$, we get
  \begin{equation*}
    \int_{\mbRN}\frac{(\mcS_tu)^p}{|x|^{ps}}\diopx=\int_0^\infty ph^{p-1}\int_{\mcS_tE_h}\frac{\diopx}{|x|^{ps}}\diop h\geqslant\int_{\mbRN}\frac{u^p}{|x|^{ps}}\diopx.
  \end{equation*}
  Since $\mu\geqslant0$, the Hardy term does not increase the energy. Together with Lemma~\ref{lem:sym-seminorm}, this finishes the proof of Lemma~\ref{lem:sym-energydecrease}.
\end{proof}

\subsection{Lower bound for the energy of the stretched function}\label{sec:sym-remainder}

Recall from \eqref{equ:sym-wt} that $\mathsf{w}_t=(\mcS_tu)\circ L_{-t}$. By Lemma~\ref{lem:sym-seminorm} and a linear change of variables, $\mathsf{w}_t\in\mcD$. We now prove the lower bound in \eqref{equ:sym-strategy}.

\begin{proposition}\label{prop:sym-remainder}
  We have
  \begin{equation*}
    \liminf_{t\to0^+}\frac{\mcE(\mathsf{w}_t)-\mcE(u)}{t}\geqslant0.
  \end{equation*}
\end{proposition}
\begin{proof}
  We first show that the superlevel sets grow only near the original ones. Then we use the convexity of the seminorm and the equation of $u$ to reduce the claim to two integrals over the added parts, and we estimate these integrals. For $h>0$ and $t\in(0,1]$ let
  \begin{equation*}
    F_{h,t}:=\{\mathsf{w}_t>h\}\setminus E_h=\{x\in\mbRN\colon u(x)\leqslant h<\mathsf{w}_t(x)\}.
  \end{equation*}
  By \eqref{equ:sym-levels},
  \begin{equation}\label{equ:sym-addedvolume}
    |F_{h,t}|=\left(\mathrm{e}^t-1\right)|E_h|\leqslant Ct|E_h|.
  \end{equation}

  \textbf{Step 1: the added part is close to the original set.} We claim that, for every $h>0$ with $E_h\neq\emptyset$,
  \begin{equation}\label{equ:sym-closelevels}
    \lim_{t\to0^+}\sup_{x\in F_{h,t}}\left(h-u(x)\right)=0.
  \end{equation}
  Let $R>0$ be such that $E_h\subset B_R$. By Lemma~\ref{lem:sym-line}\ref{item:sym-line-bounded}, every point of $\mcS_tE_h$ belongs to $B_{2R}$ and has distance at most $Rt$ from $\ol{E_h}$. Since $|L_tz-z|\leqslant(\mathrm{e}^t-1)|z|$, every $x\in F_{h,t}$ has distance at most $C_ht$ from some point $y\in\ol{E_h}$. If $\mu>0$, then $E_h$ contains a ball centered at the origin, and $x\notin E_h$. Hence, for small $t$, both $x$ and $y$ lie in a fixed compact subset of $\mbRNo$. If $\mu=0$, they lie in a fixed compact subset of $\mbRN$. In both cases $u$ is uniformly continuous on this compact set. Since $u(y)\geqslant h$ by continuity and $u(x)\leqslant h$, the claim follows.

  \textbf{Step 2: reduction to two integrals.} Let $\vp:=\mathsf{w}_t-u\in\mcD$. By Lemma~\ref{lem:sym-levels}, we have $\vp\geqslant0$ a.e.\ in $\mbRN$. By the convexity of $a\mapsto|a|^p$,
  \begin{equation*}
    \frac{1}{p}\semi{\mathsf{w}_t}^p-\frac{1}{p}\semi{u}^p\geqslant\int_{\mbRN}\int_{\mbRN}J_p\left(u(x)-u(y)\right)\left(\vp(x)-\vp(y)\right)k(x,y)\diopx\diopy.
  \end{equation*}
  Using \eqref{equ:weakEL} for the right-hand side, we obtain
  \begin{equation*}
    \mcE(\mathsf{w}_t)-\mcE(u)\geqslant-\mu I_1(t)-I_2(t),
  \end{equation*}
  where
  \begin{equation*}
    I_1(t):=\int_{\mbRN}\frac{1}{|x|^{ps}}\left[\frac{\mathsf{w}_t^p-u^p}{p}-u^{p-1}\vp\right]\diopx,\qquad I_2(t):=\int_{\mbRN}\left[\frac{\mathsf{w}_t^{\pst}-u^{\pst}}{\pst}-u^{\pst-1}\vp\right]\diopx.
  \end{equation*}
  For $q>1$ and $0\leqslant a\leqslant b$ we have
  \begin{equation*}
    \frac{b^q-a^q}{q}-a^{q-1}(b-a)=\int_a^b\left(h^{q-1}-a^{q-1}\right)\diop h.
  \end{equation*}
  We take $a=u(x)$ and $b=\mathsf{w}_t(x)$. By Tonelli's theorem,
  \begin{equation}\label{equ:sym-I1I2}
    I_1(t)=\int_0^\infty\int_{F_{h,t}}\frac{h^{p-1}-u^{p-1}}{|x|^{ps}}\diopx\diop h,\qquad I_2(t)=\int_0^\infty\int_{F_{h,t}}\left(h^{\pst-1}-u^{\pst-1}\right)\diopx\diop h.
  \end{equation}
  It remains to prove that $I_2(t)=o(t)$, and that $I_1(t)=o(t)$ if $\mu>0$.

  \textbf{Step 3: the critical term.} Fix $h>0$ with $E_h\neq\emptyset$. By \eqref{equ:sym-addedvolume} and \eqref{equ:sym-closelevels}, the inner integral of $I_2(t)$ is $o(t)$ as $t\to0^+$. It is also bounded by $Cth^{\pst-1}|E_h|$, and
  \begin{equation*}
    \int_0^\infty h^{\pst-1}|E_h|\diop h=\frac{1}{\pst}\int_{\mbRN}u^{\pst}\diopx<\infty.
  \end{equation*}
  Dividing by $t$ and using the dominated convergence theorem, we get $I_2(t)=o(t)$.

  \textbf{Step 4: the Hardy term.} Let $\mu>0$. We set $R_h:=h^{-\frac{1}{\mu_2}}$ for $0<h\leqslant1$ and $R_h:=h^{-\frac{1}{\mu_1}}$ for $h>1$. For fixed $\lambda>0$, the quotient $\frac{R_{\lambda h}}{R_h}$ is bounded from above and below by positive constants independent of $h$. Hence \eqref{equ:prelim-regionbounds} gives a constant $C\geqslant1$ such that
  \begin{equation*}
    B_{C^{-1}R_h}\subset E_h\subset B_{CR_h}\quad\text{for any }h>0.
  \end{equation*}
  Since $F_{h,t}\cap E_h=\emptyset$, we have $|x|\geqslant C^{-1}R_h$ on $F_{h,t}$. Together with \eqref{equ:sym-addedvolume} and $|x|\leqslant CR_h$ on $E_h$, this yields
  \begin{equation*}
    \int_{F_{h,t}}\frac{\diopx}{|x|^{ps}}\leqslant CR_h^{-ps}|F_{h,t}|\leqslant CtR_h^{-ps}|E_h|\leqslant Ct\int_{E_h}\frac{\diopx}{|x|^{ps}}.
  \end{equation*}
  Therefore the inner integral of $I_1(t)$ is bounded by $Cth^{p-1}\int_{E_h}|x|^{-ps}\diopx$, and by \eqref{equ:hardyinequality},
  \begin{equation*}
    \int_0^\infty h^{p-1}\int_{E_h}\frac{\diopx}{|x|^{ps}}\diop h=\frac{1}{p}\int_{\mbRN}\frac{u^p}{|x|^{ps}}\diopx<\infty.
  \end{equation*}
  For fixed $h$, the inner integral is $o(t)$ by \eqref{equ:sym-closelevels}. The dominated convergence theorem gives $I_1(t)=o(t)$. Together with Step 2 and Step 3, this finishes the proof of Proposition~\ref{prop:sym-remainder}.
\end{proof}

\subsection{Proof of the symmetry theorem}\label{sec:sym-proof}

We combine the results of the previous subsections and show that $u$ is Steiner symmetric in every direction.

\begin{proposition}\label{prop:sym-sign}
  For any unit vector $e$ we have $\mcA_e(u)\geqslant0$. If $u$ is not Steiner symmetric in the direction $e$, then $\mcA_e(u)\geqslant c_e>0$, where $c_e$ is the constant in \eqref{equ:sym-seminormdecrease}.
\end{proposition}
\begin{proof}
  \textbf{Step 1: convergence.} We prove that $\semi{\mcS_tu-u}\to0$ as $t\to0^+$. We begin with the pointwise convergence at every $x\neq0$. By Lemma~\ref{lem:sym-levels}, $\mcS_tu(x)=\mathsf{w}_t(L_tx)\geqslant u(L_tx)$, and therefore $\liminf_{t\to0^+}\mcS_tu(x)\geqslant u(x)$. If the upper limit were larger than $u(x)$, we could choose $h$ strictly between $u(x)$ and this upper limit, and a sequence $t_j\to0^+$ with $x\in\mcS_{t_j}E_h$. By Lemma~\ref{lem:sym-line}\ref{item:sym-line-bounded}, this would imply $x\in\ol{E_h}$, and $u(x)\geqslant h$ by continuity, a contradiction.

  By Fatou's lemma and Lemma~\ref{lem:sym-seminorm},
  \begin{equation*}
    \semi{u}^p\leqslant\liminf_{t\to0^+}\semi{\mcS_tu}^p\leqslant\limsup_{t\to0^+}\semi{\mcS_tu}^p\leqslant\semi{u}^p.
  \end{equation*}
  Thus the functions $\left(\mcS_tu(x)-\mcS_tu(y)\right)k(x,y)^{\frac{1}{p}}$ converge a.e.\ in $\mbRN\times\mbRN$ and their norms in $L^p(\mbRN\times\mbRN)$ converge to the norm of the limit. By the Brezis--Lieb lemma \cite{bib:BL1983}, they converge strongly in $L^p(\mbRN\times\mbRN)$, that is, $\semi{\mcS_tu-u}\to0$.

  \textbf{Step 2: conclusion.} We now insert $\mcS_tu$ into Lemma~\ref{lem:sym-expansion} and compare the two bounds for $\mcE(\mathsf{w}_t)-\mcE(u)$. By Step 1, \eqref{equ:hardyinequality} and \eqref{equ:sym-sobolev}, the integrands of the three integrals in \eqref{equ:sym-Ae} for $f=\mcS_tu$ converge in $L^1$. Hence $\mcA_e(\mcS_tu)\to\mcA_e(u)$ as $t\to0^+$, and the three integrals on the right-hand side of \eqref{equ:sym-expansion} are bounded uniformly in $t$ for $f=\mcS_tu$. Applying Lemma~\ref{lem:sym-expansion} to $f=\mcS_tu$, we get
  \begin{equation*}
    \frac{\mcE(\mathsf{w}_t)-\mcE(u)}{t}=\frac{\mcE(\mcS_tu)-\mcE(u)}{t}+\mcA_e(\mcS_tu)+O(t)\quad\text{as }t\to0^+.
  \end{equation*}
  By Lemma~\ref{lem:sym-energydecrease}, the first term on the right-hand side is at most $0$, and it is at most $-c_e$ if $u$ is not Steiner symmetric in the direction $e$. By Proposition~\ref{prop:sym-remainder}, the lower limit of the left-hand side is nonnegative. Letting $t\to0^+$ finishes the proof of Proposition~\ref{prop:sym-sign}.
\end{proof}

\begin{corollary}\label{cor:sym-alldirections}
  The function $u$ is Steiner symmetric in every direction.
\end{corollary}
\begin{proof}
  Suppose that $u$ is not Steiner symmetric in the direction $e$. We choose an orthonormal basis $e_1,\dots,e_N$ with $e_1=e$. By Lemma~\ref{lem:sym-sumzero} and Proposition~\ref{prop:sym-sign},
  \begin{equation*}
    0=\sum_{j=1}^N\mcA_{e_j}(u)\geqslant\mcA_{e_1}(u)\geqslant c_e>0,
  \end{equation*}
  a contradiction. This finishes the proof of Corollary~\ref{cor:sym-alldirections}.
\end{proof}

\begin{proof}[Proof of Theorem~\ref{thm:symmetry}]
  We first find the center of symmetry. Then we show that $u$ is radially nonincreasing, and finally we use the equation once more to obtain the strict monotonicity.

  \textbf{Step 1: the common center.} By Corollary~\ref{cor:sym-alldirections}, for every unit vector $e$ there is $a(e)\in\mbR$ such that $u$ is invariant under the reflection with respect to $\{x\cdot e=a(e)\}$. This hyperplane is unique. Indeed, if $u$ were invariant under the reflections with respect to two different parallel hyperplanes, then it would be invariant under a nonzero translation, which is impossible since $u>0$ a.e.\ and $u\in L^{\pst}(\mbRN)$.

  Let $e_1,\dots,e_N$ be the standard basis of $\mbRN$ and let $x_0:=\sum_{j=1}^Na(e_j)e_j$. Composing the $N$ reflections, we get $u(x_0+z)=u(x_0-z)$ for a.e.\ $z\in\mbRN$. Let $e$ be a unit vector. The symmetry with respect to $x_0$ maps $\{x\cdot e=a(e)\}$ to $\{x\cdot e=2x_0\cdot e-a(e)\}$, and $u$ is invariant under the reflection with respect to the latter hyperplane as well. By uniqueness, $a(e)=x_0\cdot e$. Hence $u$ is invariant under the reflection with respect to every hyperplane through $x_0$.

  If $\mu>0$, then $u(x)\to\infty$ as $x\to0$ by \eqref{equ:prelim-regionbounds}, while $u$ is bounded near every other point. If $x_0\neq0$, the identity $u(x)=u(2x_0-x)$ would imply that $u$ is unbounded near $2x_0\neq0$. Therefore $x_0=0$.

  \textbf{Step 2: $u$ is radially nonincreasing.} By continuity, the above reflections leave $u$ invariant at every point of $\mbRN$ if $\mu=0$, and at every point of $\mbRNo$ if $\mu>0$. Two points with the same distance from $x_0$ are interchanged by the reflection with respect to a hyperplane through $x_0$. Hence $u(x)=v(|x-x_0|)$ for $x\neq x_0$ with a continuous function $v\colon(0,\infty)\to[0,\infty)$.

  Suppose that $v(r_1)<v(r_2)$ for some $0<r_1<r_2$, and let $v(r_1)<h<v(r_2)$. We fix a direction $e$ and consider the lines parallel to $e$ whose distance from $x_0$ is small. On such a line, the points whose distance from $x_0$ is close to $r_1$ do not belong to $E_h$, while the points whose distance from $x_0$ is close to $r_2$ belong to $E_h$. Hence $E_h(x')$ does not coincide up to a null set with an interval with midpoint $x_0\cdot e$. This holds for a set of $(x',h)$ of positive measure, which contradicts Corollary~\ref{cor:sym-alldirections}, since the common midpoint is $a(e)=x_0\cdot e$ by Step 1. Therefore $v$ is nonincreasing.

  \textbf{Step 3: $v$ is strictly decreasing.} Suppose that $v$ is not strictly decreasing. Then there is an open annulus $\Omega$ centered at $x_0$, with positive inner radius, on which $u$ equals a constant $u_0$, and $u_0>0$ because $u>0$ a.e. For $x\in\Omega$ let
  \begin{equation*}
    \mathcal{P}(x):=2\int_{\mbRN}J_p\left(u_0-u(y)\right)k(x,y)\diopy.
  \end{equation*}
  The integrand equals $0$ for $y\in\Omega$, so there is no singularity at $y=x$. Since $p-1<\pst$, the function $u^{p-1}$ is locally integrable, and $u$ is bounded near infinity. Hence the integral converges absolutely and $\mathcal{P}$ is continuous in $\Omega$. Let $\vp\in C_\mathrm{c}^\infty(\Omega)$. The integrand on the left-hand side of \eqref{equ:weakEL} is different from $0$ only if one of the points $x,y$ belongs to the support of $\vp$ and the other one lies outside $\Omega$. The distance of two such points is bounded from below by a positive constant. We may therefore split the integral, and by symmetry it equals $\int_\Omega\mathcal{P}\vp\diopx$. If $\mu>0$, then $x_0=0$ and $0\notin\Omega$. Since $\vp$ is arbitrary and both sides below are continuous in $\Omega$, \eqref{equ:weakEL} gives
  \begin{equation}\label{equ:sym-plateau}
    \mathcal{P}(x)=\mu\frac{u_0^{p-1}}{|x|^{ps}}+u_0^{\pst-1}\quad\text{for any }x\in\Omega,
  \end{equation}
  where the first term on the right-hand side is omitted if $\mu=0$.

  Let $e$ be a unit vector and choose $0<r_1<r_2$ such that $x:=x_0+r_2e$ and $\hat x:=x_0+r_1e$ belong to $\Omega$. We denote by $\hat y$ the reflection of $y$ with respect to the hyperplane
  \begin{equation*}
    \Pi:=\left\{y\in\mbRN\colon(y-x_0)\cdot e=\frac{r_1+r_2}{2}\right\},
  \end{equation*}
  and by $\Sigma$ the open half-space bounded by $\Pi$ which contains $x$. Since $k(\hat x,\hat y)=k(x,y)$ and $k(\hat x,y)=k(x,\hat y)$, writing both integrals over $\Sigma$ gives
  \begin{equation}\label{equ:sym-plateaudifference}
    \mathcal{P}(x)-\mathcal{P}(\hat x)=2\int_\Sigma\left[J_p\left(u_0-u(y)\right)-J_p\left(u_0-u(\hat y)\right)\right]\left[k(x,y)-k(x,\hat y)\right]\diopy.
  \end{equation}
  For a.e.\ $y\in\Sigma$ we have $|\hat y-x_0|<|y-x_0|$, and hence $u(y)\leqslant u(\hat y)<\infty$ by Step 2. Moreover, $|x-y|<|x-\hat y|$. Thus the first bracket in \eqref{equ:sym-plateaudifference} is nonnegative and the second one is positive. If the integral were $0$, then $u(y)=u(\hat y)$ for a.e.\ $y\in\Sigma$, since $J_p$ is strictly increasing. Then $u$ would be invariant under the reflection with respect to $\Pi$, which is parallel to and different from the hyperplane $\{(y-x_0)\cdot e=0\}$. This is impossible by Step 1. Consequently, $\mathcal{P}(x)>\mathcal{P}(\hat x)$.

  On the other hand, \eqref{equ:sym-plateau} gives $\mathcal{P}(x)=\mathcal{P}(\hat x)$ if $\mu=0$. If $\mu>0$, then $x_0=0$, $|x|=r_2$ and $|\hat x|=r_1$, and \eqref{equ:sym-plateau} gives
  \begin{equation*}
    \mathcal{P}(x)-\mathcal{P}(\hat x)=\mu u_0^{p-1}\left(\frac{1}{r_2^{ps}}-\frac{1}{r_1^{ps}}\right)<0.
  \end{equation*}
  In both cases this is a contradiction, and hence $v$ is strictly decreasing. A strictly decreasing nonnegative function on $(0,\infty)$ is positive, so $v>0$. This finishes the proof of Theorem~\ref{thm:symmetry}.
\end{proof}

\section{Classification of solutions of the homogeneous equation}\label{sec:comparison}\label{sec:classification}

We first prove a local comparison principle and use it to compare ordered solutions at a point where suitable smooth test functions touch them. A penalized maximization in logarithmic coordinates produces such a point in the proof of Theorem~\ref{thm:liouville}.

Throughout this section, $r$ denotes either root of $\Lambda(r)=\mu$ given in \eqref{equ:prelim-exponents}. In particular, $0<r(p-1)<N-ps$, so the tail estimate \eqref{equ:prelim-powertail} applies. We use the continuous representatives of solutions with $r$-power bounds from Lemma~\ref{lem:prelim-continuous}\ref{item:prelim-contsol}. For these representatives the power bounds hold at every point of $\mbRNo$.
\subsection{A local comparison principle}

Admissible functions, the classes $Y(\Omega)$ and $Y_+(\Omega)$, and local weak sub- and supersolutions are as in Definition \ref{def:prelim-local}.

\begin{lemma}\label{lem:scp-Hlocal}
  Let $g$ be a positive weak solution of \eqref{equ:H} with $r$-power bounds $(c,C)$, and let $\Omega\Subset U\Subset\mbRNo$ be open sets. Then $g$ is admissible for $\Omega$ with respect to $U$ and satisfies
  \begin{equation*}
    \langle(-\Delta_p)^sg,\vp\rangle
    =\mu\int_{\mbRN}\frac{g^{p-1}\vp}{|x|^{ps}}\diopx
    \qquad\text{for every }\vp\in Y(\Omega).
  \end{equation*}
  In particular, $g$ is both a local weak subsolution and a local weak supersolution of $(-\Delta_p)^sf=\mu|x|^{-ps}f^{p-1}$ in $\Omega$.
\end{lemma}
\begin{proof}
  Definition~\ref{def:Hsolution} gives $g\in L^p(U)$, $[g]_{W^{s,p}(U)}<\infty$, and $\mathcal T(g)<\infty$. The power upper bound gives
  \begin{equation*}
    0\leqslant \mu|x|^{-ps}g(x)^{p-1}
    \leqslant \mu C^{p-1}\dist(0,\ol\Omega)^{-ps-r(p-1)}
    \qquad\text{in }\Omega
  \end{equation*}
  when $\Omega$ is nonempty. The weak equation holds for all tests in $C_\mathrm{c}^\infty(\Omega)$. Lemma~\ref{lem:prelim-testclass} extends it to $Y(\Omega)$, which yields both local weak inequalities. This finishes the proof of Lemma~\ref{lem:scp-Hlocal}.
\end{proof}

The local comparison proof uses two tests with the same numerator. The following Picone inequality gives the sign of their pairing difference on the set where that numerator is positive.

\begin{lemma}\label{lem:scp-picone}
  For any $A,B,C,D\in(0,\infty)$,
  \begin{equation}\label{equ:scp-picone}
    J_p(A-B)\left(\frac{C^p}{A^{p-1}}-\frac{D^p}{B^{p-1}}\right)\leqslant|C-D|^p.
  \end{equation}
\end{lemma}
\begin{proof}
  For $t\in[0,1]$, let $A_t:=((1-t)A^p+tC^p)^{\frac{1}{p}}$ and $B_t:=((1-t)B^p+tD^p)^{\frac{1}{p}}$. These are the $\ell^p$ norms in $\mbR^2$ of the vectors $((1-t)^{\frac{1}{p}}A,t^{\frac{1}{p}}C)$ and $((1-t)^{\frac{1}{p}}B,t^{\frac{1}{p}}D)$. The reverse triangle inequality gives
  \begin{equation*}
    |A_t-B_t|^p\leqslant(1-t)|A-B|^p+t|C-D|^p.
  \end{equation*}
  The two sides agree at $t=0$, so the right derivative of the left-hand side is at most that of the right-hand side. Since $A,B>0$ and the derivative of $\xi\mapsto|\xi|^p$ is $pJ_p(\xi)$, this gives
  \begin{equation*}
    J_p(A-B)\left(\frac{C^p-A^p}{A^{p-1}}-\frac{D^p-B^p}{B^{p-1}}\right)
    \leqslant |C-D|^p-|A-B|^p.
  \end{equation*}
  Using $J_p(A-B)(A-B)=|A-B|^p$, we obtain \eqref{equ:scp-picone}. This finishes the proof of Lemma~\ref{lem:scp-picone}.
\end{proof}

\begin{lemma}\label{lem:localcomparison}
  Let $\Omega$ be a bounded open set with $\ol\Omega\subset\mbRNo$, and let $V\in L^\infty(\Omega)$. Let $a,b\colon\mbRN\to(0,\infty)$ be measurable and assume the following.
  \begin{enumerate}
    \item\label{item:scp-lcadmissible} There exist an open set $U$ with $\Omega\Subset U\Subset\mbRNo$ and constants $0<m\leqslant M<\infty$ such that $a$ and $b$ are admissible for $\Omega$ with respect to $U$ and $m\leqslant a,b\leqslant M$ a.e.\ in $U$.
    \item\label{item:scp-lcsubsuper} The function $a$ is a local weak subsolution and $b$ is a local weak supersolution of $(-\Delta_p)^sf=Vf^{p-1}$ in $\Omega$.
    \item\label{item:scp-lccompact} There exists a compact set $E\subset\Omega$ such that $a\leqslant b$ a.e.\ in $\mbRN\setminus E$.
  \end{enumerate}
  Then $a\leqslant b$ a.e. in $\mbRN$.
\end{lemma}
\begin{proof}
  \textbf{Step 1. The test functions.} Let $G:=\{x\in\mbRN\colon a(x)>b(x)\}$. By \ref{item:scp-lccompact}, $G$ is contained in $E$ up to a null set. Define
  \begin{equation*}
    \mathcal Q:=(a^p-b^p)_+,\qquad
    \vp_1:=\frac{\mathcal Q}{a^{p-1}},\qquad
    \vp_2:=\frac{\mathcal Q}{b^{p-1}}.
  \end{equation*}
  With $L:=\frac{M}{m}$, the pair $(a,b)$ takes values in $[m,M]^2\subset\Gamma_L$ a.e.\ in $U$. Lemma~\ref{lem:prelim-quotients} therefore gives, for $i=1,2$ and a.e.\ $x,y\in U$,
  \begin{equation*}
    |\vp_i(x)-\vp_i(y)|
    \leqslant pL^p\bigl(|a(x)-a(y)|+|b(x)-b(y)|\bigr).
  \end{equation*}
  Thus $[\vp_i]_{W^{s,p}(U)}<\infty$. Also, $0\leqslant\vp_i\leqslant M^p m^{1-p}$ a.e.\ in $U$, and $\vp_i=0$ a.e.\ outside $E$. Lemma~\ref{lem:prelim-pairing}\ref{item:prelim-pairmember} now gives $\vp_i\in Y_+(\Omega)$.

  \textbf{Step 2. Cancellation of the potential terms.} Test the inequality for $a$ with $\vp_1$ and that for $b$ with $\vp_2$. Since $a^{p-1}\vp_1=b^{p-1}\vp_2=\mathcal Q$, we obtain
  \begin{equation*}
    \langle(-\Delta_p)^sa,\vp_1\rangle
    \leqslant\int_\Omega V\mathcal Q\diopx
    \leqslant\langle(-\Delta_p)^sb,\vp_2\rangle.
  \end{equation*}
  Both pairings converge absolutely by Lemma~\ref{lem:prelim-pairing}\ref{item:prelim-pairbound}. Their difference gives
  \begin{equation}\label{equ:scp-picdiff}
    \int_{\mbRN}\int_{\mbRN} I(x,y)k(x,y)\diopx\diopy\leqslant0,
  \end{equation}
  where the symmetric function $I$ is given by
  \begin{equation*}
    \begin{aligned}
      I(x,y)={}&J_p(a(x)-a(y))(\vp_1(x)-\vp_1(y))\\
      &-J_p(b(x)-b(y))(\vp_2(x)-\vp_2(y)).
    \end{aligned}
  \end{equation*}

  \textbf{Step 3. The sign of the pairing difference.} When $x,y\in G$, the identities $\vp_1=a-b^pa^{1-p}$ and $\vp_2=a^pb^{1-p}-b$ hold at both points. Applying \eqref{equ:scp-picone} in both orders, we obtain
  \begin{align*}
    J_p(a(x)-a(y))(\vp_1(x)-\vp_1(y))
    &=|a(x)-a(y)|^p
      -J_p(a(x)-a(y))
       \left(\frac{b(x)^p}{a(x)^{p-1}}-\frac{b(y)^p}{a(y)^{p-1}}\right)\\
    &\geqslant |a(x)-a(y)|^p-|b(x)-b(y)|^p,\\
    J_p(b(x)-b(y))(\vp_2(x)-\vp_2(y))
    &=J_p(b(x)-b(y))
      \left(\frac{a(x)^p}{b(x)^{p-1}}-\frac{a(y)^p}{b(y)^{p-1}}\right)
      -|b(x)-b(y)|^p\\
    &\leqslant |a(x)-a(y)|^p-|b(x)-b(y)|^p.
  \end{align*}
  Hence $I(x,y)\geqslant0$ on $G\times G$. If both points are outside $G$, both tests equal $0$ there and $I(x,y)=0$.

  For $x\in G$ and $y\notin G$, both tests equal $0$ at $y$. The homogeneity of $J_p$ gives
  \begin{equation}\label{equ:scp-crossterm}
    I(x,y)=\mathcal Q(x)
    \left[J_p\left(1-\frac{a(y)}{a(x)}\right)
          -J_p\left(1-\frac{b(y)}{b(x)}\right)\right].
  \end{equation}
  The bracket is positive. Indeed, $a(y)\leqslant b(y)$ because $y\notin G$, and therefore
  \begin{equation*}
    \frac{a(y)}{a(x)}\leqslant\frac{b(y)}{a(x)}<\frac{b(y)}{b(x)},
  \end{equation*}
  since $b(y)>0$ and $a(x)>b(x)$. As $J_p$ is strictly increasing, the first term in the bracket is larger than the second. Thus $I>0$ on $G\times(\mbRN\setminus G)$ and on its transpose.

  If $|G|>0$, the boundedness of $E$ ensures that $G\times(\mbRN\setminus G)$ has positive measure. The integral in \eqref{equ:scp-picdiff} would then be strictly positive, since $k>0$ off the diagonal and $I\geqslant0$ a.e. Hence $|G|=0$. This finishes the proof of Lemma~\ref{lem:localcomparison}.
\end{proof}

\subsection{Pointwise inequalities at regular contact points}

We first estimate the singular part of the operator on a smooth test function. The cancellation in the angular integral is important when $1<p<2$.

\begin{lemma}\label{lem:contact-pv}
  Let $\phi\in C^2(B_R(x))$ with $|\nabla\phi(x)|>0$. For all sufficiently small $\rho>0$ the principal value exists and
  \begin{equation}\label{equ:contact-pv}
    \left|\operatorname{PV}\int_{B_\rho(x)}
      J_p(\phi(x)-\phi(y))k(x,y)\diopy\right|
    \leqslant C_0\rho^{p(1-s)}.
  \end{equation}
  The constant and the upper threshold for $\rho$ can be chosen uniformly for fixed $N,p,s,R$, a positive lower bound on $|\nabla\phi(x)|$ and an upper bound on $\|\phi\|_{C^2(B_R(x))}$.
\end{lemma}
\begin{proof}
  After a rotation, write $\nabla\phi(x)=ae_1$ with $a>0$. For $\omega\in\mbS$ and $0<t<\min\{1,R/2\}$, Taylor's formula gives
  \[
    \phi(x)-\phi(x+t\omega)=A+D,\qquad
    A=-at\omega_1,\qquad |D|\leqslant Kt^2,
  \]
  where $K\geqslant1$ depends only on the Hessian bound on $B_{R/2}(x)$. We claim that
  \begin{equation}\label{equ:contact-angular}
    \int_{\mbS}|J_p(A+D)-J_p(A)|\,d\omega\leqslant C_1t^p.
  \end{equation}
  For $p\geqslant2$ this follows from the mean value theorem, since $(|A|+|D|)^{p-2}|D|\leqslant C_2t^p$.

  Suppose $1<p<2$. On $E_t=\{\omega\in\mbS\colon |\omega_1|\leqslant 2Kt/a\}$, both $|A|$ and $|A+D|$ are at most $3Kt^2$. For $2Kt/a<1/2$, the surface measure of $E_t$ is at most $C_N Kt/a$ by spherical coordinates (and $E_t$ is empty if $N=1$). Its contribution to \eqref{equ:contact-angular} is thus bounded by $C_3t^{2p-1}\leqslant C_3t^p$. On the complement, $|A|>2|D|$, so
  \[
    |J_p(A+D)-J_p(A)|\leqslant C_p|A|^{p-2}|D|
    \leqslant C_4t^p|\omega_1|^{p-2}.
  \]
  Since $p-2>-1$, the last angular factor is integrable. This proves \eqref{equ:contact-angular}.

  The integral of $J_p(A)$ over $\mbS$ vanishes by oddness. Integrating first on concentric annuli and then letting the inner radius tend to zero gives an absolutely convergent integral of the remainder, bounded by
  \[
    C_1\int_0^\rho t^{p-1-ps}\,dt
    =\frac{C_1}{p(1-s)}\rho^{p(1-s)}.
  \]
  This proves \eqref{equ:contact-pv} with the stated uniformity.
\end{proof}

For a function $f$ we write $\mathcal L f(x)=2\operatorname{PV}\int_{\mbRN}J_p(f(x)-f(y))k(x,y)\diopy$ whenever this principal value exists. The next lemma derives the pointwise inequalities needed below directly from weak comparison.

\begin{lemma}\label{lem:contact-test}
  Let $u$ be a positive weak solution of \eqref{equ:H} with $r$-power bounds. Let $B=B_\rho(x_0)\Subset\mbRNo$ and let $\phi\in C^2(\ol B)$ be positive with $\phi(x_0)=u(x_0)$ and $\nabla\phi(x_0)\neq0$. Set $\psi=\phi$ in $B$ and $\psi=u$ outside $B$. Then
  \begin{align*}
    \phi\geqslant u\ \text{in }B &\quad\Longrightarrow\quad
    \mathcal L\psi(x_0)\leqslant\mu |x_0|^{-ps}u(x_0)^{p-1},\\
    \phi\leqslant u\ \text{in }B &\quad\Longrightarrow\quad
    \mathcal L\psi(x_0)\geqslant\mu |x_0|^{-ps}u(x_0)^{p-1}.
  \end{align*}
\end{lemma}
\begin{proof}
  Write $V(x)=\mu|x|^{-ps}$. Choose $b>0$ such that $B_{4b}(x_0)\Subset B$ and $|\nabla\phi|\geqslant\kappa>0$ there. Put $K=\ol{B_b(x_0)}$. For any fixed $\zeta\in C_\mathrm{c}^\infty(B_b(x_0))$, put $f_h=\psi+h\zeta$. We first show that
  \[
    (x,h)\longmapsto\mathcal L f_h(x)
    \quad\text{is continuous on }K\times[-h_0,h_0]
  \]
  for sufficiently small $h_0>0$. Indeed, the $f_h$ have uniformly bounded $C^2$ norms and $|\nabla f_h|\geqslant\kappa/2$ on $B_{3b}(x_0)$. By Lemma~\ref{lem:contact-pv}, truncating the integral at distance $\delta<b$ incurs an error bounded uniformly by $C_0'\delta^{p(1-s)}$ for all small $\delta$. For fixed $\delta$, the truncated integrand converges pointwise in $y$ along any converging sequence of parameters, except possibly on the limiting sphere $|x-y|=\delta$. It is dominated by
  \[
    C_\delta\frac{1+|u(y)|^{p-1}}{(1+|y|)^{N+ps}},
  \]
  which is integrable by the tail condition. Dominated convergence and uniform convergence of the truncations give the claim.

  Suppose $\phi\geqslant u$ in $B$ and $\mathcal L\psi(x_0)>V(x_0)\psi(x_0)^{p-1}$. By continuity at $h=0$ there is a ball $\Omega$ centered at $x_0$, with $\ol\Omega\subset B_b(x_0)$, on whose closure $\mathcal L\psi-V\psi^{p-1}$ has a positive minimum. Now choose $0\leqslant\zeta\in C_\mathrm{c}^\infty(\Omega)$ with $\zeta(x_0)=1$. By the joint continuity just proved, $f=\psi-\ve\zeta$ is positive for small $\ve>0$ and satisfies
  \[
    \mathcal L f\geqslant Vf^{p-1}\quad\text{in }\Omega.
  \]
  Both $u$ and $f$ are admissible for $\Omega$ with respect to $U=B_{2b}(x_0)$ and have positive lower and finite upper bounds on $U$. Indeed, $f$ is smooth to order two on $U$ and differs from $u$ only on $B$, where both are bounded. Any jump across $\partial B$ lies outside $\ol U$.

  For $0\leqslant\vp\in C_\mathrm{c}^\infty(\Omega)$, symmetrizing the integral truncated at $|x-y|>\delta$ and letting $\delta\downarrow0$ gives
  \[
    \langle(-\Delta_p)^sf,\vp\rangle
    =\int_\Omega\mathcal L f\,\vp\diopx
    \geqslant\int_\Omega Vf^{p-1}\vp\diopx.
  \]
  The pairing converges absolutely by admissibility, and the truncated operators converge uniformly on $\ol\Omega$. Lemma~\ref{lem:prelim-testclass} extends the inequality to $Y_+(\Omega)$. Since $u\leqslant f$ outside $\supp\zeta\Subset\Omega$, Lemmas~\ref{lem:scp-Hlocal} and~\ref{lem:localcomparison} yield $u\leqslant f$ a.e. This contradicts continuity near $x_0$ and $f(x_0)=u(x_0)-\ve$.

  If $\phi\leqslant u$ and the second inequality fails, the same continuity argument gives a local weak subsolution $f=\psi+\ve\zeta$ with $f\leqslant u$ outside $\supp\zeta$. Comparison gives $f\leqslant u$ a.e., contradicting $f(x_0)=u(x_0)+\ve$.
\end{proof}

\begin{lemma}[Strong comparison at a regular contact point]\label{lem:contact-strong}
  Let $u_1\leqslant u_2$ be positive weak solutions of \eqref{equ:H} with $r$-power bounds. Suppose $u_1(x_0)=u_2(x_0)=B_0$ at some $x_0\in\mbRNo$. Assume there are $C^2$ functions $\phi_1,\phi_2$ near $x_0$ such that
  \[
    u_1\leqslant\phi_1,\qquad u_2\geqslant\phi_2,\qquad
    \phi_i(x_0)=B_0,\quad \nabla\phi_i(x_0)\neq0\quad(i=1,2).
  \]
  Then $u_1=u_2$ throughout $\mbRNo$.
\end{lemma}
\begin{proof}
  For small $\rho>0$, replace $u_i$ in $B_\rho(x_0)$ by $\phi_i$ and denote the resulting function by $\psi_{i,\rho}$. Both tests are positive on the closed ball for small $\rho$. Lemma~\ref{lem:contact-test} gives
  \[
    \mathcal L\psi_{1,\rho}(x_0)\leqslant\mu|x_0|^{-ps}B_0^{p-1}
    \leqslant\mathcal L\psi_{2,\rho}(x_0).
  \]
  Subtracting and using Lemma~\ref{lem:contact-pv} for the two integrals over the ball yields
  \[
    0\leqslant 2\int_{\mbRN\setminus B_\rho(x_0)}
      \big[J_p(B_0-u_1(y))-J_p(B_0-u_2(y))\big]k(x_0,y)\diopy
    \leqslant C_0\rho^{p(1-s)}.
  \]
  The integrand is nonnegative by monotonicity. If the solutions differed anywhere, continuity would give a closed ball of positive radius disjoint from $\{0,x_0\}$ on which $u_1<u_2$. Strict monotonicity of $J_p$ would then give a fixed positive contribution from this ball for all small $\rho$, a contradiction.
\end{proof}

\subsection{\texorpdfstring{Proof of Theorem \ref{thm:liouville}}{Proof of Theorem 1.2}}

\begin{proof}[Proof of Theorem~\ref{thm:liouville}]
  On $\mathcal Z=\mbR\times\mbS$ set
  \[
    v(t,\theta)=\mathrm e^{rt}w(\mathrm e^t\theta).
  \]
  Then $c\leqslant v\leqslant C$. Suppose that $v$ is nonconstant.

  \textbf{Step 1. A penalized maximum.}
  For $0<\ve<r$ put $P(T)=\ve(\sqrt{1+T^2}-1)$ and define
  \[
    M=\sup_{\substack{t,T\in\mbR\\ \theta,\sigma\in\mbS}}
      \left\{\log\frac{v(t,\theta)}{v(t+T,\sigma)}-P(T)\right\}.
  \]
  Fix two points where the numerator exceeds the denominator. Since $P(T)\to0$ as $\ve\downarrow0$ for their fixed difference $T$, we may fix $\ve$ so that $M>0$. The penalty tends to infinity as $|T|\to\infty$, while $|P'(T)|\leqslant\ve<r$.

  Let $(t_j,T_j,\theta_j,\sigma_j)$ be a maximizing sequence. The logarithm is at most $\log(C/c)$, so $T_j$ is bounded. Passing to a subsequence, we have
  \[
    (T_j,\theta_j,\sigma_j)\longrightarrow(T_0,\theta_0,\sigma_0).
  \]
  By Lemma~\ref{lem:prelim-rescaledH}, along a further subsequence $S^r_{\mathrm e^{t_j}}w$ converges locally uniformly in $\mbRNo$ to a positive weak solution $w_\infty$ of \eqref{equ:H} with the same $r$-power bounds. Consequently
  \[
    v(t+t_j,\theta)\longrightarrow V(t,\theta)
    :=\mathrm e^{rt}w_\infty(\mathrm e^t\theta)
  \]
  locally uniformly on $\mathcal Z$. The defining inequality for $M$ holds for each translate. Passing to the limit both at fixed points and along the maximizing sequence gives
  \begin{equation}\label{equ:contact-max}
    \log\frac{V(t,\theta)}{V(t+T,\sigma)}\leqslant M+P(T),
    \qquad
    \log\frac{V(0,\theta_0)}{V(T_0,\sigma_0)}=M+P(T_0).
  \end{equation}

  \textbf{Step 2. Ordered solutions and test functions.}
  Choose $Q\in O(N)$ with $Q\theta_0=\sigma_0$ and set
  \[
    \lambda=\exp(M+P(T_0))>1,\qquad
    u_1(x)=w_\infty(x),\qquad
    u_2(x)=\lambda\mathrm e^{rT_0}w_\infty(\mathrm e^{T_0}Qx).
  \]
  Orthogonal changes of variables preserve the kernel, the potential and Lebesgue measure in the weak equation. Thus Lemma~\ref{lem:prelim-scaling}\ref{item:prelim-scalingmult} shows that both functions solve \eqref{equ:H} with common $r$-power bounds $(c,\lambda C)$. Taking $T=T_0$ and $\sigma=Q\theta$ in \eqref{equ:contact-max} gives $u_1\leqslant u_2$ in $\mbRNo$, with equality at $x_0=\theta_0$. Write $B_0=V(0,\theta_0)$.

  To obtain an upper test for $u_1$, fix the denominator in \eqref{equ:contact-max} at $V(T_0,\sigma_0)$ by taking $T=T_0-t$. For a lower test for $u_2$, fix the numerator at $V(0,\theta_0)$ and take the denominator to be $V(T_0+t,Q\theta)$. Using the equality in \eqref{equ:contact-max} and writing $x=\mathrm e^t\theta$ gives
  \begin{align*}
    u_1(x)&\leqslant\phi_1(x):=B_0|x|^{-r}
      \exp\big(P(T_0-\ln|x|)-P(T_0)\big),\\
    u_2(x)&\geqslant\phi_2(x):=B_0|x|^{-r}
      \exp\big(P(T_0)-P(T_0+\ln|x|)\big).
  \end{align*}
  Both functions are smooth near $x_0$ and take the value $B_0$ there. Since $|x_0|=1$,
  \[
    \nabla\phi_1(x_0)=\nabla\phi_2(x_0)
    =-B_0\big(r+P'(T_0)\big)x_0\neq0
  \]
  by the choice of $\ve$. Lemma~\ref{lem:contact-strong} now gives $u_1=u_2$.

  \textbf{Step 3. Iteration.}
  In logarithmic variables the identity reads $V(t,\theta)=\lambda V(t+T_0,Q\theta)$. Hence for every $n\in\mbN$,
  \[
    C\geqslant V(t,\theta)=\lambda^n V(t+nT_0,Q^n\theta)\geqslant\lambda^n c.
  \]
  This contradicts $\lambda>1$, including when $T_0=0$. Thus $v$ is constant, say $v\equiv A\in[c,C]$. Returning to the original variables gives $w(x)=A|x|^{-r}$ for every $x\in\mbRNo$ for the continuous representative, and hence a.e.\ in $\mbRN$.
\end{proof}

\section{Exact asymptotics}\label{sec:exact}

We prove Theorem~\ref{thm:exact} by comparing the normalized solution at each end with its values on an annulus of fixed ratio of radii. Two-power barriers give this comparison. Compactness and Theorem~\ref{thm:liouville} then show that the ratio of the supremum to the infimum on such annuli tends to one.

Throughout this section, $u$ is a positive weak solution of \eqref{equ:EL}. The potential
\begin{equation*}
  V_u(x)=\frac{\mu}{|x|^{ps}}+u(x)^{\pst-p}
\end{equation*}
is admissible because $(\pst-p)\frac{N}{ps}=\pst$ and $u\in L^{\pst}(\mbRN)$. By \eqref{equ:weakEL}, $u$ is both a weak subsolution and a weak supersolution of $(-\Delta_p)^sf=V_uf^{p-1}$ in every open set. Since the critical term is nonnegative, $u$ is also a weak supersolution of $(-\Delta_p)^sf=\mu|x|^{-ps}f^{p-1}$ in every open set. We use the notion of weak sub- and supersolution from \cite[Section~2]{bib:TwoSided}.

Let $C_u$ be the constant in \eqref{equ:prelim-regionbounds}. Since $\mu_1<\mu_2$, those bounds give
\begin{equation*}
  u(x)\leqslant C_u\min\{|x|^{-\mu_1},|x|^{-\mu_2}\}
  \quad\text{for a.e. }x\in\mbRN.
\end{equation*}
We use the coarse bound \eqref{equ:prelim-coarse} with its constants $\delta_\ast=\delta_1(\pst-p)$, $\rho_1$, $R_1$, and $C_{\rm c}$. The perturbation exponents and the corresponding powers are
\begin{gather*}
  \nu_0=\frac{1}{2}\min\{\mu_1,ps,\delta_\ast\},
  \qquad \vartheta_0=\mu_1-\nu_0,\\
  \nu_\infty=\frac{1}{2p}\min\{N-\mu_2(p-1),\delta_\ast\},
  \qquad \vartheta_\infty=\mu_2+\nu_\infty.
\end{gather*}
These are the choices in \cite[(6.2) and (6.4)]{bib:TwoSided}.

The exponents for the gluing errors and their differences from the barrier exponents are
\begin{equation*}
  \kappa_{\mathrm g}:=ps+\mu_1\min\{1,p-1\},
  \qquad d_\infty:=N-\mu_2(p-1),
  \qquad
  \gamma_0:=\kappa_{\mathrm g}-\nu_0,
  \qquad \gamma_\infty:=d_\infty-\nu_\infty.
\end{equation*}
By \eqref{equ:prelim-exponents}, $d_\infty>ps>0$. The definitions now give
\begin{equation}\label{equ:asy-exponents}
  \begin{aligned}
    0<\nu_0\leqslant\frac{\delta_\ast}{2}<\delta_\ast,
    &\qquad \gamma_0\geqslant\frac{ps}{2}>0,\\
    0<\nu_\infty\leqslant\frac{\delta_\ast}{2p}<\delta_\ast,
    &\qquad \gamma_\infty\geqslant d_\infty-\frac{d_\infty}{2p}>0.
  \end{aligned}
\end{equation}
We use the cutoffs $\chi_\varrho$ and the truncated operators $(-\Delta_p)^s_\ve$ from Section~\ref{sec:prelim}.

\subsection{Two-power barriers and the gluing error}

A pair $(i,\vartheta)$ is admissible if $i=1$ and $0<\vartheta<\mu_1$, or if $i=2$, $\vartheta>\mu_2$, $\vartheta+\mu_2(p-2)<N$, and $\vartheta(p-1)<N$. For such a pair, the integral defining $\wtilde\Lambda_i(\vartheta)$ converges absolutely and $\wtilde\Lambda_i(\vartheta)<\mu$. See \cite[(5.1), (5.2), and Lemma~5.1]{bib:TwoSided}.

Both $(1,\vartheta_0)$ and $(2,\vartheta_\infty)$ are admissible. Indeed, $0<\nu_0\leqslant\frac{\mu_1}{2}$ gives $0<\vartheta_0<\mu_1$. Also,
\begin{align*}
  \vartheta_\infty+\mu_2(p-2)
  &=\mu_2(p-1)+\nu_\infty<N,\\
  \vartheta_\infty(p-1)
  &=\mu_2(p-1)+(p-1)\nu_\infty<N,
\end{align*}
because $\nu_\infty\leqslant\frac{d_\infty}{2p}$ and $d_\infty>0$.

Fix an admissible pair $(i,\vartheta)$. At unit radius we use the profiles
\begin{equation*}
  f_\tau(t):=t^{-\mu_i}-\tau t^{-\vartheta}\quad(t>0),
  \qquad G_\tau(y):=f_\tau(|y|)\quad(y\neq0).
\end{equation*}
Set $\tau_\flat:=\min\{\frac{1}{2},\frac{\mu_i}{2\vartheta}\}$. If $|\tau|\leqslant\tau_\flat$, then $f_\tau(1)=1-\tau>0$ and $f_\tau'(1)=-\mu_i+\tau\vartheta\leqslant-\frac{\mu_i}{2}$. The radial integrability condition of \cite[Lemma~2.3]{bib:TwoSided} holds. Indeed, $|f_\tau(t)|^{p-1}$ is bounded by $C(t^{-\mu_i(p-1)}+t^{-\vartheta(p-1)})$ for $0<t\leqslant 1$, and $\max\{\mu_i,\vartheta\}(p-1)<N$ by admissibility and \eqref{equ:prelim-exponents}. The function $f_\tau$ is bounded for $t\geqslant1$.

To write the radial formula, set
\begin{equation*}
  a(\sigma):=1-\sigma^{-\mu_i},\quad b(\sigma):=1-\sigma^{-\vartheta},
  \quad \hat a(\sigma):=\sigma^{\mu_i}-1,\quad
  \hat b(\sigma):=\sigma^{\vartheta}-1,\qquad \sigma>1.
\end{equation*}
The differences of $f_\tau$ between $1$ and the paired radii $\sigma$ and $\frac{1}{\sigma}$ are $a-\tau b$ and $-(\hat a-\tau\hat b)$, respectively. By the radial formula in \cite[Lemma~2.3]{bib:TwoSided} and the oddness of $J_p$, the normalized Hardy residual at any $e\in\mbS$ is
\begin{equation}\label{equ:asy-Q}
  Q(\tau):=(-\Delta_p)^sG_\tau(e)-\mu f_\tau(1)^{p-1}
  =2\int_1^\infty K(\sigma)\Pi_\tau(\sigma)\diopsigma-\mu(1-\tau)^{p-1},
\end{equation}
where
\begin{equation*}
  \Pi_\tau:=\sigma^{N-1}J_p(a-\tau b)
  -\sigma^{ps-1}J_p(\hat a-\tau\hat b).
\end{equation*}
The integral converges absolutely for $|\tau|\leqslant\tau_\flat$. In particular, $Q$ is independent of $e$, and \eqref{equ:prelim-purepower} gives $Q(0)=\Lambda(\mu_i)-\mu=0$.

To evaluate the residual at radius $t>0$, set $H(y):=t^{-\mu_i}f_\tau(\frac{|y|}{t})=S^{\mu_i}_{t^{-1}}G_\tau(y)$. By Lemma~\ref{lem:prelim-dilation}, the operator of $H$ exists at $te$. Using $H(te)=t^{-\mu_i}f_\tau(1)$ gives
\begin{equation}\label{equ:asy-scalingidentity}
  (-\Delta_p)^sH(te)-\frac{\mu}{t^{ps}}H(te)^{p-1}
  =t^{-ps-\mu_i(p-1)}Q(\tau).
\end{equation}

\begin{lemma}\label{lem:asy-twosided}
  Let $(i,\vartheta)$ be admissible. Then there exist $\tau_\sharp\in(0,\tau_\flat]$ and $c_\sharp\in(0,\infty)$, depending only on $N$, $s$, $p$, $\mu$, $i$, and $\vartheta$, such that
  \begin{equation}\label{equ:asy-Qtwosided}
    Q(\tau)\geqslant c_\sharp\tau\quad\text{for } \tau\in(0,\tau_\sharp],
    \qquad
    Q(\tau)\leqslant c_\sharp\tau=-c_\sharp|\tau|\quad\text{for } \tau\in[-\tau_\sharp,0).
  \end{equation}
\end{lemma}

\begin{proof}
  We treat the positive and negative perturbations in two steps.

  \textbf{Step 1. Positive perturbations.} Let $\tau_1$ and $c_1$ be the constants for $(i,\vartheta)$ in \cite[Lemma~5.2]{bib:TwoSided}. For $0<\tau\leqslant\min\{\tau_1,\tau_\flat\}$, choose $x\neq0$ with $|x|^{\mu_i-\vartheta}=\tau$. This is possible because $\mu_i\neq\vartheta$. With $t=|x|$ and $e=\frac{x}{|x|}$, the function $H$ in \eqref{equ:asy-scalingidentity} equals $g_{i,\vartheta}=|\cdot|^{-\mu_i}-|\cdot|^{-\vartheta}$, since $\tau t^{\vartheta-\mu_i}=1$. Hence the cited estimate gives
  \begin{align*}
    t^{-ps-\mu_i(p-1)}Q(\tau)
    &=(-\Delta_p)^sg_{i,\vartheta}(x)
      -\frac{\mu}{|x|^{ps}}g_{i,\vartheta}(x)^{p-1}\\
    &\geqslant c_1t^{-ps-\mu_i(p-1)}\tau .
  \end{align*}
  Thus $Q(\tau)\geqslant c_1\tau$ in this range.

  \textbf{Step 2. Negative perturbations.} We prove
  \begin{equation}\label{equ:asy-leftderivative}
    \lim_{\tau\to0^-}\frac{Q(\tau)}{\tau}
    =(p-1)(\mu-\wtilde\Lambda_i(\vartheta)).
  \end{equation}
  For $-\tau_\flat\leqslant\tau<0$ and $\lambda\in[0,1]$, set
  \begin{equation*}
    X_\lambda:=a-\lambda\tau b,\qquad Y_\lambda:=\hat a-\lambda\tau\hat b.
  \end{equation*}
  We have $0<a\leqslant X_\lambda\leqslant a+b$ and $0<\hat a\leqslant Y_\lambda\leqslant\hat a+\hat b$. Integrating $J_p'$ along these positive arguments gives
  \begin{equation}\label{equ:asy-differencequotient}
    \frac{\Pi_\tau-\Pi_0}{\tau}
    =-(p-1)\int_0^1
      \left(\sigma^{N-1}X_\lambda^{p-2}b
      -\sigma^{ps-1}Y_\lambda^{p-2}\hat b\right)\diop\lambda.
  \end{equation}
  For each $\sigma>1$, $X_\lambda\to a$ and $Y_\lambda\to\hat a$ uniformly in $\lambda$. We establish an integrable bound after multiplication by $K$.

  \textbf{Part 1. The range $1<\sigma\leqslant2$.} The mean value theorem bounds $a,\hat a$ above and below by positive multiples of $\sigma-1$. It also gives $b,\hat b\leqslant C(\sigma-1)$ and $|\sigma^{N-1}-\sigma^{ps-1}|\leqslant C(\sigma-1)$. The identities
  \begin{equation*}
    \hat a-a=\sigma^{-\mu_i}\hat a^2,\qquad
    \hat b-b=\sigma^{-\vartheta}\hat b^2
  \end{equation*}
  give $|X_\lambda-Y_\lambda|+|b-\hat b|\leqslant C(\sigma-1)^2$. Since $X_\lambda$ and $Y_\lambda$ lie between positive multiples of $\sigma-1$, the mean value theorem applied to the power $p-2$ yields
  \begin{equation*}
    |X_\lambda^{p-2}-Y_\lambda^{p-2}|
    \leqslant C(\sigma-1)^{p-3}|X_\lambda-Y_\lambda|
    \leqslant C(\sigma-1)^{p-1}.
  \end{equation*}
  In particular,
  \begin{align*}
    &\left|\sigma^{N-1}X_\lambda^{p-2}b
      -\sigma^{ps-1}Y_\lambda^{p-2}\hat b\right|\\
    &\quad\leqslant |\sigma^{N-1}-\sigma^{ps-1}|X_\lambda^{p-2}b
      +\sigma^{ps-1}\bigl(
        |X_\lambda^{p-2}-Y_\lambda^{p-2}|b
        +Y_\lambda^{p-2}|b-\hat b|
      \bigr)
    \leqslant C(\sigma-1)^p .
  \end{align*}
  By the bound for $K$ near $\sigma=1$ in \cite[(2.5)]{bib:TwoSided}, multiplying by $K(\sigma)$ gives the majorant $C(\sigma-1)^{p-1-ps}$ on $(1,2]$. It is integrable since $p-ps>0$. Note that the two terms in \eqref{equ:asy-differencequotient} are not bounded separately here. Each of them is only of order $(\sigma-1)^{p-1}$, which is not enough when $ps\geqslant p-1$. The extra factor $\sigma-1$ comes from the cancellation: $X_\lambda$ and $Y_\lambda$ are comparable to $\sigma-1$, while $|X_\lambda-Y_\lambda|+|b-\hat b|\leqslant C(\sigma-1)^2$.

  \textbf{Part 2. The range $\sigma>2$.} In this range $1-2^{-\mu_i}\leqslant X_\lambda\leqslant2$ and $0<b<1$. The bounds for $K$ in \cite[(2.5)]{bib:TwoSided} apply to both terms in \eqref{equ:asy-differencequotient}. They also give $K(\sigma)\sigma^{N-1}X_\lambda^{p-2}b\leqslant C\sigma^{-1-ps}$. For the second term we use
  \begin{equation*}
    (1-2^{-\mu_i})\sigma^{\mu_i}\leqslant\hat a\leqslant\sigma^{\mu_i},
    \qquad \hat b\leqslant\sigma^\vartheta.
  \end{equation*}
  If $i=1$, then $\hat b\leqslant\hat a$ and $\hat a\leqslant Y_\lambda\leqslant2\hat a$. This gives
  \begin{equation*}
    K(\sigma)\sigma^{ps-1}Y_\lambda^{p-2}\hat b
    \leqslant C\sigma^{-N-1+\mu_1(p-2)+\vartheta},
  \end{equation*}
  which is integrable since $\mu_1(p-2)+\vartheta<\mu_1(p-1)<N$.

  If $i=2$ and $p\leqslant2$, we use $Y_\lambda^{p-2}\leqslant\hat a^{p-2}$. If $i=2$ and $p>2$, we use $Y_\lambda^{p-2}\leqslant C(\hat a^{p-2}+\hat b^{p-2})$. These bounds give
  \begin{equation*}
    K(\sigma)\sigma^{ps-1}Y_\lambda^{p-2}\hat b
    \leqslant
    \begin{cases}
      C\sigma^{-N-1+\mu_2(p-2)+\vartheta}, & p\leqslant2,\\
      C\bigl(\sigma^{-N-1+\mu_2(p-2)+\vartheta}
        +\sigma^{-N-1+\vartheta(p-1)}\bigr), & p>2.
    \end{cases}
  \end{equation*}
  Both exponents are less than $-1$ by admissibility. Thus the bounds on $(2,\infty)$ are integrable and independent of $\tau$ and $\lambda$.

  The dominated convergence theorem in \eqref{equ:asy-differencequotient} gives
  \begin{align*}
    \lim_{\tau\to0^-}2\int_1^\infty K(\sigma)
      \frac{\Pi_\tau-\Pi_0}{\tau}\diopsigma
    &=-2(p-1)\int_1^\infty K(\sigma)
      \left(\sigma^{N-1}a^{p-2}b-\sigma^{ps-1}\hat a^{p-2}\hat b\right)
      \diopsigma\\
    &=-(p-1)\wtilde\Lambda_i(\vartheta).
  \end{align*}
  For the last identity, substitute $\hat a=\sigma^{\mu_i}a$ and the definitions of $b$ and $\hat b$ into the integrand to obtain the formula in \cite[(5.2)]{bib:TwoSided}. The remaining term in $\frac{Q(\tau)}{\tau}$ is $\mu\frac{1-(1-\tau)^{p-1}}{\tau}$, which tends to $\mu(p-1)$. This proves \eqref{equ:asy-leftderivative}.

  Set $c_\flat:=\frac{p-1}{2}(\mu-\wtilde\Lambda_i(\vartheta))>0$. By \eqref{equ:asy-leftderivative}, we can choose $\tau_-\in(0,\tau_\flat]$ such that $\frac{Q(\tau)}{\tau}\geqslant c_\flat$ for $-\tau_-\leqslant\tau<0$. Since $\tau<0$, this gives $Q(\tau)\leqslant c_\flat\tau$. Taking $\tau_\sharp=\min\{\tau_1,\tau_\flat,\tau_-\}$ and $c_\sharp=\min\{c_1,c_\flat\}$ finishes the proof of Lemma~\ref{lem:asy-twosided}.
\end{proof}

Let $\tau_\sharp^{(0)},c_\sharp^{(0)}$ and $\tau_\sharp^{(\infty)},c_\sharp^{(\infty)}$ be the constants in Lemma~\ref{lem:asy-twosided} for $(1,\vartheta_0)$ and $(2,\vartheta_\infty)$, respectively. Set
\begin{equation*}
  \tau_2:=\min\{\tau_\sharp^{(0)},\tau_\sharp^{(\infty)}\}
  \in\left(0,\frac{1}{2}\right],
  \qquad c_2:=\min\{c_\sharp^{(0)},c_\sharp^{(\infty)}\}.
\end{equation*}
These constants depend only on $N$, $s$, $p$, and $\mu$. For $\hat\varepsilon,\rho,R>0$ and $x\neq0$, define
\begin{equation*}
  g^{\mp}_\rho(x):=|x|^{-\mu_1}
    \left[1\mp\hat\varepsilon\left(\frac{|x|}{\rho}\right)^{\nu_0}\right],
  \qquad
  \wtilde g^{\mp}_R(x):=|x|^{-\mu_2}
    \left[1\mp\hat\varepsilon\left(\frac{R}{|x|}\right)^{\nu_\infty}\right].
\end{equation*}
We suppress the dependence on $\hat\varepsilon$ in the notation. The minus and plus signs give the two residual signs needed for the upper and lower comparisons, respectively.

\begin{lemma}\label{lem:asy-barriers}
  Let $\hat\varepsilon,\rho,R\in(0,\infty)$.
  \begin{enumerate}
    \item\label{item:asy-barriersorigin} Let $x\neq0$ satisfy $\tau:=\hat\varepsilon(\frac{|x|}{\rho})^{\nu_0}\leqslant\tau_2$. Then $g^{\mp}_\rho(x)=(1\mp\tau)|x|^{-\mu_1}\in[\frac{1}{2}|x|^{-\mu_1},\frac{3}{2}|x|^{-\mu_1}]$, $\nabla g^{\mp}_\rho(x)\neq0$, the limits defining $(-\Delta_p)^sg^{\mp}_\rho(x)$ exist, and
      \begin{equation}\label{equ:asy-residualorigin}
        \begin{aligned}
          (-\Delta_p)^sg^-_\rho(x)-\frac{\mu}{|x|^{ps}}g^-_\rho(x)^{p-1}&\geqslant c_2\,\tau\,|x|^{-ps-\mu_1(p-1)},\\
          (-\Delta_p)^sg^+_\rho(x)-\frac{\mu}{|x|^{ps}}g^+_\rho(x)^{p-1}&\leqslant -c_2\,\tau\,|x|^{-ps-\mu_1(p-1)}.
        \end{aligned}
      \end{equation}
    \item\label{item:asy-barriersinfinity} Let $x\neq0$ satisfy $\tau:=\hat\varepsilon(\frac{R}{|x|})^{\nu_\infty}\leqslant\tau_2$. Then $\wtilde g^{\mp}_R(x)=(1\mp\tau)|x|^{-\mu_2}\in[\frac{1}{2}|x|^{-\mu_2},\frac{3}{2}|x|^{-\mu_2}]$, $\nabla\wtilde g^{\mp}_R(x)\neq0$, the limits defining $(-\Delta_p)^s\wtilde g^{\mp}_R(x)$ exist, and
      \begin{equation}\label{equ:asy-residualinfinity}
        \begin{aligned}
          (-\Delta_p)^s\wtilde g^-_R(x)-\frac{\mu}{|x|^{ps}}\wtilde g^-_R(x)^{p-1}&\geqslant c_2\,\tau\,|x|^{-ps-\mu_2(p-1)},\\
          (-\Delta_p)^s\wtilde g^+_R(x)-\frac{\mu}{|x|^{ps}}\wtilde g^+_R(x)^{p-1}&\leqslant -c_2\,\tau\,|x|^{-ps-\mu_2(p-1)}.
        \end{aligned}
      \end{equation}
  \end{enumerate}
\end{lemma}

\begin{proof}
  Let $t:=|x|$. At the origin, $\vartheta_0=\mu_1-\nu_0$ gives
  \begin{equation*}
    g^{\mp}_\rho(y)=t^{-\mu_1}
    \left[\left(\frac{|y|}{t}\right)^{-\mu_1}
    \mp\hat\varepsilon\left(\frac{t}{\rho}\right)^{\nu_0}
       \left(\frac{|y|}{t}\right)^{-\vartheta_0}\right].
  \end{equation*}
  At infinity, $\vartheta_\infty=\mu_2+\nu_\infty$ gives
  \begin{equation*}
    \wtilde g^{\mp}_R(y)=t^{-\mu_2}
    \left[\left(\frac{|y|}{t}\right)^{-\mu_2}
    \mp\hat\varepsilon\left(\frac{R}{t}\right)^{\nu_\infty}
       \left(\frac{|y|}{t}\right)^{-\vartheta_\infty}\right].
  \end{equation*}
  In each case these are the rescaled profiles $t^{-\mu_i}f_{\pm\tau}(\frac{|y|}{t})$, with the pair and $\tau$ of the corresponding assertion.

  Evaluating at $y=x$ gives the stated bounds since $\tau\leqslant\frac{1}{2}$. The radial derivative at $t$ is $t^{-\mu_i-1}f'_{\pm\tau}(1)$, and $f'_{\pm\tau}(1)\leqslant-\frac{\mu_i}{2}$. By \eqref{equ:asy-scalingidentity}, the operators exist and their Hardy residuals equal $t^{-ps-\mu_i(p-1)}Q(\pm\tau)$. Applying \eqref{equ:asy-Qtwosided} for each pair finishes the proof of Lemma~\ref{lem:asy-barriers}.
\end{proof}

We now glue the two-power profiles to $u$. At the origin, for $\hat\varepsilon\in(0,2^{-\nu_0}\tau_2]$, $\rho>0$, and $A>0$, we set
\begin{equation}\label{equ:asy-gluedorigin}
  \ol u_{A,\rho}:=A\chi_\rho g^-_\rho+(1-\chi_\rho)u,
  \qquad
  \underline u_{A,\rho}:=A\chi_\rho g^+_\rho+(1-\chi_\rho)u.
\end{equation}
At infinity, for $\hat\varepsilon\in(0,2^{-\nu_\infty}\tau_2]$, $R\geqslant1$, and $A>0$, we set
\begin{equation}\label{equ:asy-gluedinfinity}
  \ol v_{A,R}:=\chi_Ru+A(1-\chi_R)\wtilde g^-_R,
  \qquad
  \underline v_{A,R}:=\chi_Ru+A(1-\chi_R)\wtilde g^+_R.
\end{equation}
The bounds on $\hat\varepsilon$ allow us to apply Lemma~\ref{lem:asy-barriers} for $0<|x|\leqslant2\rho$ and $|x|\geqslant\frac{R}{2}$, respectively. In particular, the profiles are positive wherever the corresponding cutoff gives them positive weight. The following estimates quantify the effect of gluing on the operator. The construction is based on \cite[Propositions~6.2 and~6.3]{bib:TwoSided}.

\begin{lemma}\label{lem:asy-glueorigin}
  There exists $C_{\rm g}\in(0,\infty)$, depending only on $N$, $s$, $p$, and $\mu$, such that the following holds. Let $\hat\varepsilon\in(0,2^{-\nu_0}\tau_2]$, $\rho\in(0,\infty)$, and $A\in(0,\infty)$, and let $\ol u_{A,\rho}$ and $\underline u_{A,\rho}$ be as in \eqref{equ:asy-gluedorigin}.
  \begin{enumerate}
    \item\label{item:asy-glueoriginspace} $\ol u_{A,\rho},\underline u_{A,\rho}\in\mcD$, both are positive a.e. in $\mbRN$, they equal $Ag^-_\rho$ and $Ag^+_\rho$, respectively, in $B_\rho\setminus\{0\}$, where they are smooth with nonzero gradient, and they equal $u$ outside $B_{2\rho}$.
    \item\label{item:asy-glueoriginerror} For every $x$ with $0<|x|\leqslant\frac{\rho}{4}$, the limits defining $(-\Delta_p)^s\ol u_{A,\rho}(x)$ and $(-\Delta_p)^s\underline u_{A,\rho}(x)$ exist, and
      \begin{gather*}
        (-\Delta_p)^s\ol u_{A,\rho}(x)=A^{p-1}(-\Delta_p)^sg^-_\rho(x)+E^-(x),\\
        (-\Delta_p)^s\underline u_{A,\rho}(x)=A^{p-1}(-\Delta_p)^sg^+_\rho(x)+E^+(x),
      \end{gather*}
      where
      \begin{equation}\label{equ:asy-errororigin}
        |E^{\mp}(x)|\leqslant C_{\rm g}\left(1+\frac{C_u}{A}\right)^{\max\{1,p-1\}}A^{p-1}|x|^{-ps-\mu_1(p-1)}\left(\frac{|x|}{\rho}\right)^{\kappa_{\mathrm g}}.
      \end{equation}
  \end{enumerate}
\end{lemma}

\begin{proof}
  We prove the assertions for $\ol u:=\ol u_{A,\rho}$ and $g:=g^-_\rho$. The same estimates apply to $\underline u_{A,\rho}$ with $g^+_\rho$, since they use the magnitude of the profile and the bounds of Lemma~\ref{lem:asy-barriers}.

  \textbf{Step 1. Energy and positivity.} On $0<|x|<2\rho$, the estimate $|x|^{-\vartheta_0}\leqslant(2\rho)^{\nu_0}|x|^{-\mu_1}$ gives $|g(x)|+|x||\nabla g(x)|\leqslant C|x|^{-\mu_1}$. On this set $|x||\nabla\chi_\rho(x)|\leqslant2\norm{\nabla\chi}_{L^\infty}$. Since $\chi_\rho g$ equals $0$ outside $B_{2\rho}$, the criterion in \cite[Lemma~2.1(i)]{bib:TwoSided} gives $\chi_\rho g\in\mcD$ with $a_0=\mu_1<r_H$ and any $a_\infty>r_H$. Moreover, $(1-\chi_\rho)u\in\mcD$ by \cite[Lemma~2.1(ii)]{bib:TwoSided}. Hence $\ol u\in\mcD$. The cutoff and Lemma~\ref{lem:asy-barriers}\ref{item:asy-barriersorigin} give positivity, the identities inside $B_\rho$ and outside $B_{2\rho}$, and the nonzero gradient in $B_\rho\setminus\{0\}$.

  \textbf{Step 2. The gluing error.} Fix $0<|x|\leqslant\frac{\rho}{4}$. The functions $\ol u$ and $Ag$ agree in $B_\rho\setminus\{0\}$. For $|y|\geqslant\rho$, we have $|x-y|\geqslant\frac{3}{4}|y|$. Hence, for $0<\ve<\frac{\rho}{2}$, the difference of the two truncated operators is
  \begin{equation*}
    E^-(x)=2\int_{\{|y|\geqslant\rho\}}
      \frac{J_p(Ag(x)-\ol u(y))-J_p(Ag(x)-Ag(y))}{|x-y|^{N+ps}}\diopy .
  \end{equation*}
  We prove absolute convergence and the required bound before passing to the principal value.

  Put $t_0:=Ag(x)$, $t_1:=\ol u(y)$, $t_2:=Ag(y)$, and $\mathsf h(y):=u(y)+A|g(y)|$. Then $0<t_0\leqslant\frac{3}{2}A|x|^{-\mu_1}$, $|t_1-t_2|\leqslant\mathsf h(y)$, and $|t_1|+|t_2|\leqslant2\mathsf h(y)$. The global bound $u(y)\leqslant C_u|y|^{-\mu_1}$ and the definition of $g$ imply
  \begin{equation*}
    \mathsf h(y)\leqslant(C_u+A)|y|^{-\mu_1}
      +A\hat\varepsilon\rho^{-\nu_0}|y|^{-\vartheta_0}.
  \end{equation*}
  For $q\in\{1,p-1\}$, \eqref{equ:prelim-radialintegral}, $\hat\varepsilon\leqslant1$, and $\nu_0+\vartheta_0=\mu_1$ give
  \begin{equation}\label{equ:asy-glueintegralorigin}
    \begin{aligned}
    \int_{\{|y|\geqslant\rho\}}\frac{\mathsf h(y)^q}{|y|^{N+ps}}\diopy
    &\leqslant C\left[(C_u+A)^q\rho^{-\mu_1q-ps}
      +A^q\hat\varepsilon^q\rho^{-\nu_0q-\vartheta_0q-ps}\right]\\
    &\leqslant C(C_u+A)^q\rho^{-\mu_1q-ps}.
    \end{aligned}
  \end{equation}

  If $1<p<2$, Lemma~\ref{lem:prelim-Jp}\ref{item:prelim-Jpsmall} bounds the numerator in absolute value by $2^{2-p}\mathsf h(y)^{p-1}$. Using \eqref{equ:asy-glueintegralorigin} with $q=p-1$ proves absolute convergence and gives
  \begin{align*}
    |E^-(x)|
    &\leqslant C(C_u+A)^{p-1}\rho^{-\mu_1(p-1)-ps}\\
    &=CA^{p-1}|x|^{-ps-\mu_1(p-1)}
      \left(1+\frac{C_u}{A}\right)^{p-1}
      \left(\frac{|x|}{\rho}\right)^{ps+\mu_1(p-1)}.
  \end{align*}

  If $p\geqslant2$, Lemma~\ref{lem:prelim-Jp}\ref{item:prelim-Jplarge} bounds the numerator by $C(t_0^{p-2}\mathsf h(y)+\mathsf h(y)^{p-1})$. Thus the integral again converges absolutely. Applying \eqref{equ:asy-glueintegralorigin} to both terms gives
  \begin{align*}
    |E^-(x)|&\leqslant C\bigl[
      A^{p-2}|x|^{-\mu_1(p-2)}(C_u+A)\rho^{-\mu_1-ps}
      +(C_u+A)^{p-1}\rho^{-\mu_1(p-1)-ps}
      \bigr]\\
    &=CA^{p-1}|x|^{-ps-\mu_1(p-1)}
      \left[
        \left(1+\frac{C_u}{A}\right)
        \left(\frac{|x|}{\rho}\right)^{ps+\mu_1}
        +\left(1+\frac{C_u}{A}\right)^{p-1}
        \left(\frac{|x|}{\rho}\right)^{ps+\mu_1(p-1)}
      \right].
  \end{align*}
  Since $p-1\geqslant1$ and $\frac{|x|}{\rho}\leqslant1$, the second power of the radius ratio is bounded above by the first. Both cases give \eqref{equ:asy-errororigin}, by the definition of $\kappa_{\mathrm g}$ and $1+\frac{C_u}{A}\geqslant1$. The constants in these error bounds depend only on $N$, $s$, $p$, and $\mu$.

  Finally, $(-\Delta_p)^s_\ve(Ag)(x)$ converges to $A^{p-1}(-\Delta_p)^sg(x)$ by Lemma~\ref{lem:asy-barriers}. The difference of the truncated operators equals the same $E^-(x)$ for every sufficiently small $\ve$, so the operator of $\ol u$ exists and satisfies the asserted identity. This finishes the proof of Lemma~\ref{lem:asy-glueorigin}.
\end{proof}

\begin{lemma}\label{lem:asy-glueinfinity}
  There exists $\wtilde C_{\rm g}\in(0,\infty)$, depending only on $N$, $s$, $p$, and $\mu$, such that the following holds. Let $\hat\varepsilon\in(0,2^{-\nu_\infty}\tau_2]$, $R\in[1,\infty)$, and $A\in(0,\infty)$, and let $\ol v_{A,R}$ and $\underline v_{A,R}$ be as in \eqref{equ:asy-gluedinfinity}.
  \begin{enumerate}
    \item\label{item:asy-glueinfinityspace} $\ol v_{A,R},\underline v_{A,R}\in\mcD$, both are positive a.e. in $\mbRN$, they equal $u$ in $B_R$, and they equal $A\wtilde g^-_R$ and $A\wtilde g^+_R$, respectively, outside $\ol{B_{2R}}$, where they are smooth with nonzero gradient.
    \item\label{item:asy-glueinfinityerror} For every $x$ with $|x|\geqslant4R$, the limits defining $(-\Delta_p)^s\ol v_{A,R}(x)$ and $(-\Delta_p)^s\underline v_{A,R}(x)$ exist, and
      \begin{gather*}
        (-\Delta_p)^s\ol v_{A,R}(x)=A^{p-1}(-\Delta_p)^s\wtilde g^-_R(x)+\wtilde E^-(x),\\
        (-\Delta_p)^s\underline v_{A,R}(x)=A^{p-1}(-\Delta_p)^s\wtilde g^+_R(x)+\wtilde E^+(x),
      \end{gather*}
      where
      \begin{equation}\label{equ:asy-errorinfinity}
        |\wtilde E^{\mp}(x)|\leqslant \wtilde C_{\rm g}\left(1+\frac{C_u}{A}\right)^{\max\{1,p-1\}}A^{p-1}|x|^{-ps-\mu_2(p-1)}\left(\frac{R}{|x|}\right)^{d_\infty}.
      \end{equation}
  \end{enumerate}
\end{lemma}

\begin{proof}
  We treat $\ol v:=\ol v_{A,R}$ with $g:=\wtilde g^-_R$. The bounds used below also hold for $\underline v_{A,R}$ with $\wtilde g^+_R$.

  \textbf{Step 1. Energy and positivity.} The function $(1-\chi_R)g$ equals $0$ in $B_R$. For $|x|\geqslant R$, we have $R^{\nu_\infty}|x|^{-\vartheta_\infty}\leqslant|x|^{-\mu_2}$ and hence $|g(x)|+|x||\nabla g(x)|\leqslant C|x|^{-\mu_2}$. As in the origin estimate, the derivative of the cutoff contributes the bounded factor $|x||\nabla\chi_R(x)|$ on the transition annulus. The criterion in \cite[Lemma~2.1(i)]{bib:TwoSided} applies with $a_\infty=\mu_2>r_H$ and any $a_0<r_H$. Since $\chi_Ru\in\mcD$ by \cite[Lemma~2.1(ii)]{bib:TwoSided}, we obtain $\ol v\in\mcD$. Positivity follows from $u>0$ a.e. and $g>0$ where $1-\chi_R>0$. The cutoff and Lemma~\ref{lem:asy-barriers}\ref{item:asy-barriersinfinity} give the remaining assertions in \ref{item:asy-glueinfinityspace}.

  \textbf{Step 2. The gluing error.} For $|x|\geqslant4R$, $\ol v$ and $Ag$ agree near $x$, and $|x-y|\geqslant\frac{|x|}{2}$ for $y\in B_{2R}$. Thus the difference of their truncated operators, for $\ve<\frac{|x|}{2}$, is
  \begin{equation*}
    \wtilde E^-(x)=2\int_{B_{2R}}
      \frac{J_p(Ag(x)-\ol v(y))-J_p(Ag(x)-Ag(y))}{|x-y|^{N+ps}}\diopy .
  \end{equation*}
  With $t_0:=Ag(x)$, $t_1:=\ol v(y)$, $t_2:=Ag(y)$, and $\mathsf h(y):=u(y)+A|g(y)|$, we again have $|t_1-t_2|\leqslant\mathsf h(y)$ and $|t_1|+|t_2|\leqslant2\mathsf h(y)$. Here $t_0\leqslant\frac{3}{2}A|x|^{-\mu_2}$.

  We estimate $\mathsf h^q$ on $B_{2R}$ for $q=p-1$ and, if $p\geqslant2$, also for $q=1$. For both choices $\mu_2q<N$ and $\vartheta_\infty q<N$, by \eqref{equ:prelim-exponents} and admissibility. Using $u(y)\leqslant C_u|y|^{-\mu_2}$ and $|g(y)|\leqslant|y|^{-\mu_2}+\hat\varepsilon R^{\nu_\infty}|y|^{-\vartheta_\infty}$, polar integration gives
  \begin{equation}\label{equ:asy-glueintegralinfinity}
    \begin{aligned}
    \int_{B_{2R}}\mathsf h(y)^q\diopy
    &\leqslant C\left[(C_u+A)^qR^{N-\mu_2q}
      +A^q\hat\varepsilon^q R^{\nu_\infty q}R^{N-\vartheta_\infty q}\right]\\
    &\leqslant C(C_u+A)^qR^{N-\mu_2q}.
    \end{aligned}
  \end{equation}
  The last inequality uses $\hat\varepsilon\leqslant1$ and $\vartheta_\infty=\mu_2+\nu_\infty$.

  The same two estimates for $J_p$ as in Lemma~\ref{lem:asy-glueorigin} now prove absolute convergence. Using the kernel bound $k(x,y)\leqslant2^{N+ps}|x|^{-N-ps}$ and \eqref{equ:asy-glueintegralinfinity} gives
  \begin{align*}
    |\wtilde E^-(x)|&\leqslant C(C_u+A)^{p-1}|x|^{-N-ps}R^{d_\infty}
       &&\text{if } 1<p<2,\\
    |\wtilde E^-(x)|&\leqslant C|x|^{-N-ps}\bigl[
      A^{p-2}|x|^{-\mu_2(p-2)}(C_u+A)R^{N-\mu_2}
      +(C_u+A)^{p-1}R^{d_\infty}
      \bigr] &&\text{if } p\geqslant2 .
  \end{align*}
  The term containing $R^{d_\infty}$ has the radial factor $|x|^{-ps-\mu_2(p-1)}(\frac{R}{|x|})^{d_\infty}$. The other term has the same prefactor with $(\frac{R}{|x|})^{N-\mu_2}$. For $p\geqslant2$, $N-\mu_2\geqslant d_\infty$ and $1+\frac{C_u}{A}\leqslant(1+\frac{C_u}{A})^{p-1}$. This proves \eqref{equ:asy-errorinfinity} with a constant depending only on $N$, $s$, $p$, and $\mu$. Letting $\ve\to0^+$ and using Lemma~\ref{lem:asy-barriers}\ref{item:asy-barriersinfinity} gives the operator identities. This finishes the proof of Lemma~\ref{lem:asy-glueinfinity}.
\end{proof}

\subsection{One-step comparison}

For $\theta_0\in(0,\frac{1}{4}]$, $\rho\in(0,\infty)$, and $R\in(0,\infty)$ we define the windows
\begin{equation}\label{equ:asy-windows}
  \mathcal W_\rho:=\left\{x\in\mbRN\colon\frac{\theta_0}{2}\rho\leqslant|x|\leqslant2\rho\right\},
  \qquad
  \wtilde{\mathcal W}_R:=\left\{x\in\mbRN\colon\frac{R}{2}\leqslant|x|\leqslant\frac{2R}{\theta_0}\right\}.
\end{equation}

\begin{proposition}\label{prop:onestep}
  Let $u$ be a positive weak solution of \eqref{equ:EL}, and let $C_u$ be as in \eqref{equ:prelim-regionbounds}. There exist $\hat\theta\in(0,\frac{1}{4}]$ and $C_\sharp\in(0,\infty)$, depending only on $N$, $s$, $p$, $\mu$, and $C_u$, with the following property. For every $\theta_0\in(0,\hat\theta]$ there exist $\eta_0,\eta_\infty\in(0,\frac{1}{2}]$ with
  \begin{equation*}
    \eta_0\leqslant C_\sharp\theta_0^{\gamma_0},\qquad \eta_\infty\leqslant C_\sharp\theta_0^{\gamma_\infty},
  \end{equation*}
  where $C_\sharp\theta_0^{\gamma_0}\leqslant\frac{1}{2}$ and $C_\sharp\theta_0^{\gamma_\infty}\leqslant\frac{1}{2}$, and there exist $\rho_\star\in(0,\frac{1}{2}]$ and $R_\star\in[2,\infty)$, depending on $u$ and $\theta_0$, such that, with the windows \eqref{equ:asy-windows},
  \begin{equation}\label{equ:asy-onesteporigin}
    \esssup_{B_{\theta_0\rho}}|x|^{\mu_1}u\leqslant\frac{1}{1-\eta_0}\,\esssup_{\mathcal W_\rho}|x|^{\mu_1}u
    \qquad\text{and}\qquad
    \essinf_{B_{\theta_0\rho}}|x|^{\mu_1}u\geqslant\frac{1}{1+\eta_0}\,\essinf_{\mathcal W_\rho}|x|^{\mu_1}u
  \end{equation}
  for every $\rho\in(0,\rho_\star]$, and
  \begin{equation}\label{equ:asy-onestepinfinity}
    \esssup_{\mbRN\setminus B_{\frac{R}{\theta_0}}}|x|^{\mu_2}u\leqslant\frac{1}{1-\eta_\infty}\,\esssup_{\wtilde{\mathcal W}_R}|x|^{\mu_2}u
    \qquad\text{and}\qquad
    \essinf_{\mbRN\setminus B_{\frac{R}{\theta_0}}}|x|^{\mu_2}u\geqslant\frac{1}{1+\eta_\infty}\,\essinf_{\wtilde{\mathcal W}_R}|x|^{\mu_2}u
  \end{equation}
  for every $R\in[R_\star,\infty)$.
\end{proposition}

The quantities in \eqref{equ:asy-onesteporigin} and \eqref{equ:asy-onestepinfinity} are finite and positive by \eqref{equ:prelim-regionbounds}.

\begin{proof}
  We first choose the perturbations so that their residuals absorb the gluing errors and the critical term. We then carry out the comparisons at the origin and at infinity.

  \textbf{Step 1. Choice of parameters.} The amplitudes used in the comparisons satisfy $A\geqslant(3C_u)^{-1}$. For such $A$, we can bound the factors multiplying the radial terms in \eqref{equ:asy-errororigin} and \eqref{equ:asy-errorinfinity} by $C_{\rm p}A^{p-1}$ and $\wtilde C_{\rm p}A^{p-1}$, respectively, where
  \begin{gather*}
    C_{\rm p}:=C_{\rm g}(1+3C_u^2)^{\max\{1,p-1\}},
    \qquad
    \wtilde C_{\rm p}:=\wtilde C_{\rm g}(1+3C_u^2)^{\max\{1,p-1\}},\\
    C_\sharp:=\frac{2}{c_2}\max\{2^{\nu_0}C_{\rm p},2^{\nu_\infty}\wtilde C_{\rm p}\},
    \qquad
    \hat\theta:=\min\left\{\frac{1}{4},
      \left(\frac{\tau_2}{C_\sharp}\right)^{\frac{1}{\min\{\gamma_0,\gamma_\infty\}}}\right\}.
  \end{gather*}
  Fix $\theta_0\in(0,\hat\theta]$ and set
  \begin{equation}\label{equ:asy-epsilonchoice}
    \begin{aligned}
      \hat\varepsilon_0&:=\frac{2C_{\rm p}}{c_2}\theta_0^{\gamma_0},
      &\qquad \eta_0&:=2^{\nu_0}\hat\varepsilon_0,\\
      \hat\varepsilon_\infty&:=\frac{2\wtilde C_{\rm p}}{c_2}\theta_0^{\gamma_\infty},
      &\qquad \eta_\infty&:=2^{\nu_\infty}\hat\varepsilon_\infty .
    \end{aligned}
  \end{equation}
  Then $\eta_0\leqslant C_\sharp\theta_0^{\gamma_0}\leqslant\tau_2$ and $\eta_\infty\leqslant C_\sharp\theta_0^{\gamma_\infty}\leqslant\tau_2$. In particular, both choices of $\hat\varepsilon$ meet the restrictions for gluing. For $0<\theta\leqslant\theta_0$, the positive differences of exponents in \eqref{equ:asy-exponents} give
  \begin{equation}\label{equ:asy-absorption}
    \begin{aligned}
      C_{\rm p}\theta^{\kappa_{\mathrm g}}
      &\leqslant C_{\rm p}\theta_0^{\gamma_0}\theta^{\nu_0}
      =\frac{c_2}{2}\hat\varepsilon_0\theta^{\nu_0},\\
      \wtilde C_{\rm p}\theta^{d_\infty}
      &\leqslant\wtilde C_{\rm p}\theta_0^{\gamma_\infty}\theta^{\nu_\infty}
      =\frac{c_2}{2}\hat\varepsilon_\infty\theta^{\nu_\infty}.
    \end{aligned}
  \end{equation}

  To control the critical term, choose $\rho_\star\in(0,\min\{\frac{1}{2},\rho_1\}]$ and $R_\star\geqslant\max\{2,R_1\}$ such that
  \begin{equation}\label{equ:asy-critical}
    C_{\rm c}\theta_0^{\delta_\ast-\nu_0}\rho_\star^{\delta_\ast}
      \leqslant\frac{c_2}{2}\hat\varepsilon_0,
    \qquad
    C_{\rm c}\theta_0^{\delta_\ast-\nu_\infty}R_\star^{-\delta_\ast}
      \leqslant\frac{c_2}{2}\hat\varepsilon_\infty .
  \end{equation}
  Such choices exist because $\delta_\ast>0$. In the origin comparison, $\theta=\frac{|x|}{\rho}\leqslant\theta_0$ and $\rho\leqslant\rho_\star$ give
  \begin{equation*}
    C_{\rm c}|x|^{\delta_\ast}
    =C_{\rm c}\rho^{\delta_\ast}\theta^{\delta_\ast-\nu_0}\theta^{\nu_0}
    \leqslant\frac{c_2}{2}\hat\varepsilon_0\theta^{\nu_0}.
  \end{equation*}
  In the exterior comparison, $\theta=\frac{R}{|x|}\leqslant\theta_0$ and $R\geqslant R_\star$ give
  \begin{equation*}
    C_{\rm c}|x|^{-\delta_\ast}
    =C_{\rm c}R^{-\delta_\ast}\theta^{\delta_\ast-\nu_\infty}\theta^{\nu_\infty}
    \leqslant\frac{c_2}{2}\hat\varepsilon_\infty\theta^{\nu_\infty}.
  \end{equation*}

  \textbf{Step 2. Comparison at the origin.} Fix $0<\rho\leqslant\rho_\star$ and use $\hat\varepsilon=\hat\varepsilon_0$. Let $\Omega:=B_{\theta_0\rho}$. On $\mathcal W_\rho$, the perturbation $\hat\varepsilon_0(\frac{|x|}{\rho})^{\nu_0}$ is at most $\eta_0$, so
  \begin{equation}\label{equ:asy-windowbarrier}
    (1-\eta_0)|x|^{-\mu_1}
    \leqslant g^-_\rho(x)\leqslant |x|^{-\mu_1}
    \leqslant g^+_\rho(x)\leqslant(1+\eta_0)|x|^{-\mu_1}.
  \end{equation}
  Since $2\rho\leqslant1$, the values of $|x|^{\mu_1}u$ on $\mathcal W_\rho$ lie in $[C_u^{-1},C_u]$ a.e. by \eqref{equ:prelim-regionbounds}.

  For $x\in\Omega\setminus\{0\}$ take $\theta=\frac{|x|}{\rho}$. Lemmas~\ref{lem:asy-barriers} and \ref{lem:asy-glueorigin} apply since $\theta_0\leqslant\frac{1}{4}$. The upper barrier in $\Omega$ equals $Ag^-_\rho$ and $g^-_\rho(x)\leqslant|x|^{-\mu_1}$. Hence the coarse bound gives, for a.e. $x\in\Omega$,
  \begin{equation*}
    u(x)^{\pst-p}\ol u_{A,\rho}(x)^{p-1}
    \leqslant A^{p-1}|x|^{-ps-\mu_1(p-1)}C_{\rm c}|x|^{\delta_\ast}.
  \end{equation*}
  For $A\geqslant(3C_u)^{-1}$, the residual and error bounds yield
  \begin{align*}
    &(-\Delta_p)^s\ol u_{A,\rho}(x)-V_u(x)\ol u_{A,\rho}(x)^{p-1}\\
    &\qquad\geqslant A^{p-1}|x|^{-ps-\mu_1(p-1)}
      \left[c_2\hat\varepsilon_0\theta^{\nu_0}
        -C_{\rm p}\theta^{\kappa_{\mathrm g}}-C_{\rm c}|x|^{\delta_\ast}\right]
      \geqslant0,\\
    &(-\Delta_p)^s\underline u_{A,\rho}(x)
      -\frac{\mu}{|x|^{ps}}\underline u_{A,\rho}(x)^{p-1}\\
    &\qquad\leqslant A^{p-1}|x|^{-ps-\mu_1(p-1)}
      \left[-c_2\hat\varepsilon_0\theta^{\nu_0}
        +C_{\rm p}\theta^{\kappa_{\mathrm g}}\right]<0 .
  \end{align*}
  The last inequalities follow from \eqref{equ:asy-absorption} and Step 1. By Lemma~\ref{lem:asy-glueorigin}\ref{item:asy-glueoriginspace}, both barriers belong to $\mcD$, are positive a.e., and are smooth with nonzero gradient in $\Omega\setminus\{0\}$. We apply the pointwise-to-weak result \cite[Lemma~2.7]{bib:TwoSided} in the domain $\Omega$ with $D=\Omega\setminus\{0\}$; the origin is excluded only from the set where smoothness is used. It shows that $\ol u_{A,\rho}$ is a weak supersolution of $(-\Delta_p)^sf=V_uf^{p-1}$ in $\Omega$, and that $\underline u_{A,\rho}$ is a weak subsolution of $(-\Delta_p)^sf=\mu|x|^{-ps}f^{p-1}$ in $\Omega$.

  For the upper bound take $\zeta\in(0,1)$ and
  \begin{equation*}
    A:=(1+\zeta)\esssup_{\mathcal W_\rho}\frac{u}{g^-_\rho}.
  \end{equation*}
  By \eqref{equ:asy-windowbarrier}, this amplitude is finite and at least $C_u^{-1}$. We apply Lemma \ref{lem:prelim-comparison} with $V=V_u$, $f_1=u$, and $f_2=\ol u_{A,\rho}$. With $\delta_\Omega:=\frac{\theta_0\rho}{2}$, the complement of $\Omega_{\delta_\Omega}$ consists of $\mathcal W_\rho$ and $\{|x|>2\rho\}$. On the window $Ag^-_\rho\geqslant(1+\zeta)u$ a.e., so $\ol u_{A,\rho}\geqslant u$ there. Outside $B_{2\rho}$ the two functions agree. On $\{\theta_0\rho<|x|<\rho\}$ the cutoff equals one, so $\ol u_{A,\rho}\geqslant(1+\zeta)u>u$ a.e. This annulus lies outside $\Omega$ and has positive measure. By Lemma \ref{lem:prelim-comparison}, $u\leqslant\ol u_{A,\rho}$ a.e. In $\Omega\setminus\{0\}$ the upper barrier is bounded by $A|x|^{-\mu_1}$. Therefore
  \begin{equation*}
    \esssup_{B_{\theta_0\rho}}|x|^{\mu_1}u
    \leqslant A
    \leqslant\frac{1+\zeta}{1-\eta_0}\esssup_{\mathcal W_\rho}|x|^{\mu_1}u.
  \end{equation*}

  For the lower bound take $\zeta\in(0,\frac{1}{2}]$ and
  \begin{equation*}
    A:=(1-\zeta)\essinf_{\mathcal W_\rho}\frac{u}{g^+_\rho}
    \geqslant\frac{1-\zeta}{1+\eta_0}C_u^{-1}
    \geqslant(3C_u)^{-1}.
  \end{equation*}
  The amplitude is finite by \eqref{equ:asy-windowbarrier}. We use Lemma \ref{lem:prelim-comparison} with $V=\mu|x|^{-ps}$, $f_1=\underline u_{A,\rho}$, and $f_2=u$. On the window $Ag^+_\rho\leqslant(1-\zeta)u$ a.e., so $\underline u_{A,\rho}\leqslant u$ there. The functions agree outside $B_{2\rho}$ and the inequality is strict a.e. on $\{\theta_0\rho<|x|<\rho\}$. By Lemma \ref{lem:prelim-comparison}, $u\geqslant\underline u_{A,\rho}=Ag^+_\rho\geqslant A|x|^{-\mu_1}$ a.e. in $\Omega$. Thus
  \begin{equation*}
    \essinf_{B_{\theta_0\rho}}|x|^{\mu_1}u
    \geqslant A
    \geqslant\frac{1-\zeta}{1+\eta_0}\essinf_{\mathcal W_\rho}|x|^{\mu_1}u.
  \end{equation*}
  Letting $\zeta\to0^+$ in the two bounds gives \eqref{equ:asy-onesteporigin}.

  \textbf{Step 3. Comparison at infinity.} Fix $R\geqslant R_\star$ and use $\hat\varepsilon=\hat\varepsilon_\infty$. Let $\Omega:=\mbRN\setminus\ol{B_{\frac{R}{\theta_0}}}$. Since $R\geqslant2$, the window lies in $\mbRN\setminus B_1$. Thus $|x|^{\mu_2}u\in[C_u^{-1},C_u]$ a.e. there. Also $\hat\varepsilon_\infty(\frac{R}{|x|})^{\nu_\infty}\leqslant\eta_\infty$ on the window, so
  \begin{equation}\label{equ:asy-windowbarrierinfinity}
    (1-\eta_\infty)|x|^{-\mu_2}
    \leqslant\wtilde g^-_R(x)\leqslant|x|^{-\mu_2}
    \leqslant\wtilde g^+_R(x)\leqslant(1+\eta_\infty)|x|^{-\mu_2}.
  \end{equation}

  For $x\in\Omega$, take $\theta=\frac{R}{|x|}<\theta_0$. Then $|x|>4R$ and $|x|>R_1$. The coarse bound and $\wtilde g^-_R(x)\leqslant|x|^{-\mu_2}$ imply
  \begin{equation*}
    u(x)^{\pst-p}\ol v_{A,R}(x)^{p-1}
    \leqslant A^{p-1}|x|^{-ps-\mu_2(p-1)}C_{\rm c}|x|^{-\delta_\ast}
    \quad\text{for a.e. }x\in\Omega.
  \end{equation*}
  For $A\geqslant(3C_u)^{-1}$, Lemmas~\ref{lem:asy-barriers} and \ref{lem:asy-glueinfinity} give
  \begin{align*}
    &(-\Delta_p)^s\ol v_{A,R}(x)-V_u(x)\ol v_{A,R}(x)^{p-1}\\
    &\qquad\geqslant A^{p-1}|x|^{-ps-\mu_2(p-1)}
      \left[c_2\hat\varepsilon_\infty\theta^{\nu_\infty}
        -\wtilde C_{\rm p}\theta^{d_\infty}-C_{\rm c}|x|^{-\delta_\ast}\right]
      \geqslant0,\\
    &(-\Delta_p)^s\underline v_{A,R}(x)
      -\frac{\mu}{|x|^{ps}}\underline v_{A,R}(x)^{p-1}\\
    &\qquad\leqslant A^{p-1}|x|^{-ps-\mu_2(p-1)}
      \left[-c_2\hat\varepsilon_\infty\theta^{\nu_\infty}
        +\wtilde C_{\rm p}\theta^{d_\infty}\right]<0 .
  \end{align*}
  Here the last inequalities use \eqref{equ:asy-absorption} and Step 1. By Lemma~\ref{lem:asy-glueinfinity}\ref{item:asy-glueinfinityspace}, the two functions belong to $\mcD$, are positive a.e., and are smooth with nonzero gradient in $\Omega$. We apply \cite[Lemma~2.7]{bib:TwoSided} in $\Omega$ with $D=\Omega$. Therefore $\ol v_{A,R}$ is a weak supersolution of $(-\Delta_p)^sf=V_uf^{p-1}$ in $\Omega$, and $\underline v_{A,R}$ is a weak subsolution of $(-\Delta_p)^sf=\mu|x|^{-ps}f^{p-1}$ in $\Omega$.

  Take $\delta_\Omega:=\frac{R}{\theta_0}$. Then $\mbRN\setminus\Omega_{\delta_\Omega}=B_{\frac{R}{2}}\cup\wtilde{\mathcal W}_R$. For the upper bound choose $\zeta\in(0,1)$ and $A:=(1+\zeta)\esssup_{\wtilde{\mathcal W}_R}\frac{u}{\wtilde g^-_R}$. By \eqref{equ:asy-windowbarrierinfinity}, $A$ is finite and $A\geqslant C_u^{-1}$. In $B_{\frac{R}{2}}$, $\ol v_{A,R}=u$. On the window $A\wtilde g^-_R\geqslant(1+\zeta)u$ a.e., so $\ol v_{A,R}\geqslant u$. On $\{2R\leqslant|x|\leqslant\frac{R}{\theta_0}\}$ the barrier equals $A\wtilde g^-_R$ and the inequality is strict a.e. This annulus is outside $\Omega$ and has positive measure. We apply Lemma \ref{lem:prelim-comparison} with $V=V_u$, $f_1=u$, and $f_2=\ol v_{A,R}$. It gives $u\leqslant A\wtilde g^-_R\leqslant A|x|^{-\mu_2}$ a.e. in $\Omega$.

  For the lower bound choose $\zeta\in(0,\frac{1}{2}]$ and $A:=(1-\zeta)\essinf_{\wtilde{\mathcal W}_R}\frac{u}{\wtilde g^+_R}$. As in Step 2, \eqref{equ:asy-windowbarrierinfinity} gives $A\geqslant(3C_u)^{-1}$ and $A<\infty$. We apply Lemma \ref{lem:prelim-comparison} with $V=\mu|x|^{-ps}$, $f_1=\underline v_{A,R}$, and $f_2=u$, and check its hypotheses. In $B_{\frac{R}{2}}$ we have $\underline v_{A,R}=u$. On $\wtilde{\mathcal W}_R$ we have $\underline v_{A,R}\leqslant u$ a.e., because $A\wtilde g^+_R\leqslant(1-\zeta)u$ there. Moreover, $\underline v_{A,R}=A\wtilde g^+_R\leqslant(1-\zeta)u<u$ a.e. on the annulus $\{2R\leqslant|x|\leqslant\frac{R}{\theta_0}\}\subset\mbRN\setminus\Omega$, which has positive measure. The lemma gives $u\geqslant A\wtilde g^+_R\geqslant A|x|^{-\mu_2}$ a.e. in $\Omega$.

  The boundary sphere of $\Omega$ has measure zero. Inserting the two amplitude choices and using \eqref{equ:asy-windowbarrierinfinity} gives
  \begin{align*}
    \esssup_{\mbRN\setminus B_{\frac{R}{\theta_0}}}|x|^{\mu_2}u
    &\leqslant\frac{1+\zeta}{1-\eta_\infty}
      \esssup_{\wtilde{\mathcal W}_R}|x|^{\mu_2}u,\\
    \essinf_{\mbRN\setminus B_{\frac{R}{\theta_0}}}|x|^{\mu_2}u
    &\geqslant\frac{1-\zeta}{1+\eta_\infty}
      \essinf_{\wtilde{\mathcal W}_R}|x|^{\mu_2}u.
  \end{align*}
  Letting $\zeta\to0^+$ proves \eqref{equ:asy-onestepinfinity}. This finishes the proof of Proposition~\ref{prop:onestep}.
\end{proof}

\subsection{\texorpdfstring{Proof of Theorem \ref{thm:exact}}{Proof of Theorem 1.4}}

We now use the continuous representative of $u$ from Lemma~\ref{lem:prelim-continuous}\ref{item:prelim-contsol}. The two-sided bounds \eqref{equ:prelim-regionbounds} hold for this representative at every $x\neq0$.

\begin{lemma}\label{lem:asy-flat}
  Let $0<a<b<\infty$. Then
  \begin{equation}\label{equ:asy-flat}
    \lim_{\rho\to0^+}\frac{\sup_{\{a\rho\leqslant|x|\leqslant b\rho\}}|x|^{\mu_1}u}{\inf_{\{a\rho\leqslant|x|\leqslant b\rho\}}|x|^{\mu_1}u}=1
    \qquad\text{and}\qquad
    \lim_{R\to\infty}\frac{\sup_{\{aR\leqslant|x|\leqslant bR\}}|x|^{\mu_2}u}{\inf_{\{aR\leqslant|x|\leqslant bR\}}|x|^{\mu_2}u}=1.
  \end{equation}
\end{lemma}

\begin{proof}
  Use the rescalings $w_\rho=S^{\mu_1}_\rho u$ and $\wtilde w_R=S^{\mu_2}_Ru$ from Lemma~\ref{lem:rescaled}. From every sequence of scales approaching the corresponding end, we can extract a subsequence along which the rescalings converge locally uniformly in $\mbRNo$. Each limit is a continuous positive weak solution of \eqref{equ:H} with power bounds for exponent $\mu_1$ at the origin and $\mu_2$ at infinity.

  Theorem~\ref{thm:liouville} applies directly to both types of limits. By continuity, each limit agrees with its pure power throughout $\mbRNo$.

  For $x=\rho z$, we have $|x|^{\mu_1}u(x)=|z|^{\mu_1}w_\rho(z)$. On $\mathcal A_{a,b}$ this last expression tends uniformly along the convergent subsequence to the coefficient $A>0$ of the limiting power. Its supremum and infimum both tend to $A$, so their ratio tends to one. At infinity, the identity for $x=Rz$ is $|x|^{\mu_2}u(x)=|z|^{\mu_2}\wtilde w_R(z)$, and uniform convergence on $\mathcal A_{a,b}$ gives the same conclusion for the second ratio. Since each sequence of scales approaching the corresponding end has a subsequence with ratio tending to one, both limits in \eqref{equ:asy-flat} hold. This finishes the proof of Lemma~\ref{lem:asy-flat}.
\end{proof}

\begin{proof}[Proof of Theorem~\ref{thm:exact}]
  For the continuous representative of $u$, Lemma~\ref{lem:prelim-continuous}\ref{item:prelim-contae} identifies each essential supremum and infimum in Proposition~\ref{prop:onestep} with the corresponding supremum and infimum in $\mbRNo$. Indeed, each comparison region and window, with the origin removed, is contained in the closure of its interior.

  Let
  \begin{align*}
    L&:=\limsup_{x\to0}|x|^{\mu_1}u(x),
    &\qquad \ell&:=\liminf_{x\to0}|x|^{\mu_1}u(x),\\
    \wtilde L&:=\limsup_{|x|\to\infty}|x|^{\mu_2}u(x),
    &\qquad \wtilde\ell&:=\liminf_{|x|\to\infty}|x|^{\mu_2}u(x).
  \end{align*}
  The two-sided bounds give $C_u^{-1}\leqslant\ell\leqslant L\leqslant C_u$ and $C_u^{-1}\leqslant\wtilde\ell\leqslant\wtilde L\leqslant C_u$. Fix $\theta_0\in(0,\hat\theta]$. The upper and lower limits at the origin are bounded above and below by the supremum and infimum on each punctured comparison ball, respectively. Therefore \eqref{equ:asy-onesteporigin} gives
  \begin{equation}\label{equ:asy-ratio}
    \frac{L}{\ell}\leqslant\frac{1+\eta_0}{1-\eta_0}
      \frac{\sup_{\mathcal W_\rho}|x|^{\mu_1}u}
           {\inf_{\mathcal W_\rho}|x|^{\mu_1}u},
    \qquad 0<\rho\leqslant\rho_\star.
  \end{equation}
  The corresponding supremum and infimum on the exterior region and \eqref{equ:asy-onestepinfinity} give
  \begin{equation*}
    \frac{\wtilde L}{\wtilde\ell}\leqslant\frac{1+\eta_\infty}{1-\eta_\infty}
      \frac{\sup_{\wtilde{\mathcal W}_R}|x|^{\mu_2}u}
           {\inf_{\wtilde{\mathcal W}_R}|x|^{\mu_2}u},
    \qquad R\geqslant R_\star.
  \end{equation*}

  For this fixed $\theta_0$, the radii in \eqref{equ:asy-windows} correspond to $(a,b)=(\frac{\theta_0}{2},2)$ and $(a,b)=(\frac{1}{2},\frac{2}{\theta_0})$ in Lemma~\ref{lem:asy-flat}. Letting $\rho\to0^+$ and $R\to\infty$, respectively, gives
  \begin{equation*}
    1\leqslant\frac{L}{\ell}
    \leqslant\frac{1+C_\sharp\theta_0^{\gamma_0}}{1-C_\sharp\theta_0^{\gamma_0}},
    \qquad
    1\leqslant\frac{\wtilde L}{\wtilde\ell}
    \leqslant\frac{1+C_\sharp\theta_0^{\gamma_\infty}}{1-C_\sharp\theta_0^{\gamma_\infty}}.
  \end{equation*}
  Since $\gamma_0,\gamma_\infty>0$, we can now let $\theta_0\to0^+$ and obtain $L=\ell$ and $\wtilde L=\wtilde\ell$. These common values are $A_0$ and $A_\infty$ in \eqref{equ:exactlimits} and lie in $[C_u^{-1},C_u]\subset(0,\infty)$. This finishes the proof of Theorem~\ref{thm:exact}.
\end{proof}

\section{The case \texorpdfstring{$p=2$}{p=2}: explicit constants}\label{sec:explicit}

In this section we prove Theorem \ref{thm:explicit}, so $p=2$ throughout. We write $(-\Delta)^s$ and $(-\Delta)^s_\ve$ for $(-\Delta_p)^s$ and $(-\Delta_p)^s_\ve$ with $p=2$, and
\begin{equation*}
  \mcL_\mu F(x):=(-\Delta)^sF(x)-\frac{\mu}{|x|^{2s}}F(x),\qquad x\neq 0,
\end{equation*}
for the Hardy operator. Since the limit of a difference is the difference of the limits, $\mcL_\mu(F_1-F_2)(x)=\mcL_\mu F_1(x)-\mcL_\mu F_2(x)$ whenever $\mcL_\mu F_1(x)$ and $\mcL_\mu F_2(x)$ are defined.

The constants come from pairing each pure power with the Hardy operator applied to a cutoff of the other power. Testing the weak equation with powers cut off at both ends relates these pairings to weighted integrals of the critical term.

For $r\in(0,N)$, the index function is
\begin{equation*}
  \Lambda(r)=2\int_1^\infty K(\sigma)(\sigma^r-1)
    \bigl(\sigma^{N-1-r}-\sigma^{2s-1}\bigr)\diopsigma,
\end{equation*}
where $K(\sigma)=\int_{\mbS}|\sigma e-\varpi|^{-N-2s}\diop\mcH^{N-1}(\varpi)$ for any $e\in\mbS$. This integral converges absolutely. The two roots of $\Lambda(r)=\mu$ in $(0,N)$ satisfy $0<\mu_1<r_H<\mu_2<N-2s$. These facts follow from \cite[(1.6), (1.7), and Lemma~2.4]{bib:TwoSided}.

By rotation invariance, $K$ is independent of $e$. The identity $|\sigma e-\varpi|=|e-\sigma\varpi|$ on the sphere gives the first equality below. Applying it to $|\sigma^{-1}e-\varpi|=\sigma^{-1}|e-\sigma\varpi|$ gives the second. Thus, for any $\theta\in\mbS$ and $\sigma\in(0,\infty)\setminus\{1\}$,
\begin{equation}\label{equ:two-Ksphere}
  \int_{\mbS}\frac{\diop\mcH^{N-1}(\varpi)}{|\theta-\sigma\varpi|^{N+2s}}=K(\sigma)
  \qquad\text{and}\qquad
  K\left(\frac{1}{\sigma}\right)=\sigma^{N+2s}K(\sigma).
\end{equation}
By \cite[(2.5)]{bib:TwoSided}, there is $C=C(N,s)$ such that
\begin{equation*}
  K(\sigma)\leqslant C(\sigma-1)^{-1-2s}\quad\text{for }1<\sigma\leqslant 2,
  \qquad
  K(\sigma)\leqslant C\sigma^{-N-2s}\quad\text{for }\sigma>2.
\end{equation*}

We write
\begin{equation*}
  U(x):=|x|^{-\mu_1},\qquad U_2(x):=|x|^{-\mu_2},\qquad x\neq 0.
\end{equation*}
Let $u$ be a positive weak solution of \eqref{equ:EL}, and use its continuous representative from Lemma~\ref{lem:prelim-continuous}\ref{item:prelim-contsol}. Since $U\leqslant U_2$ in $B_1\setminus\{0\}$ and $U_2\leqslant U$ outside $B_1$, \eqref{equ:prelim-regionbounds} gives
\begin{equation*}
  0<u(x)\leqslant C_u\min\{U(x),U_2(x)\}\qquad\text{for every }x\neq 0,
\end{equation*}
with the constant $C_u$ from those bounds. We use the radial cutoff $\chi=\ol\chi(|\cdot|)$ and its dilations $\chi_\varrho$ from Section~\ref{sec:prelim}. In particular, $0\leqslant\chi\leqslant 1$, $\chi=1$ on $B_1$, $\chi=0$ outside $B_2$, and $\ol\chi'\leqslant 0$.

\subsection{The index function, test functions, and cut-off powers}

For $0<r<N-2s$, the integrand defining $\Lambda(r)$ can be written as
\begin{equation*}
  2K(\sigma)\sigma^{2s-1}(\sigma^r-1)(\sigma^{N-2s-r}-1).
\end{equation*}
The two factors in parentheses exchange roles under $r\mapsto N-2s-r$. Hence $\Lambda(r)=\Lambda(N-2s-r)$. Since $\mu_1<r_H=\frac{N-2s}{2}$, the number $N-2s-\mu_1$ lies in $(r_H,N-2s)$ and solves $\Lambda(r)=\mu$. It follows that $\mu_2=N-2s-\mu_1$.

We next compute the derivative of $\Lambda$. At each $\sigma>1$, differentiating the integrand gives
\begin{align*}
  &2K(\sigma)\ln\sigma
    \left[\sigma^r\bigl(\sigma^{N-1-r}-\sigma^{2s-1}\bigr)
      -(\sigma^r-1)\sigma^{N-1-r}\right]\\
  &\qquad=2K(\sigma)\ln\sigma
    \bigl(\sigma^{N-1-r}-\sigma^{r+2s-1}\bigr).
\end{align*}
Fix $0<r_0<r_1<N$. On $1<\sigma\leqslant 2$, the mean value theorem applied to the exponent of $\sigma$ gives
\begin{equation*}
  \bigl|\sigma^{N-1-r}-\sigma^{r+2s-1}\bigr|
  \leqslant C\ln\sigma
  \leqslant C(\sigma-1)
  \qquad\text{for }r\in[r_0,r_1].
\end{equation*}
The bounds on $K$ therefore give the following majorant for the derivative of the integrand, uniformly in $r\in[r_0,r_1]$:
\begin{equation*}
  \begin{cases}
    C(\sigma-1)^{1-2s}, & 1<\sigma\leqslant 2,\\
    C\ln\sigma\bigl(\sigma^{-1-2s}+\sigma^{r_1-N-1}\bigr), & \sigma>2.
  \end{cases}
\end{equation*}
Both terms are integrable since $s\in(0,1)$ and $r_1<N$. Differentiation under the integral and dominated convergence for the derivative give $\Lambda\in C^1((0,N))$ and
\begin{equation}\label{equ:two-Lambdaderivative}
  \Lambda'(r)=2\int_1^\infty K(\sigma)\ln\sigma
    \bigl(\sigma^{N-1-r}-\sigma^{r+2s-1}\bigr)\diopsigma,\qquad r\in(0,N).
\end{equation}
The integral converges absolutely. At $r=\mu_1$ the integrand is strictly positive for $\sigma>1$, because $N-1-\mu_1>\mu_1+2s-1$ and $K(\sigma)>0$. In particular, $\Lambda'(\mu_1)>0$.

From now on we use $\mu_2=N-2s-\mu_1$, and we set
\begin{equation*}
  q:=\mu_2-\mu_1=N-2s-2\mu_1>0,\qquad \nu:=\frac{2sq}{N-2s}>0.
\end{equation*}

\begin{lemma}\label{lem:two-operatorform}
  Let $\psi\in C_\mathrm{c}^\infty(\mbRNo)$. Then $\mcL_\mu\psi(x)$ is defined for any $x\neq 0$, and there exists $C_\psi\in(0,\infty)$ such that
  \begin{equation}\label{equ:two-testdecay}
    |\mcL_\mu\psi(x)|\leqslant C_\psi\min\left\{1,|x|^{-N-2s}\right\},\qquad x\neq 0.
  \end{equation}
  Moreover, $u\,\mcL_\mu\psi\in L^1(\mbRN)$ and
  \begin{equation}\label{equ:two-operatorform}
    \int_{\mbRN}u\,\mcL_\mu\psi\diopx=\int_{\mbRN}u^{2_s^\ast-1}\psi\diopx.
  \end{equation}
\end{lemma}
\begin{proof}
  \emph{Step 1. Bounds on the truncated operator.}
  Choose $\rho\in(0,1)$ with $\supp\psi\subset\{\rho\leqslant|x|\leqslant\rho^{-1}\}$. For every $\ve>0$, the integral defining $(-\Delta)^s_\ve\psi(x)$ converges absolutely by boundedness of $\psi$ and \eqref{equ:prelim-radialintegral}. For $0<\ve<1$, symmetry under $z\mapsto-z$ gives
  \begin{equation*}
    (-\Delta)^s_\ve\psi(x)-(-\Delta)^s_1\psi(x)
    =\int_{\{\ve<|z|\leqslant1\}}
      \frac{2\psi(x)-\psi(x+z)-\psi(x-z)}{|z|^{N+2s}}\diop z .
  \end{equation*}
  Taylor's formula bounds the numerator in absolute value by $\norm{\nabla^2\psi}_{L^\infty}|z|^2$. The resulting kernel is integrable on $B_1$ since $2-2s>0$. This proves existence of the limit and a uniform bound for $(-\Delta)^s_\ve\psi(x)$ for all $x$ and $0<\ve<1$.

  For $|x|\geqslant 2\rho^{-1}$, we have $\psi(x)=0$ and $|x-y|\geqslant\frac{|x|}{2}>\ve$ on $\supp\psi$. Consequently,
  \begin{equation*}
    |(-\Delta)^s_\ve\psi(x)|\leqslant
    2^{N+2s+1}\norm{\psi}_{L^1}|x|^{-N-2s}.
  \end{equation*}
  Combining this estimate with the uniform bound gives
  $\sup_{0<\ve<1}|(-\Delta)^s_\ve\psi(x)|\leqslant C\min\{1,\allowbreak|x|^{-N-2s}\}$ for $x\neq0$. The Hardy term satisfies the same type of bound, since it is bounded and supported in $\{\rho\leqslant|x|\leqslant\rho^{-1}\}$. This proves \eqref{equ:two-testdecay}.

  \emph{Step 2. Transfer of the operator to the test function.}
  Since $u,\psi\in\mcD$, the double integral in \eqref{equ:weakEL} converges absolutely by Cauchy--Schwarz. It is therefore the limit of its truncations to $|x-y|>\ve$. On this domain, the terms obtained by expanding $u(x)-u(y)$ are separately integrable. To see this for the term with $u(x)$, use
  \begin{equation*}
    |u(x)|\,|\psi(x)-\psi(y)|
    \leqslant |u(x)\psi(x)|+|u(x)|\,|\psi(y)|.
  \end{equation*}
  The first term is integrable against the truncated kernel by \eqref{equ:prelim-radialintegral} and $u\psi\in L^1(\mbRN)$. For the second, put $\kappa_\ve(z):=|z|^{-N-2s}\mathbf{1}_{\{|z|>\ve\}}$. Since $\kappa_\ve\in L^1(\mbRN)$, the convolution $|\psi|\ast\kappa_\ve$ belongs to $L^1(\mbRN)\cap L^\infty(\mbRN)$. Its product with $|u|$ is integrable by H\"older's inequality and $u\in L^{2_s^\ast}(\mbRN)$.

  We can now exchange $x$ and $y$ in the term containing $u(y)$, which gives
  \begin{equation*}
    \iint_{\{|x-y|>\ve\}}
      (u(x)-u(y))(\psi(x)-\psi(y))k(x,y)\diopx\diopy
    =\int_{\mbRN}u(x)(-\Delta)^s_\ve\psi(x)\diopx.
  \end{equation*}
  The uniform bound from Step~1 gives an integrable majorant on the right. Indeed, $\min\{1,|x|^{-N-2s}\}$ belongs to $L^{\frac{2N}{N+2s}}(\mbRN)$, the space with exponent conjugate to $2_s^\ast$. We let $\ve\to0^+$ by dominated convergence, then subtract the Hardy term in \eqref{equ:weakEL}. This gives \eqref{equ:two-operatorform}. The same H\"older bound with \eqref{equ:two-testdecay} gives $u\,\mcL_\mu\psi\in L^1(\mbRN)$. This finishes the proof of Lemma~\ref{lem:two-operatorform}.
\end{proof}

For $x\neq0$ and $\delta>0$, let
\begin{equation*}
  \mathcal O_\delta(x):=\left\{y\in\mbRNo\colon
    \left|\ln|y|-\ln|x|\right|>\delta\right\}.
\end{equation*}
The inversion $y\mapsto\frac{|x|^2y}{|y|^2}$ exchanges the two radial parts of $\mathcal O_\delta(x)$. For a radial profile $f\colon(0,\infty)\to\mbR$, write $f_\lambda(t):=f(\lambda t)$ for $\lambda>0$. We use the paired radial integrand
\begin{equation}\label{equ:two-Gf}
  G_f(\sigma):=K(\sigma)\left[
    \sigma^{N-1}(f(1)-f(\sigma))
    +\sigma^{2s-1}\left(f(1)-f\left(\frac{1}{\sigma}\right)\right)\right],
    \qquad \sigma>1.
\end{equation}

\begin{lemma}\label{lem:two-radial}
  Let $f\in C^2((0,\infty))$ satisfy
  \begin{equation}\label{equ:two-radialint}
    \int_0^1|f(t)|t^{N-1}\diopt+\int_1^\infty|f(t)|t^{-1-2s}\diopt<\infty,
  \end{equation}
  and let $F(x):=f(|x|)$ for $x\neq 0$. Then the following hold.
  \begin{enumerate}
    \item\label{item:two-radialbound} There exists $C=C(N,s)$ such that, with $M_f:=\max_{t\in[\frac{1}{2},2]}(|f(t)|+|f'(t)|+|f''(t)|)$,
      \begin{align*}
        |G_f(\sigma)|&\leqslant CM_f(\sigma-1)^{1-2s}&&\text{for }\sigma\in(1,2],\\
        |G_f(\sigma)|&\leqslant C\left[\sigma^{-1-2s}\left(|f(1)|+|f(\sigma)|\right)+\sigma^{-N-1}\left(|f(1)|+\left|f\left(\frac{1}{\sigma}\right)\right|\right)\right]&&\text{for }\sigma\in(2,\infty).
      \end{align*}
      In particular, $G_f\in L^1((1,\infty))$.
    \item\label{item:two-radialvalue} For any $x\neq 0$, $(-\Delta)^sF(x)$ is defined and
      \begin{equation*}
        (-\Delta)^sF(x)=2|x|^{-2s}\int_1^\infty G_{f_{|x|}}(\sigma)\diopsigma .
      \end{equation*}
    \item\label{item:two-radialtrunc} For any $x\neq 0$ and $\delta\in(0,\infty)$, the function $y\mapsto(F(x)-F(y))k(x,y)$ is integrable on $\mathcal O_\delta(x)$,
      \begin{equation}\label{equ:two-inversiontruncation}
        \int_{\mathcal O_\delta(x)}\left(F(x)-F(y)\right)k(x,y)\diopy=|x|^{-2s}\int_{\mathrm{e}^\delta}^\infty G_{f_{|x|}}(\sigma)\diopsigma,
      \end{equation}
      and
      \begin{equation}\label{equ:two-inversionlimit}
        \lim_{\delta\to 0^+}2\int_{\mathcal O_\delta(x)}\left(F(x)-F(y)\right)k(x,y)\diopy=(-\Delta)^sF(x).
      \end{equation}
  \end{enumerate}
\end{lemma}
\begin{proof}
  \ref{item:two-radialbound} For $1<\sigma\leqslant2$, Taylor's formula at $1$ gives
  \begin{align*}
    \left|2f(1)-f(\sigma)-f\left(\frac{1}{\sigma}\right)\right|
    &\leqslant |f'(1)|\frac{(\sigma-1)^2}{\sigma}
      +\frac{M_f}{2}\left[(\sigma-1)^2+\left(1-\frac{1}{\sigma}\right)^2\right]\\
    &\leqslant 2M_f(\sigma-1)^2 .
  \end{align*}
  Here the linear terms combine through $\sigma+\frac{1}{\sigma}-2=\frac{(\sigma-1)^2}{\sigma}$. The mean value theorem also gives
  \begin{equation*}
    \left|f(1)-f\left(\frac{1}{\sigma}\right)\right|\leqslant M_f(\sigma-1),
    \qquad
    \left|\sigma^{N-1}-\sigma^{2s-1}\right|\leqslant C(\sigma-1).
  \end{equation*}
  In \eqref{equ:two-Gf}, write the bracket as
  \begin{equation*}
    \sigma^{N-1}\left(2f(1)-f(\sigma)-f\left(\frac{1}{\sigma}\right)\right)
    -\left(\sigma^{N-1}-\sigma^{2s-1}\right)
      \left(f(1)-f\left(\frac{1}{\sigma}\right)\right).
  \end{equation*}
  Its absolute value is at most $CM_f(\sigma-1)^2$. The bound on $K$ near $1$ gives the first estimate.

  For $\sigma>2$, multiplying the two terms in \eqref{equ:two-Gf} by the bound $C\sigma^{-N-2s}$ for $K(\sigma)$ gives the second estimate. Its terms involving $f(\sigma)$ and $f(\frac{1}{\sigma})$ are integrable by \eqref{equ:two-radialint}, using $t=\frac{1}{\sigma}$ for the latter. The terms involving $f(1)$ are integrable since $N,2s>0$. The first estimate is integrable near $1$ since $1-2s>-1$.

  \ref{item:two-radialvalue} Fix $x\neq0$ and let $\theta:=\frac{x}{|x|}$. By a change of scale, $f_{|x|}$ satisfies \eqref{equ:two-radialint}. Apply \cite[Lemma~2.3]{bib:TwoSided} with $p=2$ to the radial function $F(|x|\cdot)$ at $\theta$. Its fractional Laplacian there is $2\int_1^\infty G_{f_{|x|}}(\sigma)\diopsigma$. Lemma~\ref{lem:prelim-dilation} then gives the stated value of $(-\Delta)^sF(x)$ by multiplication by $|x|^{-2s}$.

  \ref{item:two-radialtrunc} For fixed $x\neq0$, the change $y=|x|z$ gives the factor $|x|^{-2s}$ and the radial ranges $|z|>\mathrm{e}^\delta$ and $0<|z|<\mathrm{e}^{-\delta}$. In polar coordinates the outer part, before multiplication by $|x|^{-2s}$, equals
  \begin{equation*}
    \int_{\mathrm{e}^\delta}^\infty K(\sigma)\sigma^{N-1}
      \bigl(f_{|x|}(1)-f_{|x|}(\sigma)\bigr)\diopsigma.
  \end{equation*}
  In the inner part we use radial inversion $t=\frac{1}{\sigma}$ and \eqref{equ:two-Ksphere}. This gives
  \begin{align*}
    &\int_0^{\mathrm{e}^{-\delta}}K(t)t^{N-1}
      \bigl(f_{|x|}(1)-f_{|x|}(t)\bigr)\diopt\\
    &\qquad=\int_{\mathrm{e}^\delta}^\infty K(\sigma)\sigma^{2s-1}
      \left(f_{|x|}(1)-f_{|x|}\left(\frac{1}{\sigma}\right)\right)\diopsigma.
  \end{align*}
  For $\sigma\geqslant\mathrm{e}^\delta$, the bound $K(\sigma)\leqslant C\sigma^{-N-2s}$ holds with $C$ allowed to depend on $\delta$. Therefore both parts converge absolutely by \eqref{equ:two-radialint} applied to $f_{|x|}$. Their sum gives \eqref{equ:two-inversiontruncation}. Since $G_{f_{|x|}}$ is integrable by \ref{item:two-radialbound}, we let $\delta\to0^+$ and use \ref{item:two-radialvalue} to obtain \eqref{equ:two-inversionlimit}. This finishes the proof of Lemma~\ref{lem:two-radial}.
\end{proof}

\begin{lemma}\label{lem:two-cutpowers}
  Let $V\in\{U,U_2\}$, and let $\beta\in\{\mu_1,\mu_2\}$ be such that $V(x)=|x|^{-\beta}$. Then the following hold.
  \begin{enumerate}
    \item\label{item:two-cutdefined} $\mcL_\mu(V\chi)(x)$ is defined for any $x\neq 0$.
    \item\label{item:two-cutapprox} For $\delta\in(0,\ln 2]$ and $x\neq 0$ let
      \begin{equation*}
        T_\delta^V(x):=2\int_{\mathcal O_\delta(x)}V(y)\left(\chi(x)-\chi(y)\right)k(x,y)\diopy .
      \end{equation*}
      Then this integral converges absolutely, there exists $C_3\in(0,\infty)$, depending only on $N$, $s$, $\mu$, and $\chi$, such that
      \begin{equation}\label{equ:two-cutpowersbound}
        |T_\delta^V(x)|\leqslant C_3\min\left\{1,|x|^{-N-2s}\right\}\quad\text{for any }x\neq 0\text{ and }\delta\in(0,\ln 2],
      \end{equation}
      and $T_\delta^V(x)\to\mcL_\mu(V\chi)(x)$ as $\delta\to 0^+$. In particular, $|\mcL_\mu(V\chi)(x)|\leqslant C_3\min\{1,|x|^{-N-2s}\}$ for $x\neq 0$.
    \item\label{item:two-cuthomogeneity} For any $\varrho\in(0,\infty)$ and $x\neq 0$, $\mcL_\mu(V\chi_\varrho)(x)$ is defined and
      \begin{equation}\label{equ:two-homogeneity}
        \mcL_\mu(V\chi_\varrho)(x)=\varrho^{-\beta-2s}\left[\mcL_\mu(V\chi)\right]\left(\frac{x}{\varrho}\right).
      \end{equation}
  \end{enumerate}
\end{lemma}
\begin{proof}
  \emph{Step 1. Existence and the cutoff identity.}
  Let $v(t):=t^{-\beta}$ for $t>0$. Both $v$ and $v\ol\chi$ are smooth on $(0,\infty)$ and satisfy \eqref{equ:two-radialint}, since $\beta<N$ and $\beta+2s>0$. Lemma~\ref{lem:two-radial}\ref{item:two-radialvalue} gives existence of the pointwise operators on $V$ and $V\chi$ away from the origin. By \eqref{equ:prelim-purepower} and $\Lambda(\beta)=\mu$,
  \begin{equation}\label{equ:two-Vharmonic}
    (-\Delta)^sV(x)=\mu|x|^{-2s}V(x),\qquad x\neq 0 .
  \end{equation}
  The integrand of $T_\delta^V$ can be written using
  \begin{equation*}
    V(y)(\chi(x)-\chi(y))
    =\bigl((V\chi)(x)-(V\chi)(y)\bigr)-\chi(x)(V(x)-V(y)).
  \end{equation*}
  Both differences are integrable against $k(x,\cdot)$ on $\mathcal O_\delta(x)$ by Lemma~\ref{lem:two-radial}\ref{item:two-radialtrunc}. Its limit formula \eqref{equ:two-inversionlimit} gives
  \begin{equation*}
    \lim_{\delta\to0^+}T_\delta^V(x)
    =(-\Delta)^s(V\chi)(x)-\chi(x)(-\Delta)^s V(x)
    =\mcL_\mu(V\chi)(x).
  \end{equation*}

  \emph{Step 2. Bounds uniform in the truncation.}
  Fix $\delta\in(0,\ln 2]$. If $0<|x|<\frac{1}{2}$, then $\chi(x)=1$. A nonzero contribution requires $|y|>1$, which implies $y\in\mathcal O_\delta(x)$ and $|x-y|\geqslant\frac{|y|}{2}$. Thus
  \begin{equation*}
    |T_\delta^V(x)|\leqslant
    2^{N+2s+1}\int_{\{|y|>1\}}|y|^{-\mu_1-N-2s}\diopy
    =\frac{2^{N+2s+1}\omega_{N-1}}{\mu_1+2s}.
  \end{equation*}

  If $|x|>4$, then $\chi(x)=0$. A nonzero contribution requires $|y|<2$, which again implies $y\in\mathcal O_\delta(x)$. Here $|x-y|\geqslant\frac{|x|}{2}$, so
  \begin{equation*}
    |T_\delta^V(x)|\leqslant
    2^{N+2s+1}\norm{V}_{L^1(B_2)}|x|^{-N-2s}.
  \end{equation*}
  The norm is finite since $\beta<N$.

  For $\frac{1}{2}\leqslant|x|\leqslant4$, the difference formula in Step~1 and \eqref{equ:two-inversiontruncation} give
  \begin{equation*}
    T_\delta^V(x)=2|x|^{-2s}\int_{\mathrm{e}^\delta}^\infty
      \left(G_{(v\ol\chi)_{|x|}}(\sigma)-\chi(x)G_{v_{|x|}}(\sigma)\right)\diopsigma.
  \end{equation*}
  Let $\lambda:=|x|$ and $f\in\{v\ol\chi,v\}$. For $t\in[\frac{1}{2},2]$ and $j\in\{0,1,2\}$ we have $|f_\lambda^{(j)}(t)|=\lambda^j|f^{(j)}(\lambda t)|$ and $\lambda t\in[\frac{1}{4},8]$. Hence $M_{f_\lambda}$ is bounded uniformly for $\lambda\in[\frac{1}{2},4]$. Also $|f_\lambda(t)|\leqslant2^\beta t^{-\beta}$ for $t>0$. Lemma~\ref{lem:two-radial}\ref{item:two-radialbound} now yields
  \begin{equation*}
    |G_{f_\lambda}(\sigma)|\leqslant
    \begin{cases}
      C(\sigma-1)^{1-2s}, & 1<\sigma\leqslant 2,\\
      C\bigl(\sigma^{-1-2s}+\sigma^{\beta-N-1}\bigr), & \sigma>2.
    \end{cases}
  \end{equation*}
  These bounds are integrable independently of $\lambda$ and $\delta$. Since $|x|^{-2s}\leqslant2^{2s}$ here, they give a uniform bound for $T_\delta^V$ in this range. On $0<|x|\leqslant4$, the factor $\min\{1,|x|^{-N-2s}\}$ is at least $4^{-N-2s}$. Combining the three bounds and choosing $C_3$ large enough for both powers gives \eqref{equ:two-cutpowersbound}. The limit from Step~1 satisfies the same bound.

  \emph{Step 3. Scaling.}
  Since $V\chi_\varrho=S^\beta_{\varrho^{-1}}(V\chi)$, Lemma~\ref{lem:prelim-dilation} gives existence and scaling of the fractional Laplacian of $V\chi_\varrho$. The Hardy term has the same factor $\varrho^{-\beta-2s}$ under $x=\varrho y$. This proves \eqref{equ:two-homogeneity} and finishes the proof of Lemma~\ref{lem:two-cutpowers}.
\end{proof}

\subsection{The pairing identity and two identities for the solution}

\begin{lemma}\label{lem:two-pairing}
  We have
  \begin{equation}\label{equ:two-pairing}
    \int_{\mbRN}U_2\,\mcL_\mu(U\chi)\diopx=\omega_{N-1}\Lambda'(\mu_1)
    \qquad\text{and}\qquad
    \int_{\mbRN}U\,\mcL_\mu(U_2\chi)\diopx=-\omega_{N-1}\Lambda'(\mu_1),
  \end{equation}
  where both integrals converge absolutely.
\end{lemma}
\begin{proof}
  \emph{Step 1. Absolute convergence and the sign.}
  Lemma~\ref{lem:two-cutpowers}\ref{item:two-cutapprox} bounds both absolute integrands by
  \begin{equation*}
    C_3\left(|x|^{-\mu_1}+|x|^{-\mu_2}\right)\min\{1,|x|^{-N-2s}\}.
  \end{equation*}
  This is integrable since $\mu_1,\mu_2<N$ at the origin and $\mu_1,\mu_2>0$ at infinity. For $x,y\neq0$ with $x\neq y$ let
  \begin{equation*}
    \Pi(x,y):=\bigl(U_2(x)U(y)-U(x)U_2(y)\bigr)
      \bigl(\chi(x)-\chi(y)\bigr)k(x,y).
  \end{equation*}
  If $|x|<|y|$, the first difference equals
  $|x|^{-\mu_1}|y|^{-\mu_1}(|x|^{-q}-|y|^{-q})>0$, and the second is nonnegative because $\ol\chi$ is nonincreasing. Both differences change sign when $x$ and $y$ are exchanged, and both equal $0$ when $|x|=|y|$. Hence $\Pi$ is symmetric and nonnegative wherever it is defined.

  \emph{Step 2. The pairings as double integrals.}
  Let $E_\delta:=\{(x,y)\in(\mbRNo)^2\colon y\in\mathcal O_\delta(x)\}$ for $0<\delta\leqslant\ln2$. To justify exchanging the two variables, write $\Pi=\Pi_1-\Pi_2$, where
  \begin{align*}
    \Pi_1(x,y)&:=U_2(x)U(y)(\chi(x)-\chi(y))k(x,y),\\
    \Pi_2(x,y)&:=U(x)U_2(y)(\chi(x)-\chi(y))k(x,y).
  \end{align*}
  On $E_\delta$ we have
  $|x-y|\geqslant(1-\mathrm{e}^{-\delta})\max\{|x|,|y|\}$.
  The cutoff difference is nonzero only in the union of $\{|x|<2,\,|y|>1\}$ and $\{|y|<2,\,|x|>1\}$. On the intersection of the first set with $E_\delta$, the kernel is at most $(1-\mathrm{e}^{-\delta})^{-N-2s}|y|^{-N-2s}$. On the intersection of the second set with $E_\delta$, it satisfies the same estimate with $|x|$ in place of $|y|$. Both powers are integrable on $B_2$. For $\beta\in\{\mu_1,\mu_2\}$, the factor $|y|^{-\beta-N-2s}$ is integrable on $|y|>1$. Hence $\Pi_1$ and $\Pi_2$ are integrable on $E_\delta$.

  The set $E_\delta$ is symmetric, and $\Pi_1(y,x)=-\Pi_2(x,y)$. Fubini's theorem and exchange of variables give
  \begin{align*}
    \int_{\mbRN} U_2(x)T_\delta^U(x)\diopx
      &=2\iint_{E_\delta}\Pi_1\diopx\diopy=\iint_{E_\delta}\Pi\diopx\diopy,\\
    \int_{\mbRN} U(x)T_\delta^{U_2}(x)\diopx
      &=2\iint_{E_\delta}\Pi_2\diopx\diopy=-\iint_{E_\delta}\Pi\diopx\diopy .
  \end{align*}
  We let $\delta\to0^+$. The left-hand sides converge by Lemma~\ref{lem:two-cutpowers}\ref{item:two-cutapprox} and the integrable bounds from Step~1. The sets $E_\delta$ increase to the set of pairs with unequal, nonzero radii. The omitted pairs form a null set. Monotone convergence for $\Pi\geqslant0$ therefore gives
  \begin{equation*}
    \int_{\mbRN}U_2\,\mcL_\mu(U\chi)\diopx
    =\iint_{\mbR^{2N}}\Pi\diopx\diopy
    =-\int_{\mbRN}U\,\mcL_\mu(U_2\chi)\diopx .
  \end{equation*}

  \emph{Step 3. Evaluation of the double integral.}
  By symmetry of $\Pi$, the full integral is twice its integral on $|x|<|y|$. Write $x=\rho\theta$ and $y=\rho'\varpi$. Use \eqref{equ:two-Ksphere} to integrate in $\varpi$, then set $\rho'=\sigma\rho$ with $\sigma>1$. Since $\mu_1+\mu_2=N-2s$, the power of $\rho$ from the two powers, the kernel, and the radial measure is $\rho^{-(N-2s)-N-2s+2N-1}=\rho^{-1}$. Tonelli's theorem gives
  \begin{align*}
    \iint_{\mbR^{2N}}\Pi\diopx\diopy
    =2\omega_{N-1}\int_1^\infty
      &K(\sigma)\sigma^{N-1}(\sigma^{-\mu_1}-\sigma^{-\mu_2})\\
      &\times\left(\int_0^\infty
        (\ol\chi(\rho)-\ol\chi(\sigma\rho))\frac{\diop\rho}{\rho}\right)\diopsigma .
  \end{align*}
  For $\sigma>1$, we have $\ol\chi(\rho)-\ol\chi(\sigma\rho)=\int_\rho^{\sigma\rho}(-\ol\chi'(\tau))\diop\tau$. Since $-\ol\chi'\geqslant0$, Tonelli's theorem gives
  \begin{align*}
    \int_0^\infty(\ol\chi(\rho)-\ol\chi(\sigma\rho))\frac{\diop\rho}{\rho}
    &=\int_0^\infty(-\ol\chi'(\tau))
      \left(\int_{\frac{\tau}{\sigma}}^\tau\frac{\diop\rho}{\rho}\right)\diop\tau\\
    &=\ln\sigma ,
  \end{align*}
  where we used $\ol\chi(0)=1$ and $\ol\chi=0$ on $[2,\infty)$. Now $N-1-\mu_2=\mu_1+2s-1$, so \eqref{equ:two-Lambdaderivative} identifies the double integral as $\omega_{N-1}\Lambda'(\mu_1)$. This proves \eqref{equ:two-pairing} and finishes the proof of Lemma~\ref{lem:two-pairing}.
\end{proof}

\begin{lemma}\label{lem:two-identities}
  The functions $U_2u^{2_s^\ast-1}$ and $Uu^{2_s^\ast-1}$ are integrable in $\mbRN$, and their integrals are positive. Moreover, for any $\varrho\in(0,\infty)$, the functions $S^{\mu_1}_\varrho u\,\mcL_\mu(U_2\chi)$ and $S^{\mu_2}_\varrho u\,\mcL_\mu(U\chi)$ are integrable in $\mbRN$, and
  \begin{align}
    \int_{\mbRN}S^{\mu_1}_\varrho u\,\mcL_\mu(U_2\chi)\diopy&=-\int_{\mbRN}U_2u^{2_s^\ast-1}\left(1-\chi_\varrho\right)\diopx,\label{equ:two-identityorigin}\\
    \int_{\mbRN}S^{\mu_2}_\varrho u\,\mcL_\mu(U\chi)\diopy&=\int_{\mbRN}Uu^{2_s^\ast-1}\chi_\varrho\diopx.\label{equ:two-identityinfinity}
  \end{align}
\end{lemma}
\begin{proof}
  \emph{Step 1. Integrability of the weighted critical term.}
  Since $2_s^\ast-1=1+\frac{4s}{N-2s}$ and $\mu_1+\mu_2=N-2s$, we have
  \begin{align*}
    \mu_2+\mu_1(2_s^\ast-1)
      &=N-2s+\frac{4s\mu_1}{N-2s}=N-\nu,\\
    \mu_1+\mu_2(2_s^\ast-1)
      &=N-2s+\frac{4s\mu_2}{N-2s}=N+\nu.
  \end{align*}
  Also $\mu_1 2_s^\ast<N<\mu_2 2_s^\ast$ because $\mu_1<r_H<\mu_2$ and $r_H2_s^\ast=N$. Using \eqref{equ:prelim-regionbounds} on the two regions, we obtain
  \begin{align*}
    U_2u^{2_s^\ast-1}
      &\leqslant C_u^{2_s^\ast-1}
        \begin{cases}
          |x|^{-N+\nu}, & 0<|x|<1,\\
          |x|^{-\mu_2 2_s^\ast}, & |x|\geqslant1,
        \end{cases}\\
    Uu^{2_s^\ast-1}
      &\leqslant C_u^{2_s^\ast-1}
        \begin{cases}
          |x|^{-\mu_1 2_s^\ast}, & 0<|x|<1,\\
          |x|^{-N-\nu}, & |x|\geqslant1.
        \end{cases}
  \end{align*}
  Each exponent is integrable in the indicated region. Since $u>0$, both weighted integrals are positive.

  \emph{Step 2. Change of scale.}
  Let $V\in\{U,U_2\}$ with $V(x)=|x|^{-\beta}$, and let $\beta'$ be the other exponent in $\{\mu_1,\mu_2\}$, so $\beta'=N-2s-\beta$. For any $\varrho>0$ we have $S^{\beta'}_\varrho u(y)\leqslant C_u|y|^{-\beta'}$. By Lemma~\ref{lem:two-cutpowers}\ref{item:two-cutapprox}, its product with $\mcL_\mu(V\chi)$ is integrable. Changing variables $x=\varrho y$ in \eqref{equ:two-homogeneity} therefore gives the absolutely convergent identity
  \begin{equation}\label{equ:two-changescale}
    \int_{\mbRN}u(x)\,\mcL_\mu(V\chi_\varrho)(x)\diopx
    =\int_{\mbRN}S^{\beta'}_\varrho u(y)\,\mcL_\mu(V\chi)(y)\diopy.
  \end{equation}
  Here $\varrho^{N-\beta-2s}=\varrho^{\beta'}$ supplies the amplitude of the rescaling.

  \emph{Step 3. Removal of the extra cutoff.}
  Let $0<r<R$ and set $\psi_{r,R}:=U_2(\chi_r-\chi_R)$. The cutoff difference equals $0$ in $B_r$ and outside $B_{2R}$, so $\psi_{r,R}\in C_\mathrm{c}^\infty(\mbRNo)$. By linearity, Lemma~\ref{lem:two-operatorform} and \eqref{equ:two-changescale} give
  \begin{equation}\label{equ:two-rR}
    \begin{aligned}
      &\int_{\mbRN} S^{\mu_1}_r u\,\mcL_\mu(U_2\chi)\diopy
        -\int_{\mbRN} S^{\mu_1}_R u\,\mcL_\mu(U_2\chi)\diopy\\
      &\qquad=\int_{\mbRN}U_2u^{2_s^\ast-1}(\chi_r-\chi_R)\diopx.
    \end{aligned}
  \end{equation}
  Fix $r$ and let $R\to\infty$. The bound $S_R^{\mu_1}u(y)\leqslant C_uR^{-q}|y|^{-\mu_2}$ gives pointwise convergence to $0$. The bound $S_R^{\mu_1}u\leqslant C_uU$ and Lemma~\ref{lem:two-cutpowers}\ref{item:two-cutapprox} supply an integrable majorant for the second integral on the left. On the right, $\chi_r-\chi_R\to\chi_r-1$ and $|\chi_r-\chi_R|\leqslant1$. By Step~1 and dominated convergence on both sides, we obtain \eqref{equ:two-identityorigin} with $\varrho=r$.

  For \eqref{equ:two-identityinfinity}, take $\psi:=U(\chi_R-\chi_r)\in C_\mathrm{c}^\infty(\mbRNo)$. Lemma~\ref{lem:two-operatorform} and \eqref{equ:two-changescale} now give
  \begin{equation*}
    \begin{aligned}
      &\int_{\mbRN} S^{\mu_2}_R u\,\mcL_\mu(U\chi)\diopy
        -\int_{\mbRN} S^{\mu_2}_r u\,\mcL_\mu(U\chi)\diopy\\
      &\qquad=\int_{\mbRN}Uu^{2_s^\ast-1}(\chi_R-\chi_r)\diopx.
    \end{aligned}
  \end{equation*}
  Fix $R$ and let $r\to0^+$. Since $S^{\mu_2}_ru(y)\leqslant C_ur^q|y|^{-\mu_1}$, Lemma~\ref{lem:two-cutpowers}\ref{item:two-cutapprox} gives
  \begin{equation*}
    \left|\int_{\mbRN} S^{\mu_2}_r u\,\mcL_\mu(U\chi)\diopy\right|
    \leqslant C_u C_3 r^q\int_{\mbRN}
      |y|^{-\mu_1}\min\{1,|y|^{-N-2s}\}\diopy\longrightarrow0.
  \end{equation*}
  On the right, $\chi_R-\chi_r\to\chi_R$ away from the origin, and the integrable majorant is $Uu^{2_s^\ast-1}$. Dominated convergence gives \eqref{equ:two-identityinfinity} with $\varrho=R$. This finishes the proof of Lemma~\ref{lem:two-identities}.
\end{proof}

\subsection{\texorpdfstring{Proof of Theorem \ref{thm:explicit}}{Proof of Theorem 1.6}}

\begin{proof}[Proof of Theorem~\ref{thm:explicit}]
  We have proved that $\mu_2=N-2s-\mu_1$ and that $\Lambda$ is differentiable at $\mu_1$ with $\Lambda'(\mu_1)>0$. By Theorem~\ref{thm:exact}, the continuous representative of $u$ satisfies \eqref{equ:exactlimits} with $A_0,A_\infty>0$.

  \emph{The constant $A_0$.}
  Let $\{r_k\}$ be any positive sequence tending to $0$, and set $w_k:=S^{\mu_1}_{r_k}u$. For each $y\neq0$, \eqref{equ:exactlimits} gives
  \begin{equation*}
    w_k(y)=|y|^{-\mu_1}|r_ky|^{\mu_1}u(r_ky)
    \longrightarrow A_0 U(y).
  \end{equation*}
  Since $w_k\leqslant C_uU$, the functions $|w_k\,\mcL_\mu(U_2\chi)|$ are bounded by $C_u C_3 U(y)\min\{1,|y|^{-N-2s}\}$, which is integrable. Thus dominated convergence and Lemma~\ref{lem:two-pairing} give
  \begin{equation*}
    \lim_{k\to\infty}\int_{\mbRN}w_k\,\mcL_\mu(U_2\chi)\diopy
    =A_0\int_{\mbRN}U\,\mcL_\mu(U_2\chi)\diopy
    =-A_0\omega_{N-1}\Lambda'(\mu_1).
  \end{equation*}
  On the right-hand side of \eqref{equ:two-identityorigin} with $\varrho=r_k$, the factor $1-\chi_{r_k}$ tends to $1$ away from the origin. The majorant $U_2u^{2_s^\ast-1}$ is integrable by Lemma~\ref{lem:two-identities}. Dominated convergence and cancellation of the two minus signs yield
  \begin{equation*}
    A_0=\frac{1}{\omega_{N-1}\Lambda'(\mu_1)}
      \int_{\mbRN}\frac{u(x)^{2_s^\ast-1}}{|x|^{\mu_2}}\diopx.
  \end{equation*}

  \emph{The constant $A_\infty$.}
  Let $\{R_k\}$ be any positive sequence tending to infinity, and set $\wtilde w_k:=S^{\mu_2}_{R_k}u$. By \eqref{equ:exactlimits},
  \begin{equation*}
    \wtilde w_k(y)=|y|^{-\mu_2}|R_ky|^{\mu_2}u(R_ky)
    \longrightarrow A_\infty U_2(y)\qquad\text{for }y\neq0 .
  \end{equation*}
  The bound $u\leqslant C_uU_2$ gives $\wtilde w_k\leqslant C_uU_2$. By Lemma~\ref{lem:two-cutpowers}\ref{item:two-cutapprox}, the integrable function $C_u C_3 U_2(y)\min\{1,|y|^{-N-2s}\}$ controls the product with $\mcL_\mu(U\chi)$. Hence dominated convergence and Lemma~\ref{lem:two-pairing} give
  \begin{equation*}
    \lim_{k\to\infty}\int_{\mbRN}\wtilde w_k\,\mcL_\mu(U\chi)\diopy
    =A_\infty\int_{\mbRN}U_2\,\mcL_\mu(U\chi)\diopy
    =A_\infty\omega_{N-1}\Lambda'(\mu_1).
  \end{equation*}
  On the right-hand side of \eqref{equ:two-identityinfinity} with $\varrho=R_k$, we have $\chi_{R_k}\to1$ with the integrable majorant $Uu^{2_s^\ast-1}$ from Lemma~\ref{lem:two-identities}. Taking the limit yields
  \begin{equation*}
    A_\infty=\frac{1}{\omega_{N-1}\Lambda'(\mu_1)}
      \int_{\mbRN}\frac{u(x)^{2_s^\ast-1}}{|x|^{\mu_1}}\diopx.
  \end{equation*}
  This finishes the proof of Theorem~\ref{thm:explicit}.
\end{proof}

\section*{Acknowledgments}
The first author is supported by the National Natural
Science Foundation of China (Grant No.~12571127). The second author is supported by the National Natural Science Foundation of China (Grant No.~12526592).
The authors acknowledge the assistance of Open AI with language polishing, mathematical checks and proof review. The authors take full responsibility for the accuracy, originality, and integrity of the entire paper.

\bigskip

\end{document}